\documentclass[11pt,a4paper]{article}
\usepackage{arxiv}
\usepackage[utf8]{inputenc}
\usepackage[T1]{fontenc}
\usepackage[english]{babel}
\usepackage[square,numbers]{natbib}

\usepackage{amsmath,amssymb,amsfonts,amsthm,mathtools,mathrsfs}
\usepackage{thmtools}
\usepackage{thm-restate}
\makeatletter
\@ifundefined{newcounteralias}{}{%
  \renewcommand\thmt@autorefsetup{%
    \@xa\def\csname\thmt@envname autorefname\@xa\endcsname
      \@xa{\thmt@thmname}%
  }%
}
\makeatother

\usepackage{booktabs,array,tabularx,makecell}
\usepackage[table]{xcolor}
\usepackage{graphicx}
\usepackage{float}
\usepackage{enumitem}
\usepackage{microtype}
\usepackage{url}
\usepackage{hyperref}
\usepackage{doi}
\usepackage[normalem]{ulem}
\usepackage{cleveref}

\hypersetup{
  hypertexnames=false,
  colorlinks=true,
  linkcolor=blue,
  citecolor=blue,
  urlcolor=blue,
  pdftitle={Computing Approximate Solutions of Inconsistent Max--Min
Fuzzy Relational Equations by Mixed-Integer Programming},
  pdfauthor={Ismail Baaj},
  pdfkeywords={Fuzzy set theory, systems of fuzzy relational equations, inconsistency, L1 approximation, L2 approximation, mixed-integer programming}
}

\theoremstyle{plain}
\newtheorem{theorem}{Theorem}[section]

\newtheorem{corollary}[theorem]{Corollary}
\newtheorem{lemma}[theorem]{Lemma}

\theoremstyle{definition}
\newtheorem{definition}[theorem]{Definition}
\newtheorem{example}[theorem]{Example}
\newtheorem{notation}[theorem]{Notation}
\newtheorem{method}[theorem]{Method}

\theoremstyle{remark}
\newtheorem{remark}[theorem]{Remark}

\crefname{theorem}{theorem}{theorems}
\Crefname{theorem}{Theorem}{Theorems}
\crefname{proposition}{proposition}{propositions}
\Crefname{proposition}{Proposition}{Propositions}
\crefname{corollary}{corollary}{corollaries}
\Crefname{corollary}{Corollary}{Corollaries}
\crefname{lemma}{lemma}{lemmas}
\Crefname{lemma}{Lemma}{Lemmas}
\crefname{definition}{definition}{definitions}
\Crefname{definition}{Definition}{Definitions}
\crefname{example}{example}{examples}
\Crefname{example}{Example}{Examples}
\crefname{notation}{notation}{notations}
\Crefname{notation}{Notation}{Notations}
\crefname{method}{method}{methods}
\Crefname{method}{Method}{Methods}
\crefname{remark}{remark}{remarks}
\Crefname{remark}{Remark}{Remarks}

\newcommand{\maxmin}{\Box_{\min}^{\max}}
\newcommand{\minmax}{\Box_{\max}^{\min}}
\newcommand{\godel}{\Box_{\rightarrow_G}^{\min}}
\newcommand{\epsprod}{\Box_{\epsilon}^{\max}}

\setlist[enumerate]{leftmargin=*,itemsep=0.35em,topsep=0.35em}
\setlist[itemize]{leftmargin=*,itemsep=0.25em,topsep=0.25em}
\allowdisplaybreaks
\title{Computing Approximate Solutions of Inconsistent Max--Min
Fuzzy Relational Equations by Mixed-Integer Programming}
\author{Isma\"{\i}l Baaj\\[0.4em]
\small LEMMA, Universit\'e Paris--Panth\'eon--Assas\\
\small 4 rue Blaise Desgoffe, 75006 Paris, France\\
\small \texttt{ismail.baaj@assas-universite.fr}}
\date{}

\begin{document}
\maketitle

\begin{abstract}
We study how to compute approximate solutions of inconsistent
systems of max--min fuzzy relational equations with respect
to the $L_1$ and $L_2$ norms using mixed-integer programming.
We assign one error bound to each equation
and collect these bounds into a vector.
We call this error-bound vector admissible if there exists a
right-hand side vector that defines a consistent max--min
system with the original matrix and satisfies the prescribed
componentwise error bounds relative to the original
right-hand side vector.
We characterize admissibility and, for every admissible
error-bound vector, we explicitly construct such a
right-hand side vector and a solution of the resulting
consistent system.
We also identify, for each equation, column indices that
can be discarded from the admissibility criterion.
This allows us to reformulate the $L_1$ and $L_2$
approximation problems as equivalent optimization problems
over the set of admissible error-bound vectors. We show that the set of admissible error-bound vectors is a finite union of non-empty compact polytopes, and we describe their structure.  We then derive an exact mixed-integer linear representation of
this set, yielding an exact mixed-integer linear program (MILP)
for the $L_1$ problem and an exact mixed-integer quadratic program
(MIQP) with a convex quadratic objective for the $L_2$ problem.
The results extend to min--max systems, and computational experiments on synthetic data show improved performance of the proposed MIQP formulation compared with two existing formulations on the tested instances.
\end{abstract}


\section{Introduction}
\label{sec:intro}

\noindent Systems of fuzzy relational equations are the basis of many fuzzy modeling
approaches \cite{di1991fuzzy,dubois1995fuzzy,pedrycz1985applications},
including Zadeh's
possibility theory for approximate reasoning 
\cite{ZadehTH}, and have been used in applications such as medical diagnosis
\cite{adlassnig1980fuzzy,bandler1986survey,sanchez1977}. For systems of max--min fuzzy relational equations, Sanchez \cite{sanchez1976resolution,sanchez1977} established necessary and sufficient conditions for a system to be consistent, i.e., to have solutions. He also showed that a consistent max--min system has a greatest solution and a finite set of minimal solutions, and characterized its complete solution set.
These results were subsequently extended to several other fuzzy relational compositions
\cite{baets2000analytical,di1982solution,di1984fuzzy,li2008resolution,
markovskii2005relation,MIYAKOSHI198553,pedrycz1982fuzzy,shieh2007solutions,
matusiewicz2013increasing,bandler1980semantics,perfilieva2008system}.

\noindent Systems of fuzzy relational equations are also used in several learning problems. In particular, they have been applied to construct fuzzy associative memories \cite{sussner2006implicative}, to learn the rule parameters of possibilistic rule-based systems from training data \cite{baajpossslearning}, to develop a neuro-symbolic approach \cite{baajpinesy} based on possibility theory \cite{dubois2024reasoning}, and to learn capacities of Sugeno integrals from training data \cite{baaj2025learning}. In these learning settings, each equation of the system is canonically constructed from a training data item whose target output is a value in $[0,1]$. The resulting max--min system is solved to obtain a solution that allows us to map all training inputs to their corresponding target outputs through max--min composition. However, noise, outliers, or errors in the data may lead to an inconsistent system.

 \noindent An approach to the  handling of the inconsistency of max--min systems, introduced by Pedrycz \cite{pedrycz1990inverse}, consists in perturbing the right-hand side vector of an inconsistent max--min system as little as possible while keeping the matrix fixed, so as to obtain a consistent max--min system whose right-hand side is closest to that of the original system. Any solution of such a consistent system can then be regarded as an approximate solution of the original inconsistent system. Related approximation problems have been studied
with respect to different norms
\cite{cuninghame1995residuation,li2010chebyshev,cimler2018optimization,
baaj2024maxProdMaxLuka,baaj2024maxmin,li2024linear,li2025reformulation,
li2025note, baaj2026handling}.

\noindent In this article, we study how to
compute approximate solutions of inconsistent systems of
max--min fuzzy relational equations with respect to the
$L_1$ and $L_2$ norms (Definition~\ref{def:lp-approximations}) using mixed-integer programming.
We assign one error bound to each equation and collect
these bounds into a vector.
We call this error-bound vector admissible if there exists
a right-hand side vector that defines a consistent max--min
system with the original matrix and satisfies the prescribed
componentwise error bounds relative to the original
right-hand side vector
(Subsection~\ref{subsec:admissible-error-bounds}).
We characterize admissibility and, for every admissible
error-bound vector, we explicitly construct such a
right-hand side vector and a solution of the resulting
consistent system
(Theorem~\ref{thm:allowance-reformulation}).
We also identify, for each equation, column indices that
can be discarded from the admissibility criterion
(Corollary~\ref{cor:reduced-T}).
This allows us to reformulate the $L_1$ and $L_2$
approximation problems as equivalent optimization problems
over the set of admissible error-bound vectors.
These results complement our earlier study of approximate
solutions of inconsistent max--min systems with respect
to the $L_\infty$ norm \cite{baaj2024maxmin}, where we
expressed the approximation problem as the minimization
of a single \textit{scalar} error bound shared by all equations.

\noindent We show that the set of admissible
error-bound vectors is a finite union of non-empty compact
polytopes, and we describe their structure
(Proposition~\ref{prop:finite-polyhedral-decomposition}).
We then derive an exact mixed-integer linear representation
of this set
(Theorem~\ref{thm:reference-code-exactness}),
yielding an exact mixed-integer linear program (MILP)
for the $L_1$ problem and an exact mixed-integer quadratic
program (MIQP) with a convex quadratic objective for the
$L_2$ problem
(Theorem~\ref{thm:model-exactness}).
An explicit pure mixed-integer linear representation
of the admissible error-bound set, in the sense of
\cite{lubin2022mixed}, is constructed in
Appendix~\ref{sec:mirOfE}.
The results extend to min--max systems
(Proposition~\ref{prop:minmax}).

\noindent The closest optimization-based work to ours
is Li's MIP formulation \cite{li2025reformulation}, which gives
a MILP for the $L_1$ problem and extends directly to an MIQP
for the $L_2$ problem.
In Corollary~\ref{cor:variable-count}, we give an explicit count of the variables used by our
MIP representation and prove that it uses fewer continuous
and binary variables than the MIP formulation displayed
in Section~2 of that article.
The experiments in Section~\ref{sec:experiments}
quantify this reduction and show that our MIQP formulation
achieves better computational performance on the tested
instances.

\noindent The remainder of the article is organized as follows. Section~\ref{sec:bg}
recalls the necessary background on solving max--min systems and on tools
for handling their inconsistency that will be used throughout the article.
Section~\ref{sec:projection} characterizes the admissible error-bound vectors
and shows how they can be used to construct a consistent right-hand side vector
and an approximate solution of the original inconsistent system.
Section~\ref{sec:ordered-conditions} derives explicit conditions for
the admissible error-bound vectors and reduces, for each equation,
the set of column indices appearing in these conditions. Section~\ref{sec:finite} represents the set of admissible
error-bound vectors as a finite union of polytopes. Sections~\ref{sec:binary} and \ref{sec:models} encode this
representation with binary variables and formulate the resulting $L_1$ and
$L_2$ optimization problems. Section~\ref{sec:minmax} extends the
results to min--max systems, and Section~\ref{sec:experiments} presents the
computational experiments. The appendix contains the proofs of the results presented in the article.

\section{Background}
\label{sec:bg}

\noindent In this section, we recall the background on solving systems of max--min
fuzzy relational equations that will be used throughout the article. We first
introduce max--min systems and recall Sanchez's consistency criterion \cite{sanchez1976resolution}, which
allows us to determine whether a given system is consistent, i.e., whether it
has a solution. We then recall the map $F$, introduced in
\cite{baaj2024maxmin} to handle inconsistent max--min systems, together with
the properties of this map that will be used in the following sections.

\subsection{Max--min systems and consistency}

\noindent We use the following notation.

\begin{notation}\label{not:basic}
The set $[0,1]^{n\times m}$ denotes the set of matrices with $n$ rows and
$m$ columns whose entries belong to $[0,1]$. We set
\[
  I:=\{1,2,\ldots,n\},
  \qquad
  J:=\{1,2,\ldots,m\}.
\]
The order relation on matrices and vectors is componentwise.
Finally, $\mathbf{1}\in[0,1]^{n\times1}$ denotes the $n$-dimensional
all-one vector.
\end{notation}

\subsubsection{The max--min system}

\noindent Let $A=[a_{ij}]\in[0,1]^{n\times m}$ and
$b=[b_i]\in[0,1]^{n\times1}$. The system of max--min fuzzy relational
equations associated with $A$ and $b$ is
\begin{equation}\label{eq:sys}
  (S): A\maxmin x=b,
\end{equation}
where $x=[x_j]\in[0,1]^{m\times1}$ is the unknown vector.

\noindent The max--min matrix product $\maxmin$ uses $\min$ as multiplication and
$\max$ as addition. More precisely, for each $i\in I$,
\begin{equation}\label{eq:sys1}
(A\maxmin x)_i
  =
  \max_{j\in J}\min(a_{ij},x_j).    
\end{equation}
We denote by
\begin{equation}\label{eq:theta}
  \theta(x):=A\maxmin x
\end{equation}
the output vector associated with an input vector $x$. Thus, solving the
system $(S)$ consists in finding any vector
$x^\ast\in[0,1]^{m\times1}$ such that
\[
  \theta(x^\ast)=b.
\]

\subsubsection{Solving max--min systems}

\noindent Let $c\in[0,1]^{n\times1}$ be a given right-hand side vector. For the
fixed matrix $A$, consider the max--min system
\[
  A\maxmin x=c.
\]
We now recall Sanchez's criterion for checking whether this system is
consistent, i.e., whether it has a solution.

\noindent The criterion is expressed through the min--G\"odel matrix product
$\godel$. This product uses the G\"odel implication in place of
multiplication and $\min$ in place of addition. For $u,v\in[0,1]$, the
G\"odel implication is defined by
\begin{equation}\label{eq:godelimp}
  u\rightarrow_G v
  =
  \begin{cases}
    1,&u\leq v,\\
    v,&u>v.
  \end{cases}
\end{equation}

\noindent For the fixed matrix $A$, applying the min--G\"odel product to
$A^t$ and $c$ gives the vector
\begin{equation}\label{eq:greatestinput}
  e(c):=A^t\godel c,
  \qquad
  e_j(c)=\min_{i\in I}(a_{ij}\rightarrow_G c_i),
  \quad j\in J,
\end{equation}
where $A^t$ denotes the transpose of $A$.

\noindent Sanchez's consistency criterion \cite{sanchez1976resolution} states that
\begin{equation}\label{eq:consistency}
  \text{the system } A\maxmin x=c\text{ is consistent}
  \quad\Longleftrightarrow\quad
  A\maxmin e(c)=c.
\end{equation}
When the system $A\maxmin x=c$ is consistent, $e(c)$ is its greatest
solution. Moreover, a consistent max--min system has a finite set of minimal
solutions \cite{sanchez1977,di1982solution,di1984fuzzy}.

\begin{example}\label{ex:consistent-system}
Consider the max--min system $A\maxmin x=c$, where
\[
  A=
  \begin{bmatrix}
    0.7&0.4\\
    0.5&0.8
  \end{bmatrix},
  \qquad
  c=
  \begin{bmatrix}
    0.4\\
    0.6
  \end{bmatrix}.
\]
Using \eqref{eq:godelimp} and \eqref{eq:greatestinput}, we obtain
\[
  e(c)
  = A^t \Box_{\rightarrow_G}^{\min} c = 
  \begin{bmatrix}
    \min\{0.7\rightarrow_G0.4,\;0.5\rightarrow_G0.6\}\\
    \min\{0.4\rightarrow_G0.4,\;0.8\rightarrow_G0.6\}
  \end{bmatrix}
  =
  \begin{bmatrix}
    0.4\\
    0.6
  \end{bmatrix}.
\]
We compute:
\[
  A\maxmin e(c)
  =
  \begin{bmatrix}
    \max\{\min(0.7,0.4),\;\min(0.4,0.6)\}\\
    \max\{\min(0.5,0.4),\;\min(0.8,0.6)\}
  \end{bmatrix}
  =
  \begin{bmatrix}
    0.4\\
    0.6
  \end{bmatrix}
  =c.
\]
Thus, by \eqref{eq:consistency}, the system is consistent and
$e(c)$ is its greatest solution.
\end{example}

\noindent For the fixed matrix $A$, let $\mathcal C$ denote the set of right-hand side
vectors that define consistent max--min systems. Equivalently,
\begin{equation}\label{eq:setC}
\begin{aligned}
  \mathcal C
  &:=
  \{c\in[0,1]^{n\times1}\,\mid \,
    \exists\,x\in[0,1]^{m\times1},\ A\maxmin x=c\}\\
  &=
  \{\theta(x)\,\mid \,x\in[0,1]^{m\times1}\}.
\end{aligned}
\end{equation}
Since $\theta$ is continuous and $[0,1]^{m\times1}$ is compact, the set
$\mathcal C$ is compact.

\subsection{The map \texorpdfstring{$F$}{F}}

\noindent For the fixed matrix $A$, the map $F$ introduced in
\cite{baaj2024maxmin} associates with each right-hand side vector $c$ the
max--min output obtained by using $e(c)$ as input to the same matrix $A$:
\begin{equation}\label{eq:F}
  F:[0,1]^{n\times1}\longrightarrow[0,1]^{n\times1},
  \qquad
  F(c):=A\maxmin e(c)
       =A\maxmin(A^t\godel c)
       =\theta(e(c)).
\end{equation}
For $c=[c_i]\in[0,1]^{n\times1}$, the components of $F(c)$ are
\begin{equation}\label{eq:F-components}
  F(c)_i
  =
  \max_{j\in J}
  \min\left\{
    a_{ij},
    \min_{k\in I}(a_{kj}\rightarrow_G c_k)
  \right\},
  \qquad i\in I.
\end{equation}
Thus, computing $F(c)$ consists in first computing $e(c)$ through the
min--G\"odel product in \eqref{eq:greatestinput} and then evaluating its
max--min output with the matrix $A$. In particular,
\[
  F(c)=\theta(e(c))\in\mathcal C
  \qquad
  \text{for every }c\in[0,1]^{n\times1}.
\]

\noindent Applying Sanchez's consistency criterion \eqref{eq:consistency} gives
\begin{equation}\label{eq:consistency-test}
  \text{the system } A\maxmin x=c\text{ is consistent}
  \quad\Longleftrightarrow\quad
  c\in\mathcal C
  \quad\Longleftrightarrow\quad
  F(c)=c.
\end{equation}
Therefore, the fixed points of $F$ are exactly the right-hand side vectors
that define consistent max--min systems with the matrix $A$.

\noindent As shown in \cite{baaj2024maxmin}, for all
$c,c'\in[0,1]^{n\times1}$, the map $F$ satisfies
\begin{equation}\label{eq:4}
c\leq c'
  \quad\Longrightarrow\quad
  F(c)\leq F(c'),
  \qquad
  F(F(c))=F(c),
  \qquad
  F(c)\leq c.    
\end{equation}
Thus, $F$ is increasing and idempotent. Using (\ref{eq:consistency-test}), we immediately deduce that if $d\in\mathcal C$ and $c\in [0,  1]^{n \times 1}$  satisfy $d\leq c$, then
\begin{equation}\label{eq:greatest-output-property}
  d\leq F(c).
\end{equation}

\section{The \texorpdfstring{$L_1$ and $L_2$}{L1 and L2} approximation problems}
\label{sec:projection}

\noindent Throughout this section and the following sections, we consider the
max--min system
\begin{equation*}
  (S): A\maxmin x=b
\end{equation*}
defined in \eqref{eq:sys}. 

\noindent Following the approach introduced by Pedrycz
\cite{pedrycz1990inverse}, we keep the matrix $A$
fixed and replace the right-hand side vector $b$ by a vector $c$ for which
the system $A\maxmin x=c$ is consistent. The set of all such right-hand side
vectors is $\mathcal C$, defined in \eqref{eq:setC}. We therefore seek a
vector $c\in\mathcal C$ that is as close as possible to $b$. Any solution of
the resulting consistent system $A\maxmin x=c$ is then regarded as an
approximate solution of $(S)$.

\noindent In the following, the first subsection defines the $L_1$ and $L_2$ approximations of $b$ and the corresponding approximate solutions of $(S)$.
The second subsection assigns one error bound to each
equation and collects these bounds into an error-bound vector.
Such a vector is admissible exactly when there exists a
right-hand side vector $c$ satisfying the prescribed error
bounds such that the system $A\maxmin x=c$ is consistent.
The third subsection uses the map $F$ in \eqref{eq:F}
to characterize admissibility and, for each admissible vector,
to construct such a right-hand side vector and a solution
of the corresponding system.

\subsection{Closest consistent right-hand side vectors and approximate solutions}

\noindent In this subsection, we consider the right-hand side vectors
that define a consistent max--min system with the original matrix $A$.
Among these vectors, we define those closest to $b$ with respect to
the $L_1$ and $L_2$ norms and use them to define approximate solutions
of the system $(S)$.

\noindent For a vector $y=[y_i]\in\mathbb R^{n\times1}$, the $L_1$ and $L_2$ norms
are defined by
\[
  \Vert y\Vert_1
  :=
  \sum_{i\in I}\lvert y_i\rvert,
  \qquad
  \Vert y\Vert_2
  :=
  \left(\sum_{i\in I}\lvert y_i\rvert^2\right)^{1/2}.
\]

\noindent By \eqref{eq:setC}, $\mathcal C$ is the set of right-hand side vectors
that define consistent max--min systems with the matrix $A$. The minimum
distances from $b$ to this set are
\begin{equation}\label{eq:L1L2-over-C}
  \Delta_1
  :=
  \min_{c\in\mathcal C}\Vert b-c\Vert_1,
  \qquad
  \Delta_2
  :=
  \min_{c\in\mathcal C}\Vert b-c\Vert_2.
\end{equation}
Both minima are attained because $\mathcal C$ is a compact subset of $[0,  1]^{n \times 1}$.

\begin{definition}\label{def:lp-approximations}
Let $p\in\{1,2\}$. A vector $c_p^\star\in\mathcal C$ satisfying
\[
  \Vert b-c_p^\star\Vert_p=\Delta_p
\]
is called an $L_p$ approximation of the right-hand side vector $b$. Any
solution $x_p^\star\in[0,1]^{m\times1}$ of the consistent system
\[
  A\maxmin x=c_p^\star
\]
is called an $L_p$ approximate solution of the inconsistent system $(S)$.
\end{definition}

\noindent For every $L_p$ approximation $c_p^\star$, the vector
\[
  e(c_p^\star)=A^t\godel c_p^\star,
\]
computed by \eqref{eq:greatestinput}, is the greatest solution of the
consistent system $A\maxmin x=c_p^\star$. Hence, it is an $L_p$ approximate
solution of $(S)$.

\noindent The distances in \eqref{eq:L1L2-over-C} can equivalently be computed
over the input vectors. Indeed, \eqref{eq:setC} means  that every
$c\in\mathcal C$ is of the form $c=\theta(x)$ for at least one
$x\in[0,1]^{m\times1}$, and every input vector produces an output in
$\mathcal C$. Therefore, the optimization problems defined in \eqref{eq:L1L2-over-C} can be rewritten:
\begin{align}
  \Delta_1
  &=
  \min_{x\in[0,1]^{m\times1}}
  \Vert A\maxmin x-b\Vert_1,
  \label{eq:original-l1}\\
  \Delta_2
  &=
  \min_{x\in[0,1]^{m\times1}}
  \Vert A\maxmin x-b\Vert_2.
  \label{eq:original-l2}
\end{align}
A vector $x_p^\star$ is therefore an $L_p$ approximate solution in the sense
of Definition~\ref{def:lp-approximations} if and only if it attains the
corresponding minimum in \eqref{eq:original-l1} or
\eqref{eq:original-l2}.

\subsection{Admissible error-bound vectors}
\label{subsec:admissible-error-bounds}

\noindent This subsection assigns one error bound to each component of the original
right-hand side vector $b$ in \eqref{eq:sys}. For equation $i$, the bound $\eta_i\in[0,1]$ requires the $i$th
component $c_i$ of a right-hand side vector
$c=[c_k]_{k\in I}\in[0,1]^{n\times1}$ to satisfy
\[
  \lvert b_i-c_i\rvert\leq\eta_i.
\]
The vector
\[
  \eta=[\eta_i]_{i\in I}\in[0,1]^{n\times1}
\]
collects these componentwise bounds. {\it We are interested in vectors $\eta$ for which there exists a 
vector $c\in\mathcal C$ such that
$\lvert b-c\rvert\leq\eta$
i.e.,  $\lvert b_i-c_i\rvert\leq\eta_i$ for all $i\in I$}.

\begin{notation}\label{not:error-intervals}
For a vector $y=[y_i]$, the notation
$\lvert y\rvert:=[\lvert y_i\rvert]$ denotes its componentwise absolute
value. For $r\in\mathbb R$ and $z,\delta\in[0,1]$, set
\[
  r^+:=\max\{r,0\},
  \qquad
  \overline z(\delta):=\min\{z+\delta,1\},
  \qquad
  \underline z(\delta):=(z-\delta)^+.
\]
\end{notation}

\noindent For any $z,z',\delta\in[0,1]$, we have
\begin{equation}\label{eq:scalarbox}
  \lvert z-z'\rvert\leq\delta
  \quad\Longleftrightarrow\quad
  \underline z(\delta)\leq z'\leq\overline z(\delta).
\end{equation}

\noindent For each $i\in I$, define
\[
  \underline b_i(\eta_i):=(b_i-\eta_i)^+,
  \qquad
  \overline b_i(\eta_i):=\min\{b_i+\eta_i,1\}.
\]
The   lower and upper right-hand side vectors  associated with $b = [b_i]_{i\in I}$ and $\eta = [\eta_i]_{i \in I}$  are
\begin{equation}\label{eq:box-endpoints}
  \underline b(\eta)
  :=
  [\underline b_i(\eta_i)]_{i\in I},
  \qquad
  \overline b(\eta)
  :=
  [\overline b_i(\eta_i)]_{i\in I}.
\end{equation}
\noindent Particular lower and upper right-hand side vectors associated to $b$ and $\eta =
\delta \mathbf{1}$ for some $\delta\in [0,  1]$ were already used in~\cite{baaj2024maxmin}. \\
\noindent The vectors $\underline b(\eta)$ and $\overline b(\eta)$ define
the interval box:
\begin{equation}\label{eq:error-box}
  [\underline b(\eta),\overline b(\eta)]
  :=
  \{c\in[0,1]^{n\times1}\,\mid \,
    \underline b(\eta)\leq c\leq\overline b(\eta)\}.
\end{equation}
By \eqref{eq:scalarbox}, this box contains exactly 
the vectors  $c\in[0,1]^{n\times1}$ satisfying the componentwise bounds:
\begin{equation}\label{eq:box-equivalence}
  \lvert b-c\rvert\leq\eta
  \quad\Longleftrightarrow\quad
  c\in[\underline b(\eta),\overline b(\eta)].
\end{equation}

\begin{definition}\label{def:allowance-set}
An error-bound vector $\eta\in[0,1]^{n\times1}$ is called
\emph{admissible} if there exists a right-hand side vector
$c\in\mathcal C$ such that
\[
  \lvert b-c\rvert\leq\eta \quad\text{i.e.,}\quad \lvert b_i-c_i\rvert\leq\eta_i\quad  \text{for all $i\in I$}.
\]
The set of admissible error-bound vectors is
\begin{align}
  \mathcal E
  &:=
  \{\eta\in[0,1]^{n\times1}\,\mid \,
    \exists c\in\mathcal C,\ \lvert b-c\rvert\leq\eta\}
  \label{eq:allowance-set}\\
  &=
  \{\eta\in[0,1]^{n\times1}\,\mid \,
    [\underline b(\eta),\overline b(\eta)]
    \cap\mathcal C\neq\varnothing\}
  \notag\\
  &=
  \{\eta\in[0,1]^{n\times1}\,\mid \,
    \exists x\in[0,1]^{m\times1},\
    \lvert A\maxmin x-b\rvert\leq\eta\}.
  \notag
\end{align}
\end{definition}

\noindent The first two expressions in \eqref{eq:allowance-set} describe
admissibility through the consistent right-hand side vectors in $\mathcal C$.
Using the continuity of $\theta$ in
\eqref{eq:theta} and \eqref{eq:setC}, we deduce from the last
expression that $\mathcal E$ is a compact subset of
$[0,1]^{n\times1}$. The set $\mathcal E$ consists of the
error-bound vectors whose componentwise bounds can all be
satisfied by the output $\theta(x)$ of some input vector $x$.

\noindent The set $\mathcal E$ is an upward closed subset of $[0,  1]^{n \times 1}$: 
if $\eta\in\mathcal E$ and
$\eta\leq\eta'\leq\mathbf{1}$, a vector $c\in\mathcal C$ satisfying
$\lvert b-c\rvert\leq\eta$ also satisfies
$\lvert b-c\rvert\leq\eta'$. Hence, $\eta'\in\mathcal E$.

\subsection{Testing admissibility and constructing approximate solutions}

\noindent This subsection expresses admissibility by a condition involving only the
error-bound vector $\eta$. It also shows how to construct, from an admissible vector, a
consistent right-hand side vector and a solution of the corresponding
system.
In the case of error-bound vectors of the form
$\eta=\delta\mathbf 1$, where $\delta\in[0,1]$ is a scalar,
we recover the results previously obtained in~\cite{baaj2024maxmin} for the $L_\infty$ norm.

\noindent
We deduce from \eqref{eq:F} and (\ref{eq:4}) that for every $\eta\in [0,  1]^{n \times 1}$,  we have   $F(\overline b(\eta))\in \mathcal C$  and $F(\overline b(\eta))\leq\overline b(\eta)$. Moreover, if
$c\in\mathcal C$ and $c\leq\overline b(\eta)$, then
\eqref{eq:greatest-output-property} gives
$c\leq F(\overline b(\eta))$. Together with
\eqref{eq:box-equivalence}, these properties yield
\begin{align*}
  \eta\in\mathcal E
  &\quad\Longleftrightarrow\quad
  \exists c\in\mathcal C:\
  \underline b(\eta)\leq c\leq\overline b(\eta)\\
  &\quad\Longleftrightarrow\quad
  \underline b(\eta)\leq F(\overline b(\eta)).
\end{align*}
When the last inequality holds, $F(\overline b(\eta))$ itself belongs to the
interval box defined in \eqref{eq:error-box} and is therefore a consistent right-hand side vector satisfying $\mid b - F(\overline b(\eta)) \mid \leq \eta$.
Moreover, $e(\overline b(\eta))$, computed by
\eqref{eq:greatestinput}, is a solution of the resulting system.

\noindent To aggregate the componentwise bounds, define
\begin{equation}\label{eq:allowance-objectives}
  \Phi_1(\eta):=\sum_{i\in I}\eta_i,
  \qquad
  \Phi_2(\eta):=\sum_{i\in I}\eta_i^2,
\end{equation}
and
\begin{equation}\label{eq:allowance-optima}
  v_r^\star:=\min_{\eta\in\mathcal E}\Phi_r(\eta),
  \qquad r\in\{1,2\}.
\end{equation}
Since by (\ref{eq:allowance-set}), the set  $\mathcal E$ is compact and the function $\Phi_r$ is  continuous, $v_r^\star$ is well-defined for $r\in\{1,2\}.$
The following theorem states the admissibility criterion and the
construction above, and establishes the equivalence with the original
approximation problems \eqref{eq:original-l1} and \eqref{eq:original-l2}.

\begin{restatable}{theorem}{theoremallowancereformulation}
\label{thm:allowance-reformulation}
For every $\eta\in[0,1]^{n\times1}$, we have
\begin{equation}\label{eq:allowance-membership}
  \eta\in\mathcal E
  \quad\Longleftrightarrow\quad
  \underline b(\eta)\leq F(\overline b(\eta)).
\end{equation}

\noindent If $\eta\in\mathcal E$, define
\begin{equation}\label{eq:recovery-map}
\begin{aligned}
  x^\eta
  &:=A^t\godel\overline b(\eta)
    =e(\overline b(\eta)),\\
  c^\eta
  &:=A\maxmin x^\eta
    =F(\overline b(\eta)).
\end{aligned}
\end{equation}
Then $c^\eta\in\mathcal C$ and
\begin{equation}\label{eq:recovery-error-bound}
  \lvert c^\eta-b\rvert\leq\eta.
\end{equation}
Thus, $x^\eta$ is a solution of the consistent system
$A\maxmin x=c^\eta$, and $c^\eta$ satisfies the componentwise error bounds
defined by $\eta$ with respect to the original right-hand side vector $b$. Moreover, the optimal values $v_r^\star$ defined in
\eqref{eq:allowance-optima} satisfy
\begin{equation}\label{eq:objective-scale-identities}
  \Delta_1=v_1^\star,
  \qquad
  \Delta_2=\sqrt{v_2^\star}.
\end{equation}
If $\eta_r^\star$ minimizes $\Phi_r$ over $\mathcal E$, then
\begin{equation}\label{eq:tight-optimal-recovery}
  \lvert c^{\eta_r^\star}-b\rvert=\eta_r^\star,
  \qquad r\in\{1,2\}.
\end{equation}
Consequently, $c^{\eta_1^\star}$ is an $L_1$ approximation of $b$ and
$c^{\eta_2^\star}$ is an $L_2$ approximation of $b$. Furthermore,
$x^{\eta_1^\star}$ attains the minimum in \eqref{eq:original-l1}, and
$x^{\eta_2^\star}$ attains the minimum in \eqref{eq:original-l2}.
\end{restatable}
\noindent The proof is given in \ref{subsec:proof:allowancereformulation}.

\noindent For a general admissible vector $\eta$, some components of the realized error vector $\lvert c^\eta-b\rvert$ may be smaller than their bounds. 
However, if $\eta_r^\star$ minimizes $\Phi_r$ over $\mathcal E$,
for $r\in\{1,2\}$,  
\eqref{eq:objective-scale-identities} and \eqref{eq:tight-optimal-recovery} show that $c^{\eta_r^\star}$
is an $L_r$ approximation of  $b$  and that $x^{\eta_r^\star}$ is an $L_r$ approximate solution
of the system $(S)$.

\noindent Since the criterion \eqref{eq:allowance-membership}
expresses admissibility in terms of the error-bound vector
$\eta$ alone, we can first minimize $\Phi_r$ over $\mathcal E$
and then use \eqref{eq:recovery-map} with $\eta=\eta_r^\star$
to construct $c^{\eta_r^\star}$ and $x^{\eta_r^\star}$.

\begin{example}
\label{ex:running}
We consider the max--min system $A\maxmin x=b$ with
\begin{equation}\label{eq:running-data}
  A=\begin{bmatrix}
       0.04&0.50&0.50\\
       0.33&0.35&0.94\\
       0.55&0.90&0.35
     \end{bmatrix},
  \qquad
  b=\begin{bmatrix}0.30\\0.42\\0.76\end{bmatrix}.
\end{equation}
\noindent To test whether this system is consistent, we first
compute $e(b)=A^t\godel b$ using \eqref{eq:greatestinput},
then evaluate the corresponding output
$F(b)=A\maxmin e(b)$ using \eqref{eq:F}. We obtain
\begin{equation}\label{eq:running-inconsistency}
  e(b)=\begin{bmatrix}1\\0.30\\0.30\end{bmatrix},
  \qquad
  F(b)=\begin{bmatrix}0.30\\0.33\\0.55\end{bmatrix}\neq b.
\end{equation}
Since $F(b)\neq b$, the consistency criterion
\eqref{eq:consistency-test} shows that the system has no solution.

\noindent Consider the error-bound vector
\[
  \bar\eta=(0.20,0,0)^t.
\]
Its lower and upper right-hand side vectors, defined in
\eqref{eq:box-endpoints}, are
\begin{equation}\label{eq:running-endpoints}
  \underline b(\bar\eta)
  =\begin{bmatrix}0.10\\0.42\\0.76\end{bmatrix},
  \qquad
  \overline b(\bar\eta)
  =\begin{bmatrix}0.50\\0.42\\0.76\end{bmatrix}.
\end{equation}
Applying \eqref{eq:recovery-map} to $\bar\eta$, we obtain the input
$x^{\bar\eta}=A^t\godel\overline b(\bar\eta)$ and the consistent
right-hand side vector $c^{\bar\eta}=A\maxmin x^{\bar\eta}$:
\begin{equation}\label{eq:running-recovery-preview}
  x^{\bar\eta}
  =\begin{bmatrix}1\\0.76\\0.42\end{bmatrix},
  \qquad
  c^{\bar\eta}
  =\begin{bmatrix}0.50\\0.42\\0.76\end{bmatrix}.
\end{equation}
Therefore,
\begin{equation}\label{eq:running-membership-check}
  \underline b(\bar\eta)
  \leq F(\overline b(\bar\eta))
  \leq\overline b(\bar\eta).
\end{equation}
By Theorem~\ref{thm:allowance-reformulation}, $\bar\eta\in\mathcal E$ and
$x^{\bar\eta}$ satisfies the corresponding componentwise error bounds. The
objective values are
\begin{equation}\label{eq:running-feasible-values}
  \Phi_1(\bar\eta)=0.20,
  \qquad
  \Phi_2(\bar\eta)=0.040.
\end{equation}
The optimality of $\bar\eta$ for both objectives will be established in
Example~\ref{ex:running-ordered-conditions}.
\end{example}

\section{Explicit conditions for admissible error-bound vectors}
\label{sec:ordered-conditions}

\noindent In this section, we derive explicit conditions for the
admissibility criterion given in \eqref{eq:allowance-membership},
namely
$\eta\in\mathcal E\Longleftrightarrow
\underline b(\eta)\leq F(\overline b(\eta))$,
established in Theorem~\ref{thm:allowance-reformulation}. We consider the inconsistent
max--min system $(S)$ defined in \eqref{eq:sys}. Our derivation uses an
ordering of its equations according to the components of the right-hand
side vector. We first show that reordering the equations preserves
both the optimal value and the vectors $x$ attaining it for each
of the $L_1$ and $L_2$ approximation problems
\eqref{eq:original-l1} and \eqref{eq:original-l2}.
We also show that an error-bound vector $\eta$ is admissible
for the original system if and only if the vector obtained
by reordering its components in the same way as the equations
is admissible for the reordered system. \\
\smallskip
\noindent \noindent Let $\pi:\{1,\ldots,n\}\to\{1,\ldots,n\}$
be a permutation of the equation index set
$I=\{1,\ldots,n\}$. For every $c\in [0,   1]^{n \times 1}$, set $c^\pi:=[c_{\pi(i)}]_{i\in I}$ and define the reordered matrix and right-hand side vector by
\[
  A^\pi:=[a_{\pi(i)j}]_{i\in I,\,j\in J},
  \qquad
  b^\pi:=[b_{\pi(i)}]_{i\in I}.
\]  
Then for $\eta,  c\in [0,   1]^{n \times 1}$ and $x\in[0,1]^{m\times1}$, we have
\[
  \lvert A\maxmin x-b\rvert\leq\eta
  \,\,\Longleftrightarrow\,\,
  \lvert A^\pi\maxmin x-b^\pi\rvert\leq\eta^\pi\quad \text{and} \quad 
  A\maxmin x =c\,\,\Longleftrightarrow\,\,A^\pi\maxmin x = c^\pi.
\]

\noindent Let $\mathcal E^\pi$ and $\mathcal C^\pi$
be defined as in \eqref{eq:allowance-set} and \eqref{eq:setC},
respectively, with $A$ and $b$ replaced by $A^\pi$ and $b^\pi$. 
Thus, $\mathcal E^\pi$ is the set of admissible error-bound vectors
for the reordered system $A^\pi\maxmin x=b^\pi$, and
$\mathcal C^\pi$ is the set of right-hand side vectors that define
consistent max--min systems with matrix $A^\pi$.
The preceding identities give
\[
  \mathcal E^\pi
  =
  \{\eta^\pi\mid\eta\in\mathcal E\} \quad \text{and} \quad \mathcal C^\pi
  =
  \{c^\pi\mid c\in\mathcal C\}.
\]
\noindent Thus, for every $\eta\in[0,1]^{n\times1}$,
\[
  \eta\in\mathcal E
  \quad\Longleftrightarrow\quad
  \eta^\pi\in\mathcal E^\pi.
\]
In other words, $\eta$ is admissible for $A\maxmin x=b$
exactly when the reordered vector
$\eta^\pi=[\eta_{\pi(i)}]_{i\in I}$ is admissible for
$A^\pi\maxmin x=b^\pi$.\\
Moreover, for every $\eta \in [0,  1]^{n \times 1}$,  $x \in [0,  1]^{m \times 1}$ and  $r\in\{1,  2\}$
\[
  \Phi_r(\eta^\pi)=\Phi_r(\eta)\quad \text{and} \quad \Vert A\maxmin x - b\Vert_r = 
  \Vert A^\pi\maxmin x - b^\pi\Vert_r
   .
\]
Thus, {\it reordering the equations preserves the optimal values and the
$L_1$ and $L_2$ approximate solutions in the input space.}

\noindent 
In the following, by reordering the equations of our system,  we may suppose that the equations are indexed so that
\begin{equation}\label{eq:ordered-target}
  b_1\leq b_2\leq\cdots\leq b_n.
\end{equation}

\noindent \noindent In Subsection~\ref{subsec:expanding-criterion}, we use
the ordering \eqref{eq:ordered-target} and the componentwise formula
for $F$ in \eqref{eq:F-components} to rewrite the admissibility
criterion given in \eqref{eq:allowance-membership}, namely
$\eta\in\mathcal E\Longleftrightarrow
\underline b(\eta)\leq F(\overline b(\eta))$,
as explicit conditions on $\eta$, stated in
\eqref{eq:raw-rowwise-membership}. We then derive explicit forms of the admissibility
criterion \eqref{eq:allowance-membership} in
Theorem~\ref{thm:ordered-characterization} and
Corollaries~\ref{cor:reduced-T} and
\ref{cor:reduced-rowwise-membership}.
These equivalent formulations will be used in the next section
to represent the admissible error-bound set $\mathcal E$
as a finite union of polytopes.

\subsection{Admissibility conditions for each equation}
\label{subsec:expanding-criterion}

\noindent Fix $\eta\in[0,1]^{n\times1}$ and an equation $i\in I$. The $i$th component of the admissibility criterion
$\underline b(\eta)\leq F(\overline b(\eta))$ in
\eqref{eq:allowance-membership} is
\[
  \underline b_i(\eta_i)
  \leq
  F(\overline b(\eta))_i.
\]
Substituting $c=\overline b(\eta)$ into \eqref{eq:F-components} gives
\[
  F(\overline b(\eta))_i
  =
  \max_{j\in J}
  \min\left\{
    a_{ij},
    \min_{k\in I}
    \bigl(a_{kj}\rightarrow_G\overline b_k(\eta_k)\bigr)
  \right\}.
\]
Because the outer operation is a maximum, the inequality
$\underline b_i(\eta_i)\leq F(\overline b(\eta))_i$
holds exactly when there exists a column index $j\in J$
satisfying
\begin{equation}\label{eq:one-column-start}
  \underline b_i(\eta_i)\leq a_{ij}
  \qquad \text{ and }  \qquad 
  \underline b_i(\eta_i)
  \leq a_{kj}\rightarrow_G\overline b_k(\eta_k)
  \quad(k\in I).
\end{equation}

\noindent The inequalities
$\underline b_i(\eta_i)\leq
a_{kj}\rightarrow_G\overline b_k(\eta_k)$
in \eqref{eq:one-column-start} are automatically satisfied
for $k\geq i$. Indeed, the definitions
$\underline b_i(\eta_i)=\max\{b_i-\eta_i,0\}$ and
$\overline b_k(\eta_k)=\min\{b_k+\eta_k,1\}$
in \eqref{eq:box-endpoints}, together with the ordering
in \eqref{eq:ordered-target}, give
\begin{equation}\label{eq:later-tests-automatic}
  \underline b_i(\eta_i)
  \leq b_i
  \leq b_k
  \leq\overline b_k(\eta_k)
  \qquad(k\geq i).
\end{equation}
Moreover, \eqref{eq:godelimp} gives
$u\rightarrow_G v\geq v$ for all $u,v\in[0,1]$.
Together with \eqref{eq:later-tests-automatic}, this yields
\[
  a_{kj}\rightarrow_G\overline b_k(\eta_k)
  \geq\overline b_k(\eta_k)
  \geq\underline b_i(\eta_i)
  \qquad(k\geq i,\ j\in J).
\]

\noindent Thus, under the ordering
\eqref{eq:ordered-target}, the inequality
$\underline b_i(\eta_i)\leq F(\overline b(\eta))_i$
holds exactly when there exists a column index $j\in J$
satisfying
\begin{equation}\label{eq:one-column-ordered}
  \underline b_i(\eta_i)\leq a_{ij}
  \qquad\text{and}\qquad
  \underline b_i(\eta_i)
  \leq a_{kj}\rightarrow_G\overline b_k(\eta_k)
  \quad\text{for all }k<i.
\end{equation}

\noindent We now rewrite the inequalities in
\eqref{eq:one-column-ordered} directly in terms of the
error bounds $\eta_1,\ldots,\eta_i$.\\
For $i\in I$, $j\in J$, and $1\leq k<i\leq n$, define
\begin{align}
  \beta_{ij}
  &:=(b_i-a_{ij})^+,
  \label{eq:beta-definition}\\
  d_{ki}
  &:=b_i-b_k.
  \label{eq:d-definition}
\end{align}
The value $d_{ki}$ is nonnegative by \eqref{eq:ordered-target}.\\
\noindent Since $a_{ij}\geq0$ and $\eta_i\geq0$,
\[
  \underline b_i(\eta_i)\leq a_{ij}
  \quad\Longleftrightarrow\quad
  b_i-\eta_i\leq a_{ij}
  \quad\Longleftrightarrow\quad
  \eta_i\geq(b_i-a_{ij})^+=\beta_{ij}.
\]
For every $k<i$, the definition of the G\"odel implication
in \eqref{eq:godelimp} gives
\begin{align*}
  \underline b_i(\eta_i)
  \leq a_{kj}\rightarrow_G\overline b_k(\eta_k)
  \quad\Longleftrightarrow\quad&
  a_{kj}\leq\overline b_k(\eta_k)
  \quad\text{or}\quad
  \underline b_i(\eta_i)\leq\overline b_k(\eta_k)\\
  \quad\Longleftrightarrow\quad&
  \eta_k\geq(a_{kj}-b_k)^+
  \quad\text{or}\quad
  \eta_k+\eta_i\geq d_{ki}.
\end{align*}
\noindent Applying these equivalences to every equation gives the following
characterization of the admissible error-bound vectors
$\eta\in\mathcal E$.
\begin{restatable}{proposition}{propositionrawrowcondition}
\label{prop:raw-row-condition}
For every $\eta\in[0,1]^{n\times1}$,
\begin{equation}\label{eq:raw-rowwise-membership}
  \eta\in\mathcal E
  \quad\Longleftrightarrow\quad
  \left\{
  \begin{array}{l}
    \text{for every }i\in I\text{ there exists }j\in J\text{ such that}\\[1mm]
    \eta_i\geq\beta_{ij},\quad\text{and, for every }k<i,\\[1mm]
    \eta_k\geq(a_{kj}-b_k)^+
    \quad\text{or}\quad
    \eta_k+\eta_i\geq d_{ki}.
  \end{array}
  \right.
\end{equation}
\end{restatable}
\noindent The proof is given in \ref{subsec:proof:rawrowcondition}. When $i=1$, no
condition indexed by $k<i$ is present.
\smallskip

\noindent For equation $i$ and a selected
column index $j\in J$, \eqref{eq:raw-rowwise-membership}
requires $\eta_i\geq\beta_{ij}$ and, for every $k<i$,
\[
  \eta_k\geq(a_{kj}-b_k)^+
  \quad\text{or}\quad
  \eta_k+\eta_i\geq d_{ki}.
\]
We refer to $\eta_k+\eta_i\geq d_{ki}$ as the pair-sum
inequality associated with $(k,i)$.

\noindent We have the implication
\[
  \bigl[
    \eta_i\geq\beta_{ij}
    \;\text{and}\;
    \eta_k\geq(d_{ki}-\beta_{ij})^+
  \bigr]
  \quad\Longrightarrow\quad
  \eta_k+\eta_i\geq d_{ki}.
\]
\noindent Indeed, by adding the lower bounds
$\beta_{ij}$ on $\eta_i$ and
$(d_{ki}-\beta_{ij})^+$ on $\eta_k$, we obtain
\[
  \eta_k+\eta_i
  \geq(d_{ki}-\beta_{ij})^++\beta_{ij}
  =\max\{d_{ki},\beta_{ij}\}
  \geq d_{ki}.
\]
\noindent Consequently, given that
$\eta_i\geq\beta_{ij}$ holds, we have
\[
\begin{aligned}
  \bigl[
    \eta_k\geq(a_{kj}-b_k)^+
    \;\text{or}\;
    \eta_k+\eta_i\geq d_{ki}
  \bigr]
  \!\Longleftrightarrow\!
  \bigl[
    \eta_k\geq(a_{kj}-b_k)^+
    \;\text{or}\;
    \eta_k\geq(d_{ki}-\beta_{ij})^+
    \;\text{or}\;
    \eta_k+\eta_i\geq d_{ki}
  \bigr].
\end{aligned}
\]
On the right-hand side of the above equivalence,
the first two alternatives are lower bounds on the same
component $\eta_k$. At least one holds exactly when
$\eta_k$ is at least the smaller of their thresholds.
We therefore define
\begin{equation}\label{eq:q-definition}
  q_{kij}
  :=
  \min\bigl\{(a_{kj}-b_k)^+,
             (d_{ki}-\beta_{ij})^+\bigr\},
  \qquad 1\leq k<i\leq n,
  \quad j\in J.
\end{equation}
The original disjunction
$\eta_k\geq(a_{kj}-b_k)^+$ or
$\eta_k+\eta_i\geq d_{ki}$ in
\eqref{eq:raw-rowwise-membership} can therefore be written
as $\eta_k\geq q_{kij}$ or
$\eta_k+\eta_i\geq d_{ki}$.\\
The following proposition states this equivalence.

\begin{restatable}{proposition}{propositionshortenedalternative}
\label{prop:shortened-alternative}
Fix $1\leq k<i\leq n$ and $j\in J$.
Let $\eta_i,\eta_k\in[0,1]$ and assume that
$\eta_i\geq\beta_{ij}$. Then
\begin{equation}\label{eq:shortened-alternative}
  \eta_k\geq(a_{kj}-b_k)^+
  \quad\text{or}\quad
  \eta_k+\eta_i\geq d_{ki}
  \quad\Longleftrightarrow\quad
  \eta_k\geq q_{kij}
  \quad\text{or}\quad
  \eta_k+\eta_i\geq d_{ki}.
\end{equation}
\noindent More precisely, when $\eta_i\geq\beta_{ij}$ is imposed, the
additional condition takes the form indicated in the following table:
\begin{equation}\label{eq:three-q-cases}
\begin{array}{@{}c|l@{}}
\toprule
\text{value of }q_{kij}
&\text{equivalent additional condition}\\
\midrule
q_{kij}=0
&\text{no additional condition}\\[1mm]
q_{kij}=(d_{ki}-\beta_{ij})^+>0
&\eta_k+\eta_i\geq d_{ki}\\[1mm]
0<q_{kij}<(d_{ki}-\beta_{ij})^+
&\eta_k\geq q_{kij}
 \ \text{or}\ 
 \eta_k+\eta_i\geq d_{ki}\\
\bottomrule
\end{array}
\end{equation}
\end{restatable}
\noindent The proof is given in
\ref{subsec:proof:shortenedalternative}.
\noindent The third row of \eqref{eq:three-q-cases} is the only
case that still contains a disjunction.

\subsection{Admissibility in terms of lower bounds}
\noindent Fix $1\leq k<i\leq n$ and
$j\in J$. We now rewrite the disjunction
$\eta_k\geq q_{kij}$ or $\eta_k+\eta_i\geq d_{ki}$
in \eqref{eq:shortened-alternative} as a lower bound
on $\eta_i$ for each fixed value of $\eta_k$. Two situations arise:
\begin{itemize}
    \item If $\eta_k\geq q_{kij}$, the disjunction
$\eta_k\geq q_{kij}$ or $\eta_k+\eta_i\geq d_{ki}$
holds for every $\eta_i\in[0,1]$.
The smallest nonnegative value of $\eta_i$ satisfying
the disjunction is therefore $0$.
\item If $\eta_k<q_{kij}$, the pair-sum inequality $\eta_k+\eta_i\geq d_{ki}$ must hold,
which is equivalent to $\eta_i\geq d_{ki}-\eta_k$.
The smallest allowed value is then $d_{ki}-\eta_k$.
\end{itemize}

\noindent For each fixed value of $\eta_k$,
we denote by $\psi_{kij}(\eta_k)$ the smallest value of
$\eta_i\in[0,1]$ satisfying the disjunction
$\eta_k\geq q_{kij}$ or $\eta_k+\eta_i\geq d_{ki}$.
The function $\psi_{kij}$ is defined  on $[0 , 1]$ by
\begin{equation}\label{eq:psi-definition}
  \psi_{kij}(t)
  :=
  \begin{cases}
    d_{ki}-t,&0\leq t<q_{kij},\\
    0,&q_{kij}\leq t\leq1.
  \end{cases}
\end{equation}
Thus, for all $\eta_i,\eta_k\in[0,1]$,
\begin{equation}\label{eq:psi-equivalence}
  \eta_i\geq\psi_{kij}(\eta_k)
  \quad\Longleftrightarrow\quad
  \eta_k\geq q_{kij}
  \quad\text{or}\quad
  \eta_k+\eta_i\geq d_{ki}.
\end{equation}

\noindent  For equation $i$ and a fixed
column index $j\in J$, Proposition~\ref{prop:shortened-alternative}
and \eqref{eq:psi-equivalence} give the following equivalence:
\begin{equation}\label{eq:column-lower-bound-equivalence}
    \left\{
  \begin{array}{l}
    \eta_i\geq\beta_{ij},\\[1mm]
    \text{for every }k<i,\\
    \eta_k\geq(a_{kj}-b_k)^+
    \;\text{or}\;
    \eta_k+\eta_i\geq d_{ki}
  \end{array}
  \right.
  \quad\Longleftrightarrow\quad
  \left\{
  \begin{array}{l}
    \eta_i\geq\beta_{ij},\\[1mm]
    \eta_i\geq\psi_{kij}(\eta_k)
    \quad\text{for every }k<i.
  \end{array}
  \right.
\end{equation}
\noindent We now construct a lower bound
$T_i$ on each $\eta_i$.
The inequality $\eta_i\geq T_i$ will hold exactly when
there exists a column index $j\in J$ for which all the
inequalities on the right-hand side of
\eqref{eq:column-lower-bound-equivalence} hold.
For $i\geq2$, $T_i$ is a function of the preceding
components $\eta_1,\ldots,\eta_{i-1}$.
These bounds will allow us to rewrite the admissibility
criterion in \eqref{eq:raw-rowwise-membership}.

\noindent For the first equation,
the right-hand side of
\eqref{eq:column-lower-bound-equivalence} reduces to
$\eta_1\geq\beta_{1j}$.
We denote this lower bound by $T_{1j}$ and take
the minimum over $j\in J$ to obtain $T_1$:
\begin{equation}\label{eq:T1j-definition}
  T_{1j}:=\beta_{1j},
  \qquad
  T_1:=\min_{j\in J}T_{1j}
      =\min_{j\in J}\beta_{1j}.
\end{equation}
\noindent Thus, $\eta_1\geq T_1$ holds exactly when
$\eta_1\geq\beta_{1j}$ for at least one column index
$j\in J$, as required for the first equation in
\eqref{eq:raw-rowwise-membership}.\\
\noindent For an equation $i\geq2$,
fix the preceding components $\eta_1,\ldots,\eta_{i-1}$
and a column index $j\in J$.
The fixed index $j$ gives the bound $\beta_{ij}$ on
$\eta_i$, while the bounds $\psi_{kij}(\eta_k)$ also
depend on the preceding values $\eta_k$, for $k<i$.
The inequalities on the right-hand side of
\eqref{eq:column-lower-bound-equivalence} must hold
simultaneously, so the smallest value of $\eta_i$
satisfying them is the maximum of these lower bounds.
We denote this maximum by
\begin{equation}\label{eq:Tij-definition}
  T_{ij}(\eta_1,\ldots,\eta_{i-1})
  :=
  \max\bigl\{
    \beta_{ij},
    \psi_{1ij}(\eta_1),\ldots,
    \psi_{i-1,i,j}(\eta_{i-1})
  \bigr\}.
\end{equation}

\noindent For equation $i$, the condition
in \eqref{eq:raw-rowwise-membership} is thus equivalent to
$\eta_i\geq T_{ij}(\eta_1,\ldots,\eta_{i-1})$
for at least one column index $j\in J$.
Taking the minimum over these indices gives the required
lower bound on $\eta_i$:
\begin{equation}\label{eq:Ti-definition}
  T_i(\eta_1,\ldots,\eta_{i-1})
  :=
  \min_{j\in J}
  T_{ij}(\eta_1,\ldots,\eta_{i-1}).
\end{equation}

\noindent The following theorem gives
an equivalent form of the admissibility criterion
\eqref{eq:raw-rowwise-membership} in terms of the
lower bounds $T_1,\ldots,T_n$.

\begin{restatable}{theorem}{theoremorderedcharacterization}
\label{thm:ordered-characterization}
For every $\eta\in[0,1]^{n\times1}$,
\begin{equation}\label{eq:ordered-characterization}
  \eta\in\mathcal E
  \quad\Longleftrightarrow\quad
  \eta_1\geq T_1
  \quad\text{and}\quad
  \eta_i\geq T_i(\eta_1,\ldots,\eta_{i-1})
  \quad(i=2,\ldots,n).
\end{equation}
\end{restatable}
\noindent The proof is given in \ref{subsec:proof:ordered-characterization}.

\begin{remark}
\label{rem:not-sequential}
Choosing $\eta_1=T_1$ and then
$\eta_i=T_i(\eta_1,\ldots,\eta_{i-1})$ for
$i=2,\ldots,n$ produces an admissible error-bound vector
by \eqref{eq:ordered-characterization}.
However, this procedure does not guarantee a minimum
of $\Phi_1$ or $\Phi_2$ over $\mathcal E$.
This motivates optimizing all components of $\eta$ jointly
under the conditions in \eqref{eq:ordered-characterization}.
\end{remark}

\subsection{Reducing the column index set for each equation}

\noindent Theorem~\ref{thm:ordered-characterization}
characterizes the admissible error-bound vectors using the
lower bounds $T_i$. By \eqref{eq:T1j-definition} and
\eqref{eq:Ti-definition}, each $T_i$ is the minimum of
$T_{ij}$ over $j\in J$.
We now show that, for each equation $i$, this minimum can
be restricted to a nonempty subset
$J_i^{\mathrm{red}}\subseteq J$ 
while preserving the value of $T_i$ for every
$(\eta_1,\ldots,\eta_{i-1})\in[0,1]^{i-1}$,
and hence preserving the admissibility criterion.

\noindent For an equation $i\geq2$,
suppose that two distinct column indices $j,j'\in J$
satisfy
\[
  T_{ij'}(\eta_1,\ldots,\eta_{i-1})
  \leq T_{ij}(\eta_1,\ldots,\eta_{i-1})
\]
for every
$(\eta_1,\ldots,\eta_{i-1})\in[0,1]^{i-1}$. Then, for every
$(\eta_1,\ldots,\eta_{i-1})\in[0,1]^{i-1}$, we have
\[
  \eta_i\geq T_{ij}(\eta_1,\ldots,\eta_{i-1})
  \quad\Longrightarrow\quad
  \eta_i\geq T_{ij'}(\eta_1,\ldots,\eta_{i-1}).
\]
Thus, $T_i$ can be computed by taking
the minimum over $J\setminus\{j\}$, which still contains
$j'$, and $T_i$ has the same value as when the minimum
is taken over $J$.
For the first equation $i=1$, the same argument applies to
the constants $T_{1j'}=\beta_{1j'}$ and
$T_{1j}=\beta_{1j}$.

\noindent We now give an exact test for this comparison
using only the data $\beta_{ij}$, $d_{ki}$ and $q_{kij}$, defined in
\eqref{eq:beta-definition}, \eqref{eq:d-definition}  and \eqref{eq:q-definition},
respectively.

\noindent For $i\in I$ and $j',j\in J$, define
\begin{equation}\label{eq:dominance-data-condition}
  D_i(j',j)
  :=
  \begin{cases}
    1,
    &\begin{aligned}
       &\beta_{ij'}\leq\beta_{ij},\quad\text{and}\\[-1mm]
       &\text{for every }k<i,\quad
        q_{kij'}\leq q_{kij}
        \quad\text{or}\quad
        q_{kij}=(d_{ki}-\beta_{ij})^+,
     \end{aligned}\\[5mm]
    0,&\text{otherwise}.
  \end{cases}
\end{equation}
For $i=1$, no condition is indexed by $k<i$; hence,
$D_1(j',j)=1$ exactly when $\beta_{1j'}\leq\beta_{1j}$. 

\begin{restatable}{proposition}{propositioncolumndominance}
\label{prop:column-dominance}
For every $i\in I$ and $j',j\in J$,
\begin{equation}\label{eq:dominance-equivalence}
\begin{aligned}
  D_i(j',j)=1
  \quad\Longleftrightarrow\quad&
  T_{ij'}(\eta_1,\ldots,\eta_{i-1})
  \leq T_{ij}(\eta_1,\ldots,\eta_{i-1})\\
  &\text{for every }(\eta_1,\ldots,\eta_{i-1})
  \in[0,1]^{i-1}.
\end{aligned}
\end{equation}
For $i=1$, the right-hand side of
\eqref{eq:dominance-equivalence} is understood as
$T_{1j'}\leq T_{1j}$, since these bounds are constants.
\end{restatable}
\noindent The proof is given in \ref{subsec:proof:columndominance}.

\noindent
Let $j'$ and $j$ be indices in the set $J$. We say that $j'$ \emph{strictly dominates} $j$ for equation $i$ when
\begin{equation}\label{eq:strict-dominance}
  D_i(j',j)=1,
  \qquad
  D_i(j,j')=0.
\end{equation}
The indices $j'$ and $j$ are said to be equivalent w.r.t  equation
$i$ if  
 \begin{equation}\label{eq:equal-row-functions}
  D_i(j',j)=D_i(j,j')=1.
\end{equation}

\begin{definition}
\label{def:reduced-columns}
For each equation $i$, define the set of indices that are not strictly
dominated:
\begin{equation}\label{eq:Jred0-definition}
  J_i^{\mathrm{red},0}
  :=
  \left\{j\in J\,\mid \, 
    \{j'\in J \,\mid \,
      D_i(j',j)=1,\ D_i(j,j')=0\}=\varnothing
  \right\}.
\end{equation}
For $j\in J_i^{\mathrm{red},0}$, define its equivalence class by
\begin{equation}\label{eq:undominated-equivalence-class}
  [j]_i
  :=
  \{j'\in J_i^{\mathrm{red},0}\,\mid \,
    D_i(j',j)=D_i(j,j')=1\}.
\end{equation}
Finally, choose the smallest index as the representative of each equivalence
class:
\begin{equation}\label{eq:Jred-definition}
  J_i^{\mathrm{red}}
  :=
  \{\min[j]_i \,\mid \,j\in J_i^{\mathrm{red},0}\}.
\end{equation}
\end{definition}
\noindent The following corollary shows that each reduced set
$J_i^{\mathrm{red}}$ is nonempty and that replacing $J$ by
$J_i^{\mathrm{red}}$ leaves the lower bound $T_i$ unchanged,
thereby preserving the characterization of admissible
error-bound vectors.
\begin{restatable}{corollary}{corollaryreducedT}
\label{cor:reduced-T}
For every $i\in I$, the sets $J_i^{\mathrm{red},0}$ and
$J_i^{\mathrm{red}}$ are nonempty. More precisely, for every $j\in J$, there
exists $j'\in J_i^{\mathrm{red},0}$ such that
\begin{equation}\label{eq:undominated-cover}
  D_i(j',j)=1.
\end{equation}
The representative
$\bar j:=\min[j']_i\in J_i^{\mathrm{red}}$ then satisfies
\begin{equation}\label{eq:reduced-cover}
  D_i(\bar j,j)=1.
\end{equation}
Moreover,
\begin{align}
  T_1
  &=\min_{j\in J_1^{\mathrm{red}}}\beta_{1j},
  \label{eq:reduced-T1}\\
  T_i(\eta_1,\ldots,\eta_{i-1})
  &=\min_{j\in J_i^{\mathrm{red}}}
    T_{ij}(\eta_1,\ldots,\eta_{i-1}) \quad \text{for $i\geq 2 $ and  all $(\eta_1 , \dots, \eta_{i-1})\in [0 , 1]^{i -1}$}
  \label{eq:reduced-Ti}
\end{align}
\noindent 
\end{restatable}
\noindent The proof is given in \ref{subsec:proof:reducedT}.

\noindent 
The sets $J_i^{\mathrm{red}}$ of retained
column indices may differ from one equation to another.\\
This reduction simplifies the conditions defining $\mathcal E$
(see \eqref{eq:allowance-set}): 
for every
$\eta\in[0,1]^{n\times1}$, the admissibility criterion
in Theorem~\ref{thm:ordered-characterization}
can be written as
\[
  \eta\in\mathcal E
  \quad\Longleftrightarrow\quad
  \left\{
  \begin{aligned}
    \eta_1
    &\geq \min_{j\in J_1^{\mathrm{red}}}\beta_{1j},\\[1mm]
    \eta_i
    &\geq \min_{j\in J_i^{\mathrm{red}}}
      T_{ij}(\eta_1,\ldots,\eta_{i-1}),
      \quad(i \geq 2).
  \end{aligned}
  \right.
\]

\subsection{Admissibility using the reduced column index sets}

\noindent Theorem~\ref{thm:ordered-characterization}
characterizes admissibility using the lower bounds $T_i$,
each obtained by taking the minimum of $T_{ij}$ over $j\in J$.
Corollary~\ref{cor:reduced-T} gives an equivalent form in which,
for each equation $i$, this minimum is restricted to the
retained column indices $J_i^{\mathrm{red}}$ defined in
\eqref{eq:Jred-definition}.

\noindent We now use the three cases in
\eqref{eq:three-q-cases}, established in
Proposition~\ref{prop:shortened-alternative}, to describe
the admissibility conditions associated with the retained
column indices.
In the next section, we will use the resulting criterion
to represent the admissible error-bound set $\mathcal E$
as a finite union of polytopes.

\noindent For equation $i$, fix a retained column index
$s\in J_i^{\mathrm{red}}$ and impose $\eta_i\geq\beta_{is}$.
For each preceding equation $k<i$, the additional
condition is determined as follows:
\begin{itemize}
  \item If $q_{kis}=0$, no additional condition is required
  for the pair $(k,i)$.

  \item If $q_{kis}=(d_{ki}-\beta_{is})^+>0$, we require
  the linear inequality
  $\eta_k+\eta_i\geq d_{ki}$.

  \item If $0<q_{kis}<(d_{ki}-\beta_{is})^+$, we require
  the disjunction
  $\eta_k\geq q_{kis}
    \text{ or }
    \eta_k+\eta_i\geq d_{ki}.$
\end{itemize}

\noindent 
For each $k<n$, we collect the distinct thresholds occurring
in the third case, for all later equations $i>k$ and their
retained column indices $s\in J_i^{\mathrm{red}}$:
\begin{equation}\label{eq:threshold-value-set}
  \mathcal T_k
  :=
  \left\{
    q_{kis} \,\mid \,
    \begin{array}{l}
      i=k+1,\ldots,n,\quad s\in J_i^{\mathrm{red}},\\[-1mm]
      0<q_{kis}<(d_{ki}-\beta_{is})^+
    \end{array}
  \right\}.
\end{equation}
If $\mathcal T_k\neq\varnothing$, denote its elements
in increasing order by
\begin{equation}\label{eq:ordered-threshold-list}
  0<\tau_{k1}<\cdots<\tau_{kL_k},
  \qquad L_k:=|\mathcal T_k|.
\end{equation}
If $\mathcal T_k=\varnothing$, set $L_k=0$.

\noindent These thresholds will serve as possible lower
bounds on $\eta_k$ in the next section.
We also include the value $0$, corresponding to the
nonnegativity bound $\eta_k\geq0$.
To index these values, define
\begin{equation}\label{eq:zero-threshold-level}
\begin{aligned}
  \tau_{k0}
  &:=0,\\[1mm]
  \mathcal H_k
  &:=\{0,1,\ldots,L_k\},
  \qquad
  \mathcal H_k^{+}:=\mathcal H_k\setminus\{0\},\\[1mm]
  \mathcal H
  &:=\prod_{k=1}^{n-1}\mathcal H_k,
  \qquad
  \text{with }\mathcal H=\{\emptyset\}
  \text{ when }n=1.
\end{aligned}
\end{equation}

\noindent A level $\ell\in\mathcal H_k$ identifies the
lower bound $\eta_k\geq\tau_{k\ell}$.
Level $0$ corresponds to $\eta_k\geq0$, while the levels
in $\mathcal H_k^{+}$ correspond to strictly positive thresholds.
The Cartesian product $\mathcal H$ describes all choices of
one level for each component $\eta_k$ with $k<n$.

\noindent We now introduce subsets of retained
column indices to state the admissibility criterion.
For each pair $1\leq k<i\leq n$, we partition the indices in
$J_i^{\mathrm{red}}$ according to the three cases in
\eqref{eq:three-q-cases}
(in the third case, the threshold $q_{kis}$ belongs to
$\mathcal T_k$):
\begin{align}
  \mathcal J^0_{ki}
  &:=
  \{s\in J_i^{\mathrm{red}} \mid  q_{kis}=0\},
  \label{eq:zero-column-set}\\
  \mathcal J^{\mathrm{end}}_{ki}
  &:=
  \{s\in J_i^{\mathrm{red}}\mid
    q_{kis}=(d_{ki}-\beta_{is})^+>0\},
  \label{eq:endpoint-column-set}\\
  \mathcal J^{\mathrm{str}}_{ki\ell}
  &:=
  \{s\in J_i^{\mathrm{red}}\mid 
    q_{kis}=\tau_{k\ell},\
    0<q_{kis}<(d_{ki}-\beta_{is})^+\},
  \quad \ell=1,\ldots,L_k.
  \label{eq:strict-column-set}
\end{align}

\noindent These sets form the following  partition of the set $J_i^{\mathrm{red}}$:
\begin{equation}\label{eq:column-case-partition}
  J_i^{\mathrm{red}}
  =
  \mathcal J^0_{ki}
  \mathbin{\cup}
  \mathcal J^{\mathrm{end}}_{ki}
  \mathbin{\cup}
  \bigcup_{\ell \in \mathcal H_k^{+}}
  \mathcal J^{\mathrm{str}}_{ki\ell}.
\end{equation}
If
$s\in\mathcal J^0_{ki}$, no additional condition involving $(k,i)$ is
required. If $s\in\mathcal J^{\mathrm{end}}_{ki}$, the pair-sum inequality
$\eta_k+\eta_i\geq d_{ki}$ is required. Finally, if
$s\in\mathcal J^{\mathrm{str}}_{ki\ell}$, the condition is
$\eta_k\geq\tau_{k\ell}
  \text{ or }
  \eta_k+\eta_i\geq d_{ki}$.

\noindent Combining the formulas for $T_i$
in \eqref{eq:reduced-T1}--\eqref{eq:reduced-Ti} with the
partition of $J_i^{\mathrm{red}}$ in
\eqref{eq:column-case-partition} gives the following
criterion for membership in the admissible error-bound
set $\mathcal E$, defined in \eqref{eq:allowance-set}.

\begin{restatable}{corollary}{corollaryreducedrowwise}
\label{cor:reduced-rowwise-membership}
For $\eta\in[0,1]^{n\times1}$, the following conditions are equivalent:
\begin{enumerate}
\item $\eta\in\mathcal E$;
\item for every $i\in I$, there exists $j\in J_i^{\mathrm{red}}$ such that
      \begin{equation}\label{eq:reduced-witness-lower}
        \eta_i\geq\beta_{ij},
      \end{equation}
      and, for every $1 \leq k<i \leq n$,
      \begin{enumerate}[label=(\alph*),leftmargin=2.4em]
      \item if $j\in\mathcal J^0_{ki}$, no additional condition is required;
      \item if $j\in\mathcal J^{\mathrm{end}}_{ki}$, then
            \begin{equation}\label{eq:reduced-endpoint-condition}
              \eta_k+\eta_i\geq d_{ki};
            \end{equation}
      \item if $j\in\mathcal J^{\mathrm{str}}_{ki\ell}$, where $\ell\in \mathcal H_k^{+}$, then
            \begin{equation}\label{eq:reduced-strict-alternative}
              \eta_k\geq\tau_{k\ell}
              \quad\text{or}\quad
              \eta_k+\eta_i\geq d_{ki}.
            \end{equation}
      \end{enumerate}
\end{enumerate}
\end{restatable}
\noindent The proof is given in
\ref{subsec:proof:reducedrowwise}. For a fixed equation $i$, the same
column index $j\in J_i^{\mathrm{red}}$ is used in
\eqref{eq:reduced-witness-lower} and in all the
conditions associated with the preceding equations
$k<i$.
The selected index $j$ may differ from one equation
to another.

\begin{example}
\label{ex:running-ordered-conditions}
We continue Example~\ref{ex:running} to illustrate the explicit
admissibility conditions and the reduction of the column index sets.
We then prove that
$\bar\eta=(0.20,0,0)^t$ minimizes both objectives $\Phi_1$ and $\Phi_2$
defined in \eqref{eq:allowance-objectives}.
Since $b=(0.30,0.42,0.76)^t$ already has increasing components,
no reordering of the equations is needed.

\noindent From the definitions of $\beta_{ij}=(b_i-a_{ij})^+$ and
$d_{ki}=b_i-b_k$ in \eqref{eq:beta-definition} and
\eqref{eq:d-definition}, we obtain
\begin{equation}\label{eq:running-beta}
  [\beta_{ij}]
  =\begin{bmatrix}
     0.26&0&0\\
     0.09&0.07&0\\
     0.21&0&0.41
   \end{bmatrix},
\end{equation}
and $d_{12}=0.12$, $d_{13}=0.46$, $d_{23}=0.34$.

\noindent The thresholds
$q_{kij}=\min\{(a_{kj}-b_k)^+,(d_{ki}-\beta_{ij})^+\}$,
defined in \eqref{eq:q-definition}, have the following values for each pair of
equations $k<i$ and each column index $j$:
\begin{equation}\label{eq:running-q}
\begin{array}{@{}c|ccc@{}}
\toprule
q_{kij} &j=1&j=2&j=3\\
\midrule
(k,i)=(1,2)&0&0.05&0.12\\
(k,i)=(1,3)&0&0.20&0.05\\
(k,i)=(2,3)&0&0&0\\
\bottomrule
\end{array}
\end{equation}

\noindent We compute the reduced sets $J_i^{\mathrm{red}}$ from
$J=\{1,2,3\}$ separately for each equation, using the dominance
test \eqref{eq:dominance-data-condition} and the representative
rule \eqref{eq:Jred-definition}. We obtain
\begin{equation}\label{eq:running-retained-columns}
  J_1^{\mathrm{red}}=\{2\},
  \qquad
  J_2^{\mathrm{red}}=\{1,3\},
  \qquad
  J_3^{\mathrm{red}}=\{1,2\}.
\end{equation}

\noindent We compute the lower bounds $T_i$ from \eqref{eq:reduced-T1}
and \eqref{eq:reduced-Ti}, using the retained index sets in
\eqref{eq:running-retained-columns} and the definitions of
$\psi_{kij}$ and $T_{ij}$ in \eqref{eq:psi-definition} and
\eqref{eq:Tij-definition}. We obtain
\begin{align}
  T_1
  &=0,
  \label{eq:running-T1}\\
  T_2(\eta_1)
  &=\min\{0.09,\psi_{123}(\eta_1)\},
  &
  \psi_{123}(t)
  &=
    \begin{cases}
      0.12-t,&t<0.12,\\
      0,&t\geq0.12,
    \end{cases}
  \label{eq:running-T2}\\
  T_3(\eta_1,\eta_2)
  &=\min\{0.21,\psi_{132}(\eta_1)\},
  &
  \psi_{132}(t)
  &=
    \begin{cases}
      0.46-t,&t<0.20,\\
      0,&t\geq0.20.
    \end{cases}
  \label{eq:running-T3}
\end{align}
\noindent By Theorem~\ref{thm:ordered-characterization}
and Corollary~\ref{cor:reduced-T}, admissibility is
characterized by the lower bounds $T_i$ computed in
\eqref{eq:running-T1}--\eqref{eq:running-T3}.
The first equation requires only $\eta_1\geq T_1=0$,
as given in \eqref{eq:running-T1}.

\noindent For the second and third equations, we now
write explicitly the conditions associated with each
retained column index in
\eqref{eq:running-retained-columns}.
We use the three cases in \eqref{eq:three-q-cases},
established in Proposition~\ref{prop:shortened-alternative}.
For each equation, the conditions associated with at least
one retained column index must hold.

\noindent For the second equation,
$J_2^{\mathrm{red}}=\{1,3\}$:
\begin{itemize}
    \item for $j=1$, the value $q_{121}=0$ leaves only the lower
bound $\eta_2\geq\beta_{21}=0.09$.
\item for $j=3$, we have $\beta_{23}=0$ and
$q_{123}=d_{12}-\beta_{23}=0.12$.
The second case of \eqref{eq:three-q-cases} therefore gives
\begin{equation}\label{eq:running-endpoint-inequality}
  \eta_1+\eta_2\geq0.12.
\end{equation}

\end{itemize}
Thus, the second equation requires either
$\eta_2\geq0.09$ or \eqref{eq:running-endpoint-inequality}.

\noindent For the third equation,
$J_3^{\mathrm{red}}=\{1,2\}$:
\begin{itemize}
    \item for $j=1$, the values $q_{131}=q_{231}=0$ leave only
the lower bound $\eta_3\geq\beta_{31}=0.21$.
\item for $j=2$, the bound
$\eta_3\geq\beta_{32}=0$ is automatic, and $q_{232}=0$
requires no additional condition for $k=2$.
For $k=1$, the condition is
$\eta_1\geq q_{132}$ or $\eta_1+\eta_3\geq d_{13}$.
Since $0<q_{132}=0.20<d_{13}-\beta_{32}=0.46$,
the third case of \eqref{eq:three-q-cases} gives
\begin{equation}\label{eq:running-genuine-alternative}
  \eta_1\geq0.20
  \quad\text{or}\quad
  \eta_1+\eta_3\geq0.46.
\end{equation}
\end{itemize}
\noindent Thus, the third equation requires either
$\eta_3\geq0.21$ or \eqref{eq:running-genuine-alternative}.

\noindent We now derive lower bounds on $\Phi_1$ and
$\Phi_2$ using the conditions for the third equation,
which every $\eta\in\mathcal E$ must satisfy.
The contributions $\eta_2$ and $\eta_2^2$ to
$\Phi_1$ and $\Phi_2$, respectively, are nonnegative.

\noindent Let $\eta\in\mathcal E$ and suppose that
$\eta_1<0.20$.
For the third equation, the conditions associated with
at least one of the retained indices $j=1$ and $j=2$
must hold.
For $j=1$, we require $\eta_3\geq0.21$.
For $j=2$, the alternative $\eta_1\geq0.20$ in
\eqref{eq:running-genuine-alternative} is false.
Satisfying this disjunction therefore requires
$\eta_1+\eta_3\geq0.46$, and hence
$
  \eta_3\geq0.46-\eta_1>0.26.
$
In either case (whether $j=1$ or $j=2$ is selected
for the third equation under the assumption $\eta_1<0.20$),
the lower bound $\eta_3\geq0.21$ obtained with the retained
index $j=1$ holds.

\noindent To summarize, when $\eta_1\geq0.20$, the second equation is satisfied
with $j=3$, since $\eta_1+\eta_2\geq0.20\geq0.12$, see \eqref{eq:running-endpoint-inequality},
and the third equation is satisfied with $j=2$, see \eqref{eq:running-genuine-alternative}.
When $\eta_1<0.20$, every admissible vector must satisfy
$\eta_3\geq0.21$, as shown above for the third equation, together with the
condition for the second equation: $\eta_2\geq0.09$ or $\eta_1+\eta_2\geq0.12$.
Consequently, every $\eta\in\mathcal E$ satisfies
\begin{equation}\label{eq:running-dichotomy}
  \eta_1\geq0.20
  \quad\text{or}\quad
  \bigl[
    \eta_3\geq0.21
    \;\text{and}\;
    \bigl(
      \eta_2\geq0.09
      \;\text{or}\;
      \eta_1+\eta_2\geq0.12
    \bigr)
  \bigr].
\end{equation}

\noindent At least one component of $\eta$ is therefore
at least $0.20$.
Since all components are nonnegative, the objectives
in \eqref{eq:allowance-objectives} satisfy
\[
  \Phi_1(\eta)=\eta_1+\eta_2+\eta_3\geq0.20,
  \qquad
  \Phi_2(\eta)=\eta_1^2+\eta_2^2+\eta_3^2
  \geq0.20^2=0.040.
\]
The vector $\bar\eta=(0.20,0,0)^t$ is admissible by
\eqref{eq:running-membership-check} and attains both
lower bounds, as shown in \eqref{eq:running-feasible-values}
of Example~\ref{ex:running}. 
It therefore minimizes both objectives over $\mathcal E$.
The optimal values defined in \eqref{eq:allowance-optima} are
\[
  v_1^\star=0.20,
  \qquad
  v_2^\star=0.040.
\]
\noindent For $\bar\eta=(0.20,0,0)^t$,
the admissibility conditions hold with retained column
index $2$ for the first equation, index $3$ for the
second equation, and index $2$ for the third equation.

\noindent Finally, we compute the sets of retained column indices
$\mathcal J^0_{ki}$, $\mathcal J^{\mathrm{end}}_{ki}$, and
$\mathcal J^{\mathrm{str}}_{ki\ell}$, defined in
\eqref{eq:zero-column-set}, \eqref{eq:endpoint-column-set}, and
\eqref{eq:strict-column-set}, respectively.
Among the retained indices, only $q_{132}=0.20$ satisfies
$0<q_{kij}<(d_{ki}-\beta_{ij})^+$.
The definitions \eqref{eq:threshold-value-set} and
\eqref{eq:zero-threshold-level} therefore give
\begin{equation}\label{eq:running-threshold-sets}
  \mathcal T_1=\{0.20\},
  \quad \mathcal H_1=\{0,1\},
  \qquad
  \mathcal T_2=\varnothing,
  \quad \mathcal H_2=\{0\}.
\end{equation}
With $\tau_{11}=0.20$, the definitions
\eqref{eq:zero-column-set}--\eqref{eq:strict-column-set}
give the following nonempty sets:
\[
\begin{aligned}
  \mathcal J^0_{12}&=\{1\},
  &\mathcal J^{\mathrm{end}}_{12}&=\{3\},\\
  \mathcal J^0_{13}&=\{1\},
  &\mathcal J^{\mathrm{str}}_{131}&=\{2\},\\
  \mathcal J^0_{23}&=\{1,2\}.
\end{aligned}
\]
\end{example}

\section{Admissible error bounds as a finite union of polytopes}
\label{sec:finite}
\noindent In this section, we represent the admissible
error-bound set $\mathcal E$ defined in
\eqref{eq:allowance-set} as a finite union of polytopes.
Using Corollary~\ref{cor:reduced-rowwise-membership},
we first select, for each equation $i\in I$, one column
index $j_i$ from the retained set $J_i^{\mathrm{red}}$
defined in \eqref{eq:Jred-definition}.

\noindent After selecting these indices, some conditions
may still contain the disjunction in the third case of
\eqref{eq:three-q-cases}, established in
Proposition~\ref{prop:shortened-alternative}.
To handle these conditions, we also select, for each
component $\eta_k$ with $k<n$, one threshold level index 
$r_k\in\mathcal H_k$, where $\mathcal H_k$ is defined
in \eqref{eq:zero-threshold-level}.
This specifies the lower bound $\eta_k\geq\tau_{kr_k}$.
The positive levels correspond to the thresholds
collected in $\mathcal T_k$ from the third case,
while level index $0$ imposes only $\eta_k\geq0$.

\noindent The following subsections explain how these
choices give systems containing only linear inequalities.
We will show in
Proposition~\ref{prop:finite-polyhedral-decomposition}
that each complete choice of column indices and
threshold levels defines a polytope, and that the
union of these polytopes is exactly $\mathcal E$.

\subsection{Choosing one index and one threshold level}

\noindent To represent $\mathcal E$ as a finite union of polytopes,
we construct a polytope for each choice of retained column
indices and threshold levels.
We first describe these combinations through two vectors:
\begin{itemize}
  \item For each equation $i\in I$, we choose one column
  index $j_i$ from the retained set $J_i^{\mathrm{red}}$
  defined in \eqref{eq:Jred-definition}.
  The set of all such choices is
  \begin{equation}\label{eq:retained-witness-vector-set}
    \mathfrak J:=\prod_{i\in I}J_i^{\mathrm{red}}.
  \end{equation}
  A vector $\mathbf j=(j_i)_{i\in I}\in\mathfrak J$
  specifies the selected column index $j_i$ for each
  equation $i$ and, in particular, the lower bound
  $\eta_i\geq\beta_{ij_i}$.

  \item For each component $\eta_k$ with $k<n$, we choose
  one level index $r_k\in\mathcal H_k=\{0,1,\ldots,L_k\}$.
  The set of all such choices is $\mathcal H$, defined
  in \eqref{eq:zero-threshold-level}.
  A vector $\mathbf r=(r_k)_{k=1}^{n-1}\in\mathcal H$
  specifies the lower bounds
  \begin{equation}\label{eq:selected-threshold-lower}
    \eta_k\geq\tau_{kr_k}
    \qquad(k=1,\ldots,n-1).
  \end{equation}
\end{itemize}

\begin{definition}
\label{def:retained-witness-vector}
An element $\mathbf j\in\mathfrak J$ is called an
\emph{index-choice vector}, and an element
$\mathbf r\in\mathcal H$ is called a
\emph{threshold-level vector}.
\end{definition}

\noindent We first consider a fixed index-choice vector
$\mathbf j\in\mathfrak J$.
We denote by $\mathcal E[\mathbf j]$ the set of error-bound
vectors satisfying the conditions in
Corollary~\ref{cor:reduced-rowwise-membership}
with $j_i$ as the selected column index for each equation $i$:
\begin{equation}\label{eq:E(j)}
\begin{aligned}
\mathcal E[\mathbf j]
:=\bigl\{\eta\in[0,1]^{n\times1} \mid \;&
  \eta_i\geq\beta_{ij_i}
  &&(i\in I),\\[1mm]
& \eta_k+\eta_i\geq d_{ki}
  &&(1\leq k<i\leq n,\,
     j_i\in\mathcal J^{\mathrm{end}}_{ki}),\\[1mm]
& \eta_k\geq\tau_{k\ell}
  \;\text{or}\;
  \eta_k+\eta_i\geq d_{ki}
  &&(1\leq k<i\leq n,\,
     \ell\in\mathcal H_k^+,\,
     j_i\in\mathcal J^{\mathrm{str}}_{ki\ell})
  \bigr\}.
\end{aligned}
\end{equation}

\noindent By Corollary~\ref{cor:reduced-rowwise-membership},
an error-bound vector is admissible exactly when it belongs
to $\mathcal E[\mathbf j]$ for at least one
$\mathbf j\in\mathfrak J$. Hence,
\begin{equation}\label{eq:E-union-witness-vectors}
  \mathcal E
  =\bigcup_{\mathbf j\in\mathfrak J}\mathcal E[\mathbf j].
\end{equation}

\noindent The conditions defining $\mathcal E[\mathbf j]$
may still contain disjunctions.
We next use the threshold-level choices
$\mathbf r\in\mathcal H$ to express each set
$\mathcal E[\mathbf j]$ as a finite union of polytopes.

\subsection{Constructing the polytopes for fixed choices}

\noindent Fix an index-choice vector
$\mathbf j=(j_i)_{i\in I}\in\mathfrak J$ and a threshold-level
vector $\mathbf r=(r_k)_{k=1}^{n-1}\in\mathcal H$.
By \eqref{eq:E(j)} and \eqref{eq:selected-threshold-lower},
these choices impose the lower bounds
\[
  \eta_i\geq\beta_{ij_i}
  \quad(i\in I),
  \qquad
  \eta_k\geq\tau_{kr_k}
  \quad(k=1,\ldots,n-1).
\]
For each fixed pair $(\mathbf j,\mathbf r)$, we will
complete these bounds with linear inequalities so that
the resulting set is a polytope contained in
$\mathcal E[\mathbf j]$, defined in \eqref{eq:E(j)}.

\noindent We now determine which inequalities to add
for these fixed choices.
For each pair of equations $1\leq k<i\leq n$, we use
the conditions in \eqref{eq:E(j)} and the partition
\eqref{eq:column-case-partition} as follows:
\begin{itemize}
  \item If $j_i\in\mathcal J^0_{ki}$, no additional
  inequality is needed for the pair $(k,i)$.

  \item If $j_i\in\mathcal J^{\mathrm{end}}_{ki}$,
  we must additionally impose the pair-sum inequality
  $\eta_k+\eta_i\geq d_{ki}$.

  \item If $j_i\in\mathcal J^{\mathrm{str}}_{ki\ell}$
  for some $\ell\in\mathcal H_k^+$, we must satisfy
  $\eta_k\geq\tau_{k\ell}$ or
  $\eta_k+\eta_i\geq d_{ki}$.
  The index $\ell$ identifies the threshold
  $\tau_{k\ell}$ in this disjunction.
  Our fixed choice of the threshold-level vector
  $\mathbf r$ already imposes
  $\eta_k\geq\tau_{kr_k}$, as specified in
  \eqref{eq:selected-threshold-lower}.
  We check whether this selected lower bound guarantees
  $\eta_k\geq\tau_{k\ell}$, using the ordering
  $0=\tau_{k0}<\tau_{k1}<\cdots<\tau_{kL_k}$
  from \eqref{eq:ordered-threshold-list} and
  \eqref{eq:zero-threshold-level}.

  If $r_k\geq\ell$, the selected lower bound gives
  $\eta_k\geq\tau_{kr_k}\geq\tau_{k\ell}$.
  The inequality $\eta_k\geq\tau_{k\ell}$ is therefore
  satisfied, so no additional inequality is needed
  for this pair.

  If $r_k<\ell$, the selected threshold $\tau_{kr_k}$
  is smaller than $\tau_{k\ell}$.
  The selected lower bound alone allows values satisfying
  $\tau_{kr_k}\leq\eta_k<\tau_{k\ell}$,
  for which $\eta_k\geq\tau_{k\ell}$ fails.
  To ensure that every vector in this polytope satisfies
  the disjunction, we impose its other inequality,
  $\eta_k+\eta_i\geq d_{ki}$.
\end{itemize}

\noindent The pairs for which the second case requires
$\eta_k+\eta_i\geq d_{ki}$ are collected in
\begin{equation}\label{eq:active-endpoint-pairs}
  \mathcal A^{\mathrm{end}}(\mathbf j)
  :=\{(k,i)\,\mid \, 1\leq k<i\leq n,\,
       j_i\in\mathcal J^{\mathrm{end}}_{ki}\}.
\end{equation}
The pairs for which we impose this inequality in the
third case are collected in
\begin{equation}\label{eq:active-strict-pairs}
  \mathcal A^{\mathrm{str}}(\mathbf j,\mathbf r)
  :=\left\{(k,i)\,\mid \,
      \begin{array}{l}
        1\leq k<i\leq n,\ 
        \text{there exists }\ell\in\mathcal H_k^+\\[-1mm]
        \text{such that }j_i\in\mathcal J^{\mathrm{str}}_{ki\ell}
        \text{ and }r_k<\ell
      \end{array}
    \right\}.
\end{equation}

\noindent Combining the selected lower bounds
$\eta_i\geq\beta_{ij_i}$ and $\eta_k\geq\tau_{kr_k}$
with the pair-sum inequalities $\eta_k+\eta_i\geq d_{ki}$
for the pairs $(k,i)\in
\mathcal A^{\mathrm{end}}(\mathbf j)
\cup\mathcal A^{\mathrm{str}}(\mathbf j,\mathbf r)$,
we define
\begin{equation}\label{eq:fixed-choice-polytope}
\begin{aligned}
  \mathcal P(\mathbf j,\mathbf r)
  :=\{\eta\in[0,1]^{n\times1}\,\mid \,{}&
      \eta_i\geq\beta_{ij_i}
      &&(i\in I),\\
    & \eta_k\geq\tau_{kr_k}
      &&(k=1,\ldots,n-1),\\
    & \eta_k+\eta_i\geq d_{ki}
      &&\bigl((k,i)\in
          \mathcal A^{\mathrm{end}}(\mathbf j)
          \cup
          \mathcal A^{\mathrm{str}}(\mathbf j,\mathbf r)\bigr)
   \}.
\end{aligned}
\end{equation}

\noindent By construction, every vector in
$\mathcal P(\mathbf j,\mathbf r)$ satisfies the conditions
defining $\mathcal E[\mathbf j]$.
The following proposition shows that every
$\eta\in\mathcal E[\mathbf j]$ belongs to
$\mathcal P(\mathbf j,\mathbf r)$ for at least one
$\mathbf r\in\mathcal H$.
Thus, varying the threshold levels recovers
$\mathcal E[\mathbf j]$, and taking the union over
$\mathbf j\in\mathfrak J$ recovers $\mathcal E$
by \eqref{eq:E-union-witness-vectors}.

\begin{restatable}{proposition}{propositionfinitepolyhedraldecomposition}
\label{prop:finite-polyhedral-decomposition}
For every $\mathbf j\in\mathfrak J$,
\begin{equation}\label{eq:fixed-witness-polyhedral-union}
  \mathcal E[\mathbf j]
  =\bigcup_{\mathbf r\in\mathcal H}
     \mathcal P(\mathbf j,\mathbf r).
\end{equation}
Consequently,
\begin{equation}\label{eq:E-finite-polyhedral-union}
  \mathcal E
  =\bigcup_{\mathbf j\in\mathfrak J}
     \ \bigcup_{\mathbf r\in\mathcal H}
       \mathcal P(\mathbf j,\mathbf r).
\end{equation}
Each set $\mathcal P(\mathbf j,\mathbf r)$ is a nonempty
compact polytope.
\end{restatable}
\noindent The proof is given in
\ref{subsec:proof:finitepolyhedraldecomposition}.
\medskip
\begin{example}
\label{ex:running-finite-choices}
We continue Example~\ref{ex:running-ordered-conditions}
to construct the polytopes $\mathcal P(\mathbf j,\mathbf r)$
defined in \eqref{eq:fixed-choice-polytope}.
We use the retained column sets $J_i^{\mathrm{red}}$
from \eqref{eq:running-retained-columns} and the threshold
sets $\mathcal T_k$ with their level sets $\mathcal H_k$
from \eqref{eq:running-threshold-sets}.
The definitions \eqref{eq:retained-witness-vector-set}
and \eqref{eq:zero-threshold-level} give
\[
  \mathfrak J
  =\{2\}\times\{1,3\}\times\{1,2\},
  \qquad
  \mathcal H=\{0,1\}\times\{0\}.
\]
\noindent Here, $\tau_{10}=\tau_{20}=0$ by
\eqref{eq:zero-threshold-level}, and $\tau_{11}=0.20$
because $\mathcal T_1=\{0.20\}$ in
\eqref{eq:running-threshold-sets}.\\
\noindent Fix the index-choice vector
$\mathbf j=(2,3,2)\in\mathfrak J$.
By \eqref{eq:running-beta},
$\beta_{12}=\beta_{23}=\beta_{32}=0$.
Thus, for the selected vector $\mathbf j=(2,3,2)$,
the bounds $\eta_i\geq\beta_{ij_i}$ require only
nonnegativity.
For the second equation, $j_2=3$ in $\mathbf j$ requires
$\eta_1+\eta_2\geq0.12$ by
\eqref{eq:running-endpoint-inequality}.
For the third equation, $j_3=2$ in $\mathbf j$ requires
$
  \eta_1\geq0.20
  \text{ or }
  \eta_1+\eta_3\geq0.46
$
by \eqref{eq:running-genuine-alternative}.\\
Thus, our construction gives two polytopes, both imposing
$\eta_1+\eta_2\geq0.12$, as required by the selected
index $j_2=3$ for the second equation.
To satisfy the disjunction required by the selected
index $j_3=2$ for the third equation, one polytope
imposes $\eta_1\geq0.20$, and the other imposes
$\eta_1+\eta_3\geq0.46$.

\noindent There are two possible threshold-level vectors in
$\mathcal H$: $(1,0)$ and $(0,0)$.
In both, $r_2=0$, so the selected bound on $\eta_2$
is only $\eta_2\geq\tau_{20}=0$.
We consider the two choices for $r_1$:
\begin{itemize}
  \item For $\mathbf r=(1,0)$, the selected lower bound
  is $\eta_1\geq\tau_{11}=0.20$.
  This guarantees the inequality $\eta_1\geq0.20$
  in the disjunction for the third equation.
  Together with $\eta_1+\eta_2\geq0.12$ for the second
  equation, \eqref{eq:fixed-choice-polytope} gives
  \begin{equation}\label{eq:running-fixed-choice-polytope-high}
    \mathcal P(\mathbf j,(1,0))
    =\{\eta\in[0,1]^{3\times1}\,\mid \,
        \eta_1\geq0.20,\ 
        \eta_1+\eta_2\geq0.12\}.
  \end{equation}

  \item For $\mathbf r=(0,0)$, the selected lower bound
  is $\eta_1\geq\tau_{10}=0$.
  This bound alone does not guarantee $\eta_1\geq0.20$.
  To satisfy the disjunction for the third equation,
  the construction therefore imposes its other inequality,
  $\eta_1+\eta_3\geq0.46$.
  Together with $\eta_1+\eta_2\geq0.12$ for the second
  equation, we obtain
  \begin{equation}\label{eq:running-fixed-choice-polytope-low}
    \mathcal P(\mathbf j,(0,0))
    =\{\eta\in[0,1]^{3\times1}\,\mid \,
        \eta_1+\eta_2\geq0.12,\ 
        \eta_1+\eta_3\geq0.46\}.
  \end{equation}
\end{itemize}

\noindent By \eqref{eq:fixed-witness-polyhedral-union},
the union of these two polytopes is
$\mathcal E[\mathbf j]$, defined in \eqref{eq:E(j)}.
In particular, the vector $\bar\eta=(0.20,0,0)^t$
from Example~\ref{ex:running} belongs to
$\mathcal P(\mathbf j,(1,0))$, since
$\bar\eta_1=0.20$ and
$\bar\eta_1+\bar\eta_2=0.20\geq0.12$.
\end{example}

\noindent The next section encodes the choices $\mathbf j$ and $\mathbf r$ with binary
variables and combines all the polytopes in
\eqref{eq:E-finite-polyhedral-union} into one mixed-integer system.

\section{A mixed-integer encoding of the polytopes}
\label{sec:binary}

\noindent Proposition~\ref{prop:finite-polyhedral-decomposition}
represents the admissible error-bound set $\mathcal E$, defined
in \eqref{eq:allowance-set}, as the union of one polytope for
each pair $(\mathbf j,\mathbf r)\in\mathfrak J\times\mathcal H$,
where $\mathfrak J$ is defined in
\eqref{eq:retained-witness-vector-set} and $\mathcal H$ in
\eqref{eq:zero-threshold-level}.
We encode these choices with binary variables to obtain
one mixed-integer system.

\noindent To combine the polytopes in
\eqref{eq:E-finite-polyhedral-union} into one mixed-integer
system, the binary variables select one column index
$j_i\in J_i^{\mathrm{red}}$ for each equation $i$ and one
threshold level $r_k\in\mathcal H_k$ for each component $k<n$.
These choices specify the polytope $\mathcal P(\mathbf j,\mathbf r)$.
The model must therefore impose the inequalities in
\eqref{eq:fixed-choice-polytope} for the selected pair
$(\mathbf j,\mathbf r)$. \\
For example, if $j_i\in J_i^{\mathrm{red}}$ is selected for equation $i$, the model must impose
$
  \eta_i\geq\beta_{ij_i}.
$
We therefore use an encoding that provides an affine
expression in the binary variables whose value is
$\beta_{ij_i}$ whenever those variables select $j_i$. 
More generally, we will construct affine
expressions in the binary variables for the lower bounds
on the individual components $\eta_i$ and on the sums
$\eta_k+\eta_i$ appearing in the mixed-integer system.

\noindent We first present the encoding for a general finite set, and then apply it
to the choices defining the polytopes in \eqref{eq:fixed-choice-polytope}.
Such encodings are standard in mixed-integer programming
\cite{vielma2015mixed,yildiz2013incremental,vielma2018embedding,
huchette2019combinatorial}; a similar encoding appears in
\cite{martinez2017global}.

\subsection{General encoding of a finite set of alternatives}
\label{subsec:reference-code}

\noindent The encoding is defined as follows and then illustrated in Example \ref{ex:generic-reference-encoding}. We first explain how binary variables can select
one alternative from a nonempty finite set. One alternative (denoted by $\rho$) is chosen as a
reference and is represented by the all-zero vector. Each remaining
alternative is represented by a distinct binary vector with exactly one entry
equal to $1$.

\noindent
Let $\mathcal S$ be a nonempty finite set of alternatives. We choose $\rho\in \mathcal S$ as the reference
alternative and set 
\[
  U:=\mathcal S\setminus\{\rho\}
     .
\]
To encode the finite set of alternatives $\mathcal S$,  we use the set of binary vectors {\it indexed by the set $U$}: 
\begin{equation}\label{eq:generic-reference-domain}
  \bigl\{\mathbf z=(z_t)_{t\in U}\,\mid \,
    z_t\in\{0,1\}
    \quad\text{ and }\quad
    \sum_{t\in U}z_t\leq1
  \bigr\}.
\end{equation}
The
reference alternative $\rho$ is selected by the all-zero code,
\begin{equation}\label{eq:generic-reference-selection}
  z_t=0
  \qquad\text{for every }t\in U,
\end{equation}
whereas a nonreference alternative $s\in U$ is selected by
\begin{equation}\label{eq:generic-nonreference-selection}
  z_s=1
  \qquad\text{and}\qquad
  z_t=0
  \quad\text{for every }t\in U\setminus\{s\}.
\end{equation}
Thus, every binary vector in
\eqref{eq:generic-reference-domain} selects exactly one
alternative: the reference alternative when all entries
are zero, and the alternative $s$ when $z_s=1$.

\noindent For each $s\in\mathcal S$, let $\mathbf z^{(s)}$ denote the code selecting
$s$. The reference code is
\begin{equation}\label{eq:generic-reference-code}
  \mathbf z^{(\rho)}:=\mathbf0.
\end{equation}
For $s\in U$, the corresponding   code  $\mathbf z^{(s)}$ is defined by
\begin{equation}\label{eq:generic-nonreference-code}
  z_t^{(s)}
  :=
  \begin{cases}
    1,&t=s,\\
    0,&t\neq s,
  \end{cases}
  \qquad t\in U.
\end{equation}

\noindent If $U=\varnothing$,  i.e., $\mathcal S=\{\rho\}$, no binary variable is
needed and we   denote by $\mathbf0_{\varnothing}$ the empty map.

\medskip
\noindent Besides selecting an alternative, we need to
express its associated numerical value using the binary
variables.
Suppose that a scalar value $v_s$ is assigned to each
alternative $s\in\mathcal S$.
The following affine expression gives the value associated
with the selected alternative:
\begin{equation}\label{eq:generic-affine-lookup}
  v_\rho+\sum_{t\in U}(v_t-v_\rho)z_t.
\end{equation}
Indeed, the all-zero code $\mathbf z^{(\rho)}$ gives $v_\rho$. If $s\in U$ is selected, then
$z_s=1$ and all the other binary variables are zero, so
\[
  v_\rho+(v_s-v_\rho)=v_s.
\]
Consequently, \eqref{eq:generic-affine-lookup} returns exactly the value
attached to the selected alternative.

\noindent If   $U=\varnothing$,  then   the affine expression in \eqref{eq:generic-affine-lookup}
also returns   the constant $v_\rho$ associated to $\rho$.

\medskip
\begin{example}
\label{ex:generic-reference-encoding}
We illustrate how the binary encoding selects both an
index and its associated value.
Let $\mathcal S=\{2,5,7\}$ and choose $\rho=2$ as the
reference index.
Then $U=\{5,7\}$, so we introduce two binary variables,
$z_5$ and $z_7$.
By \eqref{eq:generic-reference-domain}, they satisfy
\[
  z_5,z_7\in\{0,1\},
  \qquad z_5+z_7\leq1.
\]
The code $(0,0)$ selects the reference index $2$,
while $(1,0)$ selects index $5$ and $(0,1)$ selects
index $7$, according to
\eqref{eq:generic-reference-selection} and
\eqref{eq:generic-nonreference-selection}.
The constraint $z_5+z_7\leq1$ excludes $(1,1)$.

\noindent Assign the values
$v_2=0.4$, $v_5=0.7$, and $v_7=0.2$ to these indices.
The affine expression in
\eqref{eq:generic-affine-lookup} becomes
\[
  v_2+(v_5-v_2)z_5+(v_7-v_2)z_7
  =0.4+0.3z_5-0.2z_7.
\]
Evaluating it at each allowed code gives
\[
\begin{array}{c|c|c}
  \text{binary code }(z_5,z_7)
  &\text{selected index}
  &0.4+0.3z_5-0.2z_7\\
  \hline
  (0,0)&2&0.4\\
  (1,0)&5&0.7\\
  (0,1)&7&0.2
\end{array}
\]
Thus, the same binary variables select an index and give
its associated value through an affine expression.
\end{example}

\subsection{Encoding the choices that define a polytope}

\noindent Section~\ref{sec:finite} describes each polytope by one choice
$j_i\in J_i^{\mathrm{red}}$ for every equation $i$ and one choice
$r_k\in\mathcal H_k$ for every $k<n$. We now apply the binary encoding introduced in
Subsection~\ref{subsec:reference-code} separately to each retained
column set $J_i^{\mathrm{red}}$ and each threshold-level set
$\mathcal H_k$. The resulting binary blocks encode
one pair $(\mathbf j,\mathbf r)$ and therefore one polytope
$\mathcal P(\mathbf j,\mathbf r)$ in
\eqref{eq:E-finite-polyhedral-union}.

\subsubsection{Encoding the column index selected for each equation}

\noindent For each equation $i\in I$, the set $J_i^{\mathrm{red}}$ is nonempty by
Corollary~\ref{cor:reduced-T}. We choose its smallest element as the
reference index and define
\begin{equation}\label{eq:index-choice-reference}
  \rho_i:=\min J_i^{\mathrm{red}},
  \qquad
  U_i:=J_i^{\mathrm{red}}\setminus\{\rho_i\}.
\end{equation}
For every $t\in U_i$, introduce a binary variable $u_{it}$. The admissible
binary codes for equation $i$ form the set
\begin{equation}\label{eq:index-choice-block-domain}
  \mathcal U_i
  :=\left\{
      \mathbf u_i=(u_{it})_{t\in U_i}\,\mid \,
      u_{it}\in\{0,1\} \quad \text{and}\quad 
      \sum_{t\in U_i}u_{it}\leq1
    \right\}.
\end{equation}
The all-zero code selects the reference index $\rho_i$. A code with
$u_{is}=1$ selects the nonreference index $s\in U_i$. If $U_i=\varnothing$, i.e., $J_i^{\mathrm{red}} = \{\rho_i\}, $ no
binary variable is introduced and   $\mathcal U_i=\{\mathbf0_{\varnothing}\}$    contains only the empty
code, denoted by $\mathbf0_{\varnothing}$.

\noindent For every $s\in J_i^{\mathrm{red}}$, denote the code selecting $s$ by
\begin{equation}\label{eq:index-choice-state-code}
  \mathbf u_i^{(s)}
  :=\bigl(u_{it}^{(s)}\bigr)_{t\in U_i},
  \qquad
  u_{it}^{(s)}
  :=\begin{cases}
      1,&t=s,\\
      0,&t\neq s,
    \end{cases}
  \qquad t\in U_i.
\end{equation}
When $s=\rho_i$,
\eqref{eq:index-choice-state-code} gives
$\mathbf u_i^{(\rho_i)}=\mathbf0$,
since $\rho_i\notin U_i$.

\subsubsection{Encoding the threshold levels for the error-bound components}

\noindent For each $k<n$, recall that
$\mathcal H_k=\{0,1,\ldots,L_k\}$ and
$\mathcal H_k^+=\mathcal H_k\setminus\{0\}$,
as defined in \eqref{eq:zero-threshold-level}.
We use level $0$ as the reference alternative and
introduce one binary variable $w_{kp}$ for each
$p\in\mathcal H_k^+$.
The admissible codes form the set
\begin{equation}\label{eq:threshold-level-block-domain}
  \mathcal W_k
  :=\left\{
      \mathbf w_k=(w_{kp})_{p\in\mathcal H_k^+}\,\mid \,
      w_{kp}\in\{0,1\}
      \quad\text{and}\quad
      \sum_{p\in\mathcal H_k^+}w_{kp}\leq1
    \right\}.
\end{equation}
The all-zero code selects level $0$, whereas $w_{kr}=1$ selects level
$r\in\{1,\ldots,L_k\}$. If $\mathcal H_k^+ = \emptyset$, i.e., $\mathcal H_k = \{0 \}$,  no binary variable is
introduced and $\mathcal W_k=\{\mathbf0_{\varnothing}\}$ contains only the empty
code, denoted by $\mathbf0_{\varnothing}$.

\noindent For every $r\in\mathcal H_k$, denote the code selecting $r$ by
\begin{equation}\label{eq:threshold-level-state-code}
  \mathbf w_k^{(r)}
  :=\bigl(w_{kp}^{(r)}\bigr)_{p\in \mathcal H_k^+}, 
  \quad
  w_{kp}^{(r)}
  :=\begin{cases}
      1,&p=r,\\
      0,&p\neq r,
    \end{cases}
  \qquad p\in \mathcal H_k^+ = \{1,  \dots,  L_k\}.
\end{equation}
When $r=0$,
\eqref{eq:threshold-level-state-code} gives
$\mathbf w_k^{(0)}=\mathbf0$,
since $0\notin\mathcal H_k^+$.

\subsubsection{Combining the binary blocks}

\noindent We collect the index-choice and threshold-level codes in the product sets
\begin{equation}\label{eq:binary-product-domains}
  \mathcal U:=\prod_{i\in I}\mathcal U_i,
  \qquad
  \mathcal W:=\prod_{k=1}^{n-1}\mathcal W_k,\qquad \mathcal W:= \{\mathbf0_{\varnothing}\} \quad\text{when  $n = 1$  }.
   \end{equation}

\noindent For $\mathbf j=(j_i)_{i\in I}\in\mathfrak J$ and
$\mathbf r=(r_k)_{k=1}^{n-1}\in\mathcal H$    (see (\ref{eq:retained-witness-vector-set}) and
   (\ref{eq:zero-threshold-level}), respectively),  using the notations (\ref{eq:index-choice-state-code}) and (\ref{eq:threshold-level-state-code}), we set  
\begin{equation}\label{eq:combined-binary-state-codes}
  \mathbf u^{(\mathbf j)}
  :=\bigl(\mathbf u_i^{(j_i)}\bigr)_{i\in I}\in\mathcal U,
  \qquad
  \mathbf w^{(\mathbf r)}
  :=\bigl(\mathbf w_k^{(r_k)}\bigr)_{k=1}^{n-1}\in\mathcal W.
\end{equation}
In the case where $J_i^{\mathrm{red}} = \{\rho_i\}$ (respectively, $\mathcal H_k =
\{0\}$), $\mathbf u_i^{(j_i)}$ (respectively, $\mathbf w_k^{(r_k)}$) is the empty code
$\mathbf0_{\varnothing}$.

\noindent
From   (\ref{eq:binary-product-domains}), we can easily prove 

\begin{lemma}\label{lemma:biject}
The map
\begin{equation}\label{eq:biject}
\mathfrak J \times  \mathcal H \rightarrow \mathcal U \times \mathcal W : (\mathbf j, \mathbf r) \mapsto  
(\mathbf u^{(\mathbf j)},  \mathbf w^{(\mathbf r)})
\end{equation}
is bijective.
\end{lemma}
\qed

\subsection{Affine expressions for a selected polytope}
\label{subsec:reference-maps}

\noindent For fixed choices $\mathbf j$ and $\mathbf r$,
we now express the inequalities defining
$\mathcal P(\mathbf j,\mathbf r)$ in
\eqref{eq:fixed-choice-polytope} using the binary codes
$(\mathbf u,\mathbf w)$.
We introduce four types of affine expressions:
\begin{itemize}
  \item $B_i(\mathbf u_i)$ gives the selected lower bound
  $\beta_{ij_i}$ on $\eta_i$.

  \item $V_k(\mathbf w_k)$ gives the selected lower bound
  $\tau_{kr_k}$ on $\eta_k$.

  \item $R_{ki}(\mathbf u_i)$ provides a lower bound on
  $\eta_k+\eta_i$ that imposes
  $\eta_k+\eta_i\geq d_{ki}$ when
  $j_i\in\mathcal J^{\mathrm{end}}_{ki}$.

  \item $S_{ki\ell}(\mathbf u_i,\mathbf w_k)$ provides
  a lower bound on $\eta_k+\eta_i$ that imposes
  $\eta_k+\eta_i\geq d_{ki}$ when
  $j_i\in\mathcal J^{\mathrm{str}}_{ki\ell}$
  and $r_k<\ell$.
\end{itemize}
The inequalities
$\eta_k+\eta_i\geq R_{ki}(\mathbf u_i)$ and
$\eta_k+\eta_i\geq S_{ki\ell}(\mathbf u_i,\mathbf w_k)$
encode the pair-sum inequalities
$\eta_k+\eta_i\geq d_{ki}$ indexed by
$\mathcal A^{\mathrm{end}}(\mathbf j)$ and
$\mathcal A^{\mathrm{str}}(\mathbf j,\mathbf r)$,
respectively; see \eqref{eq:active-endpoint-pairs}
and \eqref{eq:active-strict-pairs}.

\subsubsection{Lower bound determined by the selected column index}

\noindent For $\mathbf u_i =(u_{it})_{t\in U_i}\in\mathcal U_i$, define
\begin{equation}\label{eq:reference-B-definition}
  B_i(\mathbf u_i)
  :=\beta_{i\rho_i}
    +\sum_{t\in U_i}
       (\beta_{it}-\beta_{i\rho_i})u_{it}.
\end{equation}
If the code $\mathbf u_i$ selects index $s\in J_i^{\mathrm{red}}$, then
$B_i(\mathbf u_i)=\beta_{is}$. Thus, the inequality
$\eta_i\geq B_i(\mathbf u_i)$ imposes the lower bound associated with the
selected index. If $U_i = \emptyset$,  we set  $B_i(\mathbf0_{\varnothing}) := \beta_{i\rho_i}$.

\subsubsection{Lower bound determined by the selected threshold level}

\noindent For $\mathbf w_k=(w_{kp})_{p\in \mathcal H_k^+}\in\mathcal W_k$, define
\begin{equation}\label{eq:reference-V-definition}
  V_k(\mathbf w_k)
  :=\sum_{p\in \mathcal H_k^+}\tau_{kp}w_{kp}.
\end{equation}
Since $\tau_{k0}=0$ by convention, if the code $\mathbf w_k$
selects level $r\in\mathcal H_k$, then
$V_k(\mathbf w_k)=\tau_{kr}$.
Hence, $\eta_k\geq V_k(\mathbf w_k)$ imposes the lower bound
associated with the selected threshold level.
If  $\mathcal H_k^+ = \emptyset$, we set  $V_k(\mathbf0_{\varnothing})  := \tau_{k0}:= 0$.

\subsubsection{Pair-sum inequalities determined by the selected column index}

\noindent Fix $1\leq k<i\leq n$ and
consider a selected column index $s\in J_i^{\mathrm{red}}$.
The lower bound $\eta_i\geq\beta_{is}$ is already imposed.
If $s\in\mathcal J^{\mathrm{end}}_{ki}$,
Corollary~\ref{cor:reduced-rowwise-membership} requires
the pair-sum inequality $\eta_k+\eta_i\geq d_{ki}$.
If $s\notin\mathcal J^{\mathrm{end}}_{ki}$, we use
the inequality $\eta_k+\eta_i\geq\beta_{is}$,
which already follows from $\eta_i\geq\beta_{is}$
and $\eta_k\geq0$.
We therefore define, for every $s\in J_i^{\mathrm{red}}$,
\begin{equation}\label{eq:endpoint-reference-values}
  \zeta^{\mathrm{end}}_{kis}
  :=\begin{cases}
      d_{ki},&s\in\mathcal J^{\mathrm{end}}_{ki},\\
      \beta_{is},&s\notin\mathcal J^{\mathrm{end}}_{ki},
    \end{cases}
\end{equation}
and define for $\mathbf u_i =(u_{it})_{t\in U_i}\in\mathcal U_i$
\begin{equation}\label{eq:reference-R-definition}
  R_{ki}(\mathbf u_i)
  :=\zeta^{\mathrm{end}}_{ki\rho_i}
    +\sum_{t\in U_i}
       \bigl(\zeta^{\mathrm{end}}_{kit}
             -\zeta^{\mathrm{end}}_{ki\rho_i}\bigr)u_{it}.
\end{equation}
The function $R_{ki}$ returns $d_{ki}$
when the selected column index $s$ belongs to
$\mathcal J^{\mathrm{end}}_{ki}$, and $\beta_{is}$ otherwise.
 If $U_i = \emptyset$, we set  $R_{ki}(\mathbf0_{\varnothing}) := \zeta^{\mathrm{end}}_{ki\rho_i}$.

\subsubsection{Pair-sum inequalities determined by the selected column index and threshold level}

\noindent Fix $1\leq k<i\leq n$ and
$\ell\in\mathcal H_k^+$ such that
$\mathcal J^{\mathrm{str}}_{ki\ell}\neq\varnothing$.
By \eqref{eq:active-strict-pairs}, the construction of
$\mathcal P(\mathbf j,\mathbf r)$ requires the pair-sum
inequality $\eta_k+\eta_i\geq d_{ki}$ when
$j_i\in\mathcal J^{\mathrm{str}}_{ki\ell}$
and $r_k<\ell$.

\noindent We construct an affine expression
$S_{ki\ell}(\mathbf u_i,\mathbf w_k)$ so that the inequality
$\eta_k+\eta_i\geq S_{ki\ell}(\mathbf u_i,\mathbf w_k)$
becomes $\eta_k+\eta_i\geq d_{ki}$ for these choices.
If
$j_i\notin\mathcal J^{\mathrm{str}}_{ki\ell}$
or $r_k\geq\ell$, the selected lower bounds
$\eta_i\geq\beta_{ij_i}$ and
$\eta_k\geq\tau_{kr_k}$ will already ensure that
$\eta_k+\eta_i\geq S_{ki\ell}(\mathbf u_i,\mathbf w_k)$.
Thus, this affine inequality will impose no additional
restriction for these choices.

\noindent We define $\mu_{ki\ell}$
as the smallest lower bound $\beta_{is}$ on $\eta_i$
among the column indices
$s\in\mathcal J^{\mathrm{str}}_{ki\ell}$:
\begin{equation}\label{eq:strict-group-minimum}
  \mu_{ki\ell}
  :=\min_{s\in\mathcal J^{\mathrm{str}}_{ki\ell}}\beta_{is}.
\end{equation}
\noindent From (\ref{eq:strict-column-set}), we deduce 
$\mu_{ki\ell}<d_{ki}$. For every
$r\in\mathcal H_k$, define
\begin{equation}\label{eq:strict-lifting-coefficient}
  \lambda_{ki\ell r}
  :=\begin{cases}
      0,&0\leq r<\ell,\\
      d_{ki}-\tau_{kr}-\mu_{ki\ell},&\ell\leq r\leq L_k.
    \end{cases}
\end{equation}
The coefficients $\lambda_{ki\ell r}$ depend only on the data and may be
positive, zero, or negative.

\noindent For $s\in J_i^{\mathrm{red}}$, also define
\begin{equation}\label{eq:strict-reference-values}
  \zeta^{\mathrm{str}}_{ki\ell s}
  :=\begin{cases}
      d_{ki},&s\in\mathcal J^{\mathrm{str}}_{ki\ell},\\
      \beta_{is},&s\notin\mathcal J^{\mathrm{str}}_{ki\ell}.
    \end{cases}
\end{equation}
For $\mathbf u_i =(u_{it})_{t\in U_i}\in\mathcal U_i$ and  $\mathbf w_k=(w_{kp})_{p\in \mathcal H_k^+}\in\mathcal W_k$, we define
\begin{equation}\label{eq:reference-S-definition}
\begin{aligned}
  S_{ki\ell}(\mathbf u_i,\mathbf w_k)
  :={}&\zeta^{\mathrm{str}}_{ki\ell\rho_i}
      +\sum_{t\in U_i}
       \bigl(\zeta^{\mathrm{str}}_{ki\ell t}
             -\zeta^{\mathrm{str}}_{ki\ell\rho_i}\bigr)u_{it}\\
     &-\sum_{p=\ell}^{L_k}\lambda_{ki\ell p}w_{kp}.
\end{aligned}
\end{equation}
When $\mathbf u_i$ selects column index $s$,
the first line of \eqref{eq:reference-S-definition}
equals $\zeta^{\mathrm{str}}_{ki\ell s}$.
When $\mathbf w_k$ selects threshold level $r$,
the second line subtracts the coefficient
$\lambda_{ki\ell r}$.
By \eqref{eq:strict-lifting-coefficient},
$\lambda_{ki\ell r}=0$ for $r<\ell$,
which explains why the sum includes only the levels
$p\geq\ell$.
If $U_i = \emptyset$, we set  $S_{ki\ell}(\mathbf0_{\varnothing},\mathbf w_k)       := \zeta^{\mathrm{str}}_{ki\ell\rho_i} - \sum_{p=\ell}^{L_k}\lambda_{ki\ell p}w_{kp}$.\\

\noindent The following lemma gives
the values of $B_i$, $V_k$, $R_{ki}$, and $S_{ki\ell}$
when the binary codes $\mathbf u_i^{(s)}$ and
$\mathbf w_k^{(r)}$ select column index $s$ and
threshold level $r$, respectively.
These codes are defined in
\eqref{eq:index-choice-state-code} and
\eqref{eq:threshold-level-state-code}.

\begin{restatable}{lemma}{lemmareferencemapevaluation}
\label{lem:reference-map-evaluation}
For every $i\in I$ and $s\in J_i^{\mathrm{red}}$,
\begin{equation}\label{eq:reference-B-evaluation}
  B_i(\mathbf u_i^{(s)})=\beta_{is}.
\end{equation}
For every $k<n$ and $r\in\mathcal H_k$,
\begin{equation}\label{eq:reference-V-evaluation}
  V_k(\mathbf w_k^{(r)})=\tau_{kr}.
\end{equation}
For every $1\leq k<i\leq n$ and $s\in J_i^{\mathrm{red}}$,
\begin{equation}\label{eq:reference-R-evaluation}
  R_{ki}(\mathbf u_i^{(s)})
  =\begin{cases}
      d_{ki},&s\in\mathcal J^{\mathrm{end}}_{ki},\\
      \beta_{is},&s\notin\mathcal J^{\mathrm{end}}_{ki}.
    \end{cases}
\end{equation}
Moreover, for every $1\leq k<i\leq n$ such that  $\mathcal H_k^+\not=\emptyset$, every
$\ell\in\{1,\ldots,L_k\}$ with
$\mathcal J^{\mathrm{str}}_{ki\ell}\neq\varnothing$, every
$s\in J_i^{\mathrm{red}}$, and every $r\in\mathcal H_k$,
\begin{equation}\label{eq:reference-S-evaluation}
  S_{ki\ell}(\mathbf u_i^{(s)},\mathbf w_k^{(r)})
  =\begin{cases}
      d_{ki},
      &s\in\mathcal J^{\mathrm{str}}_{ki\ell},\ r<\ell,\\
      \tau_{kr}+\mu_{ki\ell},
      &s\in\mathcal J^{\mathrm{str}}_{ki\ell},\ r\geq\ell,\\
      \beta_{is},
      &s\notin\mathcal J^{\mathrm{str}}_{ki\ell},\ r<\ell,\\
      \beta_{is}+\tau_{kr}+\mu_{ki\ell}-d_{ki},
      &s\notin\mathcal J^{\mathrm{str}}_{ki\ell},\ r\geq\ell.
    \end{cases}
\end{equation}
\end{restatable}
\noindent The proof is given in \ref{subsec:proof:referencemapevaluation}.

\noindent When
$s\in\mathcal J^{\mathrm{str}}_{ki\ell}$ and $r<\ell$,
\eqref{eq:reference-S-evaluation} gives
$S_{ki\ell}(\mathbf u_i^{(s)},\mathbf w_k^{(r)})=d_{ki}$.
The inequality
$\eta_k+\eta_i\geq
S_{ki\ell}(\mathbf u_i^{(s)},\mathbf w_k^{(r)})$
is therefore exactly the required pair-sum inequality
$\eta_k+\eta_i\geq d_{ki}$.
\medskip
\begin{example}
\label{ex:running-reference-code}
We continue Example~\ref{ex:running-finite-choices} to
encode the column indices and threshold levels with binary
variables and evaluate the corresponding affine expressions.

\noindent The retained column sets
$J_1^{\mathrm{red}}=\{2\}$,
$J_2^{\mathrm{red}}=\{1,3\}$, and
$J_3^{\mathrm{red}}=\{1,2\}$ in
\eqref{eq:running-retained-columns} give, by
\eqref{eq:index-choice-reference},
\[
  \rho_1=2,
  \qquad
  \rho_2=\rho_3=1,
  \qquad
  U_1=\varnothing,
  \quad U_2=\{3\},
  \quad U_3=\{2\}.
\]
Since $|J_1^{\mathrm{red}}|=1$ and
$|J_2^{\mathrm{red}}|=|J_3^{\mathrm{red}}|=2$,
the encoding requires no binary variable for the first
equation and one for each of the second and third equations.
Thus, the column choices require only the binary variables
$u_{23}$ and $u_{32}$.
By the same argument, encoding the threshold-level sets
$\mathcal H_1=\{0,1\}$ and $\mathcal H_2=\{0\}$ in
\eqref{eq:running-threshold-sets} requires only the
binary variable~$w_{11}$.

\noindent According to
\eqref{eq:index-choice-state-code} and
\eqref{eq:threshold-level-state-code}, these three
variables encode the choices as follows:
\begin{itemize}
  \item For equation $2$, $u_{23}=0$ selects column
  index $1$, whereas $u_{23}=1$ selects column index $3$.

  \item For equation $3$, $u_{32}=0$ selects column
  index $1$, whereas $u_{32}=1$ selects column index $2$.

  \item For $\eta_1$, $w_{11}=0$ selects level $0$
  and the lower bound $\eta_1\geq\tau_{10}=0$,
  whereas $w_{11}=1$ selects level $1$
  and the lower bound $\eta_1\geq\tau_{11}=0.20$.
\end{itemize}
There is only one choice for the first equation and
for the threshold level associated with $\eta_2$.
Their codes are therefore
$
  \mathbf u_1^{(2)}=\mathbf0_{\varnothing}
  $ and $
  \mathbf w_2^{(0)}=\mathbf0_{\varnothing}.
$

\noindent We first compute the affine expressions for
the lower bounds on the individual components.
Using the values of $\beta_{ij}$ in
\eqref{eq:running-beta},
\eqref{eq:reference-B-definition} gives
\begin{equation}\label{eq:Biui}
    B_1(\mathbf u_1)=0,
  \qquad
  B_2(\mathbf u_2)=0.09(1-u_{23}),
  \qquad
  B_3(\mathbf u_3)=0.21(1-u_{32}).
\end{equation}
Similarly, \eqref{eq:reference-V-definition} gives
\[
  V_1(\mathbf w_1)=0.20w_{11},
  \qquad
  V_2(\mathbf w_2)=0.
\]

\noindent For equation $i=2$ and the preceding equation
$k=1$, we have $\mathcal J^{\mathrm{end}}_{12}=\{3\}$.
Hence, \eqref{eq:reference-R-definition} gives
\[
  R_{12}(\mathbf u_2)
  =0.09+(0.12-0.09)u_{23}
  =0.09+0.03u_{23}.
\]
When $u_{23}=1$, the inequality
$\eta_1+\eta_2\geq R_{12}(\mathbf u_2)$ becomes
$\eta_1+\eta_2\geq0.12$.
When $u_{23}=0$, it becomes
$\eta_1+\eta_2\geq0.09$, which already follows
from $\eta_2\geq B_2(\mathbf u_2)=0.09$
and $\eta_1\geq0$.

\noindent For equation $i=3$ and the preceding equation
$k=1$, we have $\mathcal J^{\mathrm{str}}_{131}=\{2\}$.
The definitions in \eqref{eq:strict-group-minimum}
and \eqref{eq:strict-lifting-coefficient} give
\[
  \mu_{131}=\beta_{32}=0,
  \qquad
  \lambda_{1311}
  =d_{13}-\tau_{11}-\mu_{131}
  =0.46-0.20=0.26.
\]
Therefore, \eqref{eq:reference-S-definition} gives
\[
  S_{131}(\mathbf u_3,\mathbf w_1)
  =0.21+(0.46-0.21)u_{32}-0.26w_{11}
  =0.21+0.25u_{32}-0.26w_{11}.
\]

\noindent We now show how the binary encoding gives the
two polytopes constructed in
Example~\ref{ex:running-finite-choices}.
We set $u_{23}=u_{32}=1$, which selects the column
index vector $\mathbf j=(2,3,2)$.
For these binary values,
$B_1(\mathbf u_1)=B_2(\mathbf u_2)=B_3(\mathbf u_3)=0$,
so, using \eqref{eq:Biui}, the inequalities $\eta_i\geq B_i(\mathbf u_i)$
require only nonnegativity.
The binary variable $w_{11}$ remains to be selected.
Using the expressions computed above, we obtain
\[
\begin{aligned}
  \eta_1
  &\geq V_1(\mathbf w_1)=0.20w_{11},\\
  \eta_1+\eta_2
  &\geq R_{12}(\mathbf u_2)=0.12,\\
  \eta_1+\eta_3
  &\geq S_{131}(\mathbf u_3,\mathbf w_1)
   =0.46-0.26w_{11}.
\end{aligned}
\]
There are two possible values of $w_{11}$:
\begin{itemize}
  \item If $w_{11}=1$, then $\mathbf r=(1,0)$.
  Substituting this value gives
  $\eta_1\geq V_1(\mathbf w_1)=0.20$,
  $\eta_1+\eta_2\geq R_{12}(\mathbf u_2)=0.12$, and
  $\eta_1+\eta_3\geq S_{131}(\mathbf u_3,\mathbf w_1)=0.20$.
  The last inequality $\eta_1+\eta_3\geq0.20$ already
  follows from $\eta_1\geq0.20$ and $\eta_3\geq0$.
  Thus, the inequalities $\eta_1\geq0.20$ and
  $\eta_1+\eta_2\geq0.12$, together with
  $\eta\in[0,1]^{3\times1}$, define
  $\mathcal P(\mathbf j,(1,0))$ in
  \eqref{eq:running-fixed-choice-polytope-high}.

  \item If $w_{11}=0$, then $\mathbf r=(0,0)$.
  Substituting this value gives
  $\eta_1\geq V_1(\mathbf w_1)=0$,
  $\eta_1+\eta_2\geq R_{12}(\mathbf u_2)=0.12$, and
  $\eta_1+\eta_3\geq S_{131}(\mathbf u_3,\mathbf w_1)=0.46$.
  The inequality $\eta_1\geq0$ holds automatically
  for $\eta\in[0,1]^{3\times1}$.
  Thus, the inequalities $\eta_1+\eta_2\geq0.12$
  and $\eta_1+\eta_3\geq0.46$, together with this
  domain, define $\mathcal P(\mathbf j,(0,0))$ in
  \eqref{eq:running-fixed-choice-polytope-low}.
\end{itemize}
Using the notation in \eqref{eq:combined-binary-state-codes},
the column choices $\mathbf j=(2,3,2)$ are encoded by
$\mathbf u^{(\mathbf j)}
=(\mathbf0_{\varnothing},(1),(1))$,
and the threshold levels $\mathbf r=(1,0)$ are encoded by
$\mathbf w^{(\mathbf r)}
=((1),\mathbf0_{\varnothing})$.
\end{example}

\subsection{Mixed-integer representation of \texorpdfstring{$\mathcal E$}{E}}
\label{subsec:reference-coded-system}

\noindent We now combine the affine expressions $B_i$, $V_k$,
$R_{ki}$, and $S_{ki\ell}$ into a single mixed-integer system
representing the polytopes $\mathcal P(\mathbf j,\mathbf r)$
defined in \eqref{eq:fixed-choice-polytope}.
For
$\eta=[\eta_i]_{i\in I}\in[0,1]^{n\times1}$,
$\mathbf u=(\mathbf u_i)_{i\in I}\in\mathcal U$, and
$\mathbf w=(\mathbf w_k)_{k=1}^{n-1}\in\mathcal W$,
we impose:
\begin{subequations}\label{eq:reference-row-system}
\begin{align}
  \eta_i
  &\geq B_i(\mathbf u_i),
  &&i\in I,
  \label{eq:reference-witness-row}\\
  \eta_k
  &\geq V_k(\mathbf w_k),
  &&k<n,
  \label{eq:reference-threshold-row}\\
  \eta_k+\eta_i
  &\geq R_{ki}(\mathbf u_i),
  &&1\leq k<i\leq n,
    \ \mathcal J^{\mathrm{end}}_{ki}\neq\varnothing,
  \label{eq:reference-endpoint-row}\\
  \eta_k+\eta_i
  &\geq S_{ki\ell}(\mathbf u_i,\mathbf w_k),
  &&\begin{array}{l}
      1\leq k<i\leq n,\quad1\leq\ell\leq L_k,\\[-1mm]
      \mathcal J^{\mathrm{str}}_{ki\ell}\neq\varnothing.
    \end{array}
  \label{eq:reference-strict-row}
\end{align}
\end{subequations}
\noindent For fixed choices $(\mathbf j,\mathbf r)$ and
their corresponding binary codes, the inequalities in
\eqref{eq:reference-row-system} have the following roles:
\begin{itemize}
  \item The inequalities \eqref{eq:reference-witness-row}
  impose the lower bounds $\eta_i\geq\beta_{ij_i}$
  associated with the selected column indices $j_i$.

  \item The inequalities \eqref{eq:reference-threshold-row}
  impose the lower bounds $\eta_k\geq\tau_{kr_k}$
  associated with the selected threshold levels $r_k$.

  \item The inequalities \eqref{eq:reference-endpoint-row}
  impose $\eta_k+\eta_i\geq d_{ki}$ when
  $j_i\in\mathcal J^{\mathrm{end}}_{ki}$.
  If $j_i\notin\mathcal J^{\mathrm{end}}_{ki}$,
  the corresponding inequality becomes
  $\eta_k+\eta_i\geq\beta_{ij_i}$, which already follows
  from $\eta_i\geq\beta_{ij_i}$ and $\eta_k\geq0$.

  \item The inequalities \eqref{eq:reference-strict-row}
  impose $\eta_k+\eta_i\geq d_{ki}$ when
  $j_i\in\mathcal J^{\mathrm{str}}_{ki\ell}$
  and $r_k<\ell$.
  If $j_i\notin\mathcal J^{\mathrm{str}}_{ki\ell}$
  or $r_k\geq\ell$, the corresponding affine inequality
  already follows from $\eta_i\geq\beta_{ij_i}$ , 
  $\eta_k\geq\tau_{kr_k}$ and  $\mu_{ki\ell} < d_{ki}$, as shown by the last three
  cases of \eqref{eq:reference-S-evaluation}.
\end{itemize}
Thus, for the binary codes corresponding to
$(\mathbf j,\mathbf r)$,  the system
\eqref{eq:reference-row-system} is equivalent to the
inequalities defining $\mathcal P(\mathbf j,\mathbf r)$
in~\eqref{eq:fixed-choice-polytope}.

\noindent We introduce the set of all error-bound vectors
and binary codes satisfying these inequalities:
\begin{equation}\label{eq:Fref-definition}
  \mathcal F_{\mathrm{ref}}
  :=\left\{
      (\eta,\mathbf u,\mathbf w)\,\mid\,
      \eta\in[0,1]^{n\times1},
      \ \mathbf u\in\mathcal U,
      \ \mathbf w\in\mathcal W,
      \eqref{eq:reference-row-system}\text{ holds}
    \right\}.
\end{equation}

\noindent 
To be more precise, 
for fixed codes $\mathbf u\in\mathcal U$ and
$\mathbf w\in\mathcal W$, define the corresponding set of feasible
error-bound vectors by
\begin{equation}\label{eq:Fref-fiber-definition}
  \mathcal F_{\mathrm{ref}}[\mathbf u,\mathbf w]
  :=\{\eta\in[0,1]^{n\times1} \,\mid \,
      (\eta,\mathbf u,\mathbf w)\in\mathcal F_{\mathrm{ref}}\}.
\end{equation}

\noindent \noindent The following theorem shows that an error-bound vector
$\eta\in[0,1]^{n\times1}$ belongs to the admissible set
$\mathcal E$, defined in \eqref{eq:allowance-set}, if and only if
there exist binary codes $\mathbf u\in\mathcal U$ and
$\mathbf w\in\mathcal W$ such that
$(\eta,\mathbf u,\mathbf w)$ satisfies the system
\eqref{eq:reference-row-system}:

\begin{restatable}{theorem}{theoremreferencecodeexactness}
\label{thm:reference-code-exactness}
For every $\mathbf j\in\mathfrak J$ and $\mathbf r\in\mathcal H$,
\begin{equation}\label{eq:reference-fiber-polytope-equality}
  \mathcal F_{\mathrm{ref}}
  [\mathbf u^{(\mathbf j)},\mathbf w^{(\mathbf r)}]
  =\mathcal P(\mathbf j,\mathbf r).
\end{equation}
Consequently,
\begin{equation}\label{eq:reference-code-projection}
  \operatorname{proj}_\eta(\mathcal F_{\mathrm{ref}})
  =\mathcal E.
\end{equation}
Equivalently,
\begin{equation}\label{eq:reference-code-membership}
  \eta\in\mathcal E
  \quad\Longleftrightarrow\quad
  \exists(\mathbf u,\mathbf w)\in\mathcal U\times\mathcal W
  \text{ such that }
  (\eta,\mathbf u,\mathbf w)\in\mathcal F_{\mathrm{ref}}.
\end{equation}
\end{restatable}
\noindent The proof is given in \ref{subsec:proof:referencecodeexactness}.

\noindent The retained column sets and threshold sets also give an explicit bound on the number of binary variables required for the  mixed-integer encoding system   $\mathcal F_{\mathrm{ref}}$.

\begin{restatable}{corollary}{corollaryvarcounts}
\label{cor:variable-count}
$\mathcal F_{\mathrm{ref}}$
defined in \eqref{eq:Fref-definition} uses $n$ continuous
variables and $d$ binary variables, where
\begin{equation}\label{eq:binary-variable-count}
  d
  =\sum_{i\in I}|U_i|+\sum_{k=1}^{n-1}L_k
  =\sum_{i\in I}\bigl(|J_i^{\mathrm{red}}|-1\bigr)
    +\sum_{k=1}^{n-1}L_k.
\end{equation}
Moreover,
\begin{equation}\label{eq:binary-variable-count-bound}
  d\leq(n-1)(2m-1)<2nm.
\end{equation}
\end{restatable}
\noindent The proof is given in \ref{subsec:proof:corollaryvariablecounts}.

\noindent The MIP formulation displayed in Section~2 of
\cite{li2025reformulation} uses $n+m$ continuous variables
and $2nm$ binary variables.
Corollary~\ref{cor:variable-count} therefore shows that
our formulation uses fewer continuous variables and fewer
binary variables.

\noindent In Appendix~\ref{sec:mirOfE}, we collect the binary
variables of $\mathcal F_{\mathrm{ref}}$ into a vector
$z\in\{0,1\}^d$, with $d$ given in
\eqref{eq:binary-variable-count}, and write an explicit
pure mixed-integer representation of $\mathcal E$
in the sense of Lubin, Vielma, and Zadik~\cite[Definitions~1.1 and~1.3--1.5]{lubin2022mixed}.

\section{Optimization models and approximate solutions}
\label{sec:models}

\noindent The set $\mathcal F_{\mathrm{ref}}$ defined in
\eqref{eq:Fref-definition} represents the admissible error-bound set
$\mathcal E$ exactly through \eqref{eq:reference-code-projection}. In this
section, we add the objectives $\Phi_1$ and $\Phi_2$ from
\eqref{eq:allowance-objectives} to obtain an exact MILP for the $L_1$ problem
and an exact convex MIQP for the $L_2$ problem. We then summarize the procedure in
Method~\ref{method:construction}.
Starting from an inconsistent max--min system
$(S):A\maxmin x=b$, we construct and solve the
mixed-integer model for the chosen $L_1$ or $L_2$
approximation problem, then apply \eqref{eq:recovery-map}
to an optimal error-bound vector to recover an
approximate solution of $(S)$.

\subsection{The \texorpdfstring{$L_1$ and $L_2$}{L1 and L2} optimization models}

\noindent Since $\mathcal F_{\mathrm{ref}}$ projects onto $\mathcal E$, optimizing a
function that depends only on $\eta$ gives the same value over the two sets.

\begin{corollary}
\label{cor:objective-transfer}
For every function
$\Phi:[0,1]^{n\times1}\to\mathbb R\cup\{+\infty\}$,
\begin{equation}\label{eq:generic-objective-transfer}
  \inf_{\eta\in\mathcal E}\Phi(\eta)
  =\inf_{(\eta,\mathbf u,\mathbf w)\in\mathcal F_{\mathrm{ref}}}
     \Phi(\eta).
\end{equation}
If the infimum is attained, the minimizing error-bound vectors are the same
in both formulations.
\end{corollary}
\begin{proof}
This follows directly from
$\operatorname{proj}_\eta(\mathcal F_{\mathrm{ref}})=\mathcal E$ in
Theorem~\ref{thm:reference-code-exactness}.
\end{proof}

\noindent For $r\in\{1,2\}$, define the mixed-integer optimization problem
\begin{equation}\label{eq:generic-model}
  (M_r)\qquad
  \min_{(\eta,\mathbf u,\mathbf w)\in\mathcal F_{\mathrm{ref}}}\,\Phi_r(\eta).
\end{equation}
The objective $\Phi_1$ is linear, so $(M_1)$ is a mixed-integer linear
program. The objective $\Phi_2$ is a convex quadratic function, so $(M_2)$
is a convex mixed-integer quadratic program. Explicitly,
\begin{equation}\label{eq:explicit-miqp}
  (M_2)\qquad
  \min_{(\eta,\mathbf u,\mathbf w)\in\mathcal F_{\mathrm{ref}}}
  \sum_{i\in I}\eta_i^2.
\end{equation}

\noindent The following theorem relates the two mixed-integer models to the original
approximation problems.

\begin{restatable}{theorem}{theoremmodelexactness}
\label{thm:model-exactness}
The optimal values satisfy
\begin{align}
  \min_{(\eta,\mathbf u,\mathbf w)\in\mathcal F_{\mathrm{ref}}}
      \Phi_1(\eta)
  &=v_1^\star=\Delta_1,
  \label{eq:l1-model-value}\\
  \min_{(\eta,\mathbf u,\mathbf w)\in\mathcal F_{\mathrm{ref}}}
      \Phi_2(\eta)
  &=v_2^\star=\Delta_2^2.
  \label{eq:l2-model-value}
\end{align}
Let $(\eta_r^\star,\mathbf u_r^\star,\mathbf w_r^\star)$ be an optimal
solution of $(M_r)$ and define
\begin{equation}\label{eq:model-input-recovery}
  x_r^\star:=A^t\godel\overline b(\eta_r^\star),
  \qquad r\in\{1,2\}.
\end{equation}
Then $x_1^\star$ is an $L_1$ approximate solution of the system  $(S)$ and
$x_2^\star$ is an $L_2$ approximate solution of the system $(S)$. Moreover,
\begin{equation}\label{eq:model-tight-recovery}
  \lvert\theta(x_r^\star)-b\rvert=\eta_r^\star,
  \qquad r\in\{1,2\}.
\end{equation}
\end{restatable}
\noindent The proof is given in \ref{subsec:proof:modelexactness}.

\noindent For the $L_2$ problem, the relation between the Euclidean error and the
quadratic objective can be summarized as
\begin{equation}\label{eq:l2-complete-chain}
  \Delta_2^2
  =\min_{\eta\in\mathcal E}\Vert\eta\Vert_2^2
  =\min_{(\eta,\mathbf u,\mathbf w)\in\mathcal F_{\mathrm{ref}}}
     \Vert\eta\Vert_2^2.
\end{equation}

\begin{remark}
The same construction applies to the $L_p$ approximation
problem for every $1\leq p<\infty$, by minimizing
$\Vert \eta \Vert_p^p:=   \sum_{i\in I}\eta_i^p$ over $\mathcal F_{\mathrm{ref}}$.
This objective is convex and strictly increasing in each component;
the same optimality argument therefore shows that
\eqref{eq:recovery-map} and its consequences recover an $L_p$ approximate solution
from any optimal solution.
\end{remark}

\subsection{Building the models and recovering an input}

\noindent The following method constructs
$(M_1)$ or $(M_2)$ from an inconsistent max--min system
$(S):A\maxmin x=b$, whose equations need not initially
be ordered, and uses an admissible error-bound vector
$\eta\in\mathcal E$ computed with the selected model
to obtain a consistent right-hand side vector $c^\eta$
and an input $x^\eta$ satisfying
$A\maxmin x^\eta=c^\eta$ and
$\lvert c^\eta-b\rvert\leq\eta$.

\begin{method}
\label{method:construction}
\begin{enumerate}
\item Choose a permutation $\pi$ such that
      \[
        b_{\pi(1)}\leq\cdots\leq b_{\pi(n)},
      \]
      and form $A^\pi$ and $b^\pi$ as in
      Section~\ref{sec:ordered-conditions}. In the remaining steps, work
      with the reordered system and omit the superscript $\pi$.
      Retain $\pi^{-1}$ to restore the original equation order.

\item Compute $\beta_{ij}$, $d_{ki}$, and $q_{kij}$ using
      \eqref{eq:beta-definition}, \eqref{eq:d-definition}, and
      \eqref{eq:q-definition}.

\item For each equation $i\in I$, apply the comparison
      test in Proposition~\ref{prop:column-dominance}
      and construct the nonempty set $J_i^{\mathrm{red}}$
      according to Definition~\ref{def:reduced-columns}. 

\item For each $k<n$, construct the threshold set $\mathcal T_k$ and its
      ordered list of distinct values $\tau_{k\ell}$ using
      \eqref{eq:threshold-value-set} and
      \eqref{eq:ordered-threshold-list}. Set $\tau_{k0}=0$ and use the
      index sets $\mathcal H_k$ and $\mathcal H_k^+$ defined in
      \eqref{eq:zero-threshold-level}. For every pair $(k,i)$ with $1\leq k<i\leq n$,
form the partition of $J_i^{\mathrm{red}}$ into
$\mathcal J^0_{ki}$, $\mathcal J^{\mathrm{end}}_{ki}$,
and the sets $\mathcal J^{\mathrm{str}}_{ki\ell}$
with $\ell\in\mathcal H_k^+$, as given in
\eqref{eq:column-case-partition}.

\item For each equation $i$, set
      \[
        \rho_i:=\min J_i^{\mathrm{red}},
        \qquad
        U_i:=J_i^{\mathrm{red}}\setminus\{\rho_i\},
      \]
      and introduce the binary codes
$\mathbf u_i\in\mathcal U_i$ for $i\in I$ and
$\mathbf w_k\in\mathcal W_k$ for $k=1,\ldots,n-1$,
defined in
\eqref{eq:index-choice-block-domain} and
\eqref{eq:threshold-level-block-domain}, respectively. Impose the 
      constraints
      \[
        \sum_{t\in U_i}u_{it}\leq1
        \quad(i\in I),
        \qquad
        \sum_{p\in\mathcal H_k^+}w_{kp}\leq1
        \quad(k<n).
      \]
      The all-zero codes select $\rho_i$ and level $0$, respectively.
      If $U_i=\varnothing$, we set
$\mathbf u_i=\mathbf0_{\varnothing}$; if
$\mathcal H_k^+=\varnothing$, we set
$\mathbf w_k=\mathbf0_{\varnothing}$.
In each of these two cases, the empty code
$\mathbf0_{\varnothing}$ requires no binary variable.

\item Construct the affine expressions $B_i$, $V_k$, $R_{ki}$, and
      $S_{ki\ell}$ using the coefficients defined in
      Subsection~\ref{subsec:reference-maps}. Require the error-bound vector $\eta$ to belong to
$[0,1]^{n\times1}$ and satisfy all the inequalities
in \eqref{eq:reference-row-system}.
      The triples $(\eta,\mathbf u,\mathbf w)$ with
$\eta\in[0,1]^{n\times1}$, $\mathbf u\in\mathcal U$,
and $\mathbf w\in\mathcal W$ satisfying
\eqref{eq:reference-row-system} form the feasible set
$\mathcal F_{\mathrm{ref}}$ defined in
\eqref{eq:Fref-definition}.

\item Minimize
      $
        \Phi_1(\eta)=\sum_{i\in I}\eta_i
      $
      over $\mathcal F_{\mathrm{ref}}$ to obtain the MILP $(M_1)$,
      or minimize
      $
        \Phi_2(\eta)=\sum_{i\in I}\eta_i^2
      $
      over the same set to obtain the MIQP $(M_2)$.
      The latter has a convex quadratic objective and a convex
      continuous relaxation. Solve the selected model.

\item From any feasible solution
      $(\eta,\mathbf u,\mathbf w)\in\mathcal F_{\mathrm{ref}}$,
      compute
      $
        x^\eta:=A^t\godel\overline b(\eta),
        \text{ and }
        c^\eta:=A\maxmin x^\eta
               =F(\overline b(\eta)).
      $
      By Theorem~\ref{thm:allowance-reformulation},
      $c^\eta\in\mathcal C$ and
      $\lvert c^\eta-b\rvert\leq\eta$.
      Evaluate the recovered output to verify these bounds.
      Restore the original equation order by applying $\pi^{-1}$
      to $c^\eta$ and $\eta$. The input $x^\eta$ requires no
      permutation.
\end{enumerate}
\end{method}
\noindent 
If $(M_r)$ is solved to global optimality,
Theorem~\ref{thm:model-exactness} guarantees that the input
$x_r^\star$ recovered from the optimal error-bound vector
$\eta_r^\star$ is an $L_r$ approximate solution of the
original system and satisfies
$\lvert\theta(x_r^\star)-b\rvert=\eta_r^\star$.

\begin{example}
\label{ex:running-model}
We continue Example~\ref{ex:running-reference-code}
to obtain optimal solutions of the models $(M_1)$ and
$(M_2)$ defined in \eqref{eq:generic-model}, then recover
an approximate solution of the running system.

\noindent The choices $\mathbf j=(2,3,2)$ and
$\mathbf r=(1,0)$ are represented by
$u_{23}=u_{32}=w_{11}=1$. The corresponding binary codes, defined in
\eqref{eq:combined-binary-state-codes}, are
$\mathbf u^{(\mathbf j)}
=(\mathbf0_{\varnothing},(1),(1))$
and
$\mathbf w^{(\mathbf r)}
=((1),\mathbf0_{\varnothing})$.
By \eqref{eq:reference-fiber-polytope-equality}, the
feasible error-bound vectors for these codes form the polytope
$\mathcal P(\mathbf j,(1,0))$, given in
\eqref{eq:running-fixed-choice-polytope-high}.
Within $[0,1]^{3\times1}$, this polytope is defined by
$\eta_1\geq0.20$ and $\eta_1+\eta_2\geq0.12$.
The vector
\begin{equation}\label{eq:running-optimal-allowance}
  \eta^\star=\bar\eta=(0.20,0,0)^t
\end{equation}
satisfies both inequalities. Hence,
$
  (\eta^\star,\mathbf u^{(\mathbf j)},\mathbf w^{(\mathbf r)})
  \in\mathcal F_{\mathrm{ref}},
$
where $\mathcal F_{\mathrm{ref}}$ is defined in
\eqref{eq:Fref-definition}.

\noindent Example~\ref{ex:running-ordered-conditions}
establishes that every $\eta\in\mathcal E$ satisfies
$\Phi_1(\eta)\geq0.20$ and $\Phi_2(\eta)\geq0.040$.
By \eqref{eq:reference-code-projection}, these bounds
therefore hold for every feasible solution of either model.
Since $\eta^\star$ attains both bounds,
$(\eta^\star,\mathbf u^{(\mathbf j)},\mathbf w^{(\mathbf r)})$
is an optimal solution of both $(M_1)$ and $(M_2)$.
Using \eqref{eq:l1-model-value} and
\eqref{eq:l2-model-value}, we obtain
\begin{equation}\label{eq:running-optimal-values}
  v_1^\star=\Delta_1=0.20,
  \qquad
  v_2^\star=\Delta_2^2=0.040,
  \qquad
  \Delta_2=0.20.
\end{equation}

\noindent We now recover an input from $\eta^\star$.
The definition in \eqref{eq:box-endpoints} gives
$\overline b(\eta^\star)=(0.50,0.42,0.76)^t$.
Applying \eqref{eq:model-input-recovery}, then evaluating
the output of the original system, yields
\begin{equation}\label{eq:running-final-recovery}
\begin{aligned}
  x^\star
  &=A^t\godel\overline b(\eta^\star)
    =(1,0.76,0.42)^t,\\
  \theta(x^\star)
  &=A\maxmin x^\star
    =(0.50,0.42,0.76)^t.
\end{aligned}
\end{equation}
Thus,
$\lvert\theta(x^\star)-b\rvert=(0.20,0,0)^t=\eta^\star$.
The recovered input $x^\star$ is therefore both an
$L_1$ and an $L_2$ approximate solution of the original
system.
\end{example}

\section{Approximate solutions of min--max systems}
\label{sec:minmax}

\noindent Min--max fuzzy relational equations arise in learning applications,
including the learning of rule parameters in possibilistic rule-based systems
\cite{baajpossslearning} and the learning of $q$-minitive capacities of
Sugeno integrals \cite{baaj2025learning}. We therefore extend the preceding
approximation results to min--max systems.

\noindent Following the transformation used in
\cite{baaj2024maxmin}, we convert a min--max system into
a max--min system by replacing each entry $t$ of its
matrix and right-hand side vector by $1-t$.
We will show in Proposition~\ref{prop:minmax} that
the two systems have the same admissible error-bound
vectors and the same optimal values for the $L_1$
and $L_2$ approximation problems.

\noindent We can therefore solve the corresponding
max--min approximation problem using the models and
recovery procedure developed in Section~\ref{sec:models}.
If necessary, we first order the equations of the
transformed system as in \eqref{eq:ordered-target}.
Applying $t\mapsto1-t$ to each component of the
recovered input then gives an $L_1$ or $L_2$
approximate solution of the original min--max system,
according to the chosen model.

\subsection{From a min--max system to a max--min system}

\noindent For a scalar $d\in[0,1]$, set
$
  d^\circ:=1-d.
$\\
For a matrix or vector $D$, the notation $D^\circ$ means that the change
$t\mapsto1-t$ is applied to each entry of $D$.

\noindent Consider the system of min--max fuzzy relational equations
\begin{equation}\label{eq:minmaxsys}
  (\Sigma):\Gamma\minmax z=y,
\end{equation}
where $\Gamma=[\gamma_{ij}]\in[0,1]^{n\times m}$,
$y\in[0,1]^{n\times1}$, and $z\in[0,1]^{m\times1}$. The min--max matrix
product is defined by
\[
  (\Gamma\minmax z)_i
  :=\min_{j\in J}\max(\gamma_{ij},z_j),
  \qquad i\in I.
\]

\noindent Define the transformed matrix, right-hand side vector, and input vector by
\begin{equation}\label{eq:minmax-complement-data}
  A:=\Gamma^\circ,
  \qquad
  b:=y^\circ,
  \qquad
  x:=z^\circ.
\end{equation}
Straightforwardly, we have:
\begin{equation}\label{eq:demorgan}
  (\Gamma\minmax z)^\circ=  \Gamma^\circ\maxmin  z^\circ = A\maxmin x.
\end{equation}
Therefore, the min--max system in \eqref{eq:minmaxsys} is consistent if and
only if the transformed max--min system
\[
  A\maxmin x=b
\]
is consistent. Moreover, the change $t\mapsto1-t$ preserves absolute differences, so
\[
  \lvert\Gamma\minmax z-y\rvert
  =\lvert A\maxmin x-b\rvert.
\]
Thus, an input to the min--max system and its transformed
input to the max--min system yield the same componentwise
errors relative to their respective right-hand side vectors.

\subsection{Recovering an approximate solution of the min--max system}

\noindent To transform the max--min recovery formula
\eqref{eq:recovery-map} back to the min--max system, observe that the change
$t\mapsto1-t$ converts the G\"odel implication into the scalar
$\epsilon$-operation defined by
\[
  s\,\epsilon\,t
  :=
  \begin{cases}
    t,&s<t,\\
    0,&s\geq t.
  \end{cases}
\]
Indeed,
$
  (u\rightarrow_G v)^\circ=u^\circ\,\epsilon\,v^\circ.
$\\
For $v\in[0,1]^{n\times1}$, the corresponding max--$\epsilon$ matrix
product is defined by
\[
  (\Gamma^t\epsprod v)_j
  :=\max_{i\in I}(\gamma_{ij}\,\epsilon\,v_i),
  \qquad j\in J.
\]
Consequently, applying $t\mapsto1-t$ to a min--G\"odel product yields a
max--$\epsilon$ product.

\noindent To make the dependence on the max--min data explicit, we write
$\mathcal E(A,b)$ for the set of admissible error-bound vectors and $\Delta_p(A,b)$ for the
optimal $L_p$ approximation error, where $p\in\{1,2\}$. For the min--max
system $(\Sigma)$, define
\begin{equation}\label{eq:minmax-distance}
  \nabla_p(\Gamma,y)
  :=\min_{z\in[0,1]^{m\times1}}
    \Vert\Gamma\minmax z-y\Vert_p,
  \qquad p\in\{1,2\},
\end{equation}
and
\begin{equation}\label{eq:minmax-allowance-set}
  \mathcal E_{\mathrm{minmax}}(\Gamma,y)
  :=\{\eta\in[0,1]^{n\times1}:
      \exists z\in[0,1]^{m\times1},\
      \lvert\Gamma\minmax z-y\rvert\leq\eta\}.
\end{equation}
The following proposition states the correspondence between the two
approximation problems.

\begin{restatable}{proposition}{propositionminmaxtransfer}
\label{prop:minmax}
Let $A=\Gamma^\circ$ and $b=y^\circ$. Then
\begin{equation}\label{eq:minmax-error-set-equality}
  \mathcal E_{\mathrm{minmax}}(\Gamma,y)=\mathcal E(A,b),
\end{equation}
and
\begin{equation}\label{eq:minmax-distance-equality}
  \nabla_p(\Gamma,y)=\Delta_p(A,b),
  \qquad p\in\{1,2\}.
\end{equation}

\noindent Let $\eta\in\mathcal E(A,b)$ and define the recovered max--min input by
\[
  x^\eta=A^t\godel\overline b(\eta).
\]
Then the corresponding min--max input $z^\eta:=(x^\eta)^\circ$ is given by
\begin{equation}\label{eq:minmax-recovery}
  z^\eta
  =\Gamma^t\epsprod\underline y(\eta),
  \qquad
  \underline y(\eta):=[(y_i-\eta_i)^+]_{i\in I},
\end{equation}
and satisfies
\begin{equation}\label{eq:minmax-recovery-bound}
  \lvert\Gamma\minmax z^\eta-y\rvert\leq\eta.
\end{equation}
If $\eta_p^\star$ minimizes $\Phi_p$ over $\mathcal E(A,b)$, then
$z^{\eta_p^\star}$ is an $L_p$ approximate solution of $(\Sigma)$.
\end{restatable}
\noindent The proof is given in \ref{subsec:proof:minmaxtransfer}.

\noindent Thus, the characterization of admissible error-bound vectors, the MILP and
MIQP formulations, and the recovery procedure developed for max--min systems
can be applied to a min--max system after applying $t\mapsto1-t$ to its
matrix and right-hand side vector.

\section{Computational experiments}
\label{sec:experiments}

In this section, we evaluate the MIQP formulation $(M_2)$ defined by
\eqref{eq:explicit-miqp} in Section~\ref{sec:models} for computing
$L_2$ approximate solutions of inconsistent max--min systems. We compare
it with two MIQP formulations of
\cite{li2025reformulation}, which are designed for solving the same
approximation problem. We apply the three MIQP formulations to the same
collection of inconsistent systems, with varying numbers of equations
and a fixed number of unknowns. For each of these three MIQP
formulations, we measure the computation times and count how many of
these approximation problems are solved to global optimality within
a common time limit. We also compare the numbers of continuous
variables, binary variables, and linear constraints introduced by each
MIQP formulation for the same inconsistent system.

This section is organized as follows. We first describe the construction
of the inconsistent systems used in the experiments
(Subsection~\ref{subsec:experiment-generation}). We then present the
three MIQP formulations applied to these systems
(Subsection~\ref{subsec:experiment-formulations}). Next, we describe how
the optimization runs are performed and how their results are validated
and compared (Subsection~\ref{subsec:experiment-protocol}). Finally, we
report the results in Subsection~\ref{subsec:experiment-results}.

\subsection{Construction of the inconsistent systems}
\label{subsec:experiment-generation}

In the following, for a max--min system, we denote by $n$ its number
of equations and by $m$ its number of unknowns. In the experiments,
we keep $m=40$ fixed and vary $n$ to study how the number of equations
affects the computation times. We consider the following eight values
of $n$:
\begin{equation}
\label{eq:experiment-final-row-counts}
  n\in\{40,80,100,120,140,160,200,240\}.
\end{equation}
For each value of $n$, we first generate $N=12$ consistent systems.
From each of these systems, we construct two inconsistent systems by
perturbing its right-hand side vector in two different ways while
keeping its matrix fixed. This gives $24$ inconsistent systems for
each value of $n$.

\noindent In what follows, we first describe how we generate a consistent system
for a given value of $n$ and how we perturb its right-hand side vector
to obtain the two associated inconsistent systems.

\subsubsection{Generation of a consistent system}

\noindent For a given value of $n$, we generate a matrix
$A\in[0,1]^{n\times m}$ and a vector $x^0\in[0,1]^{m\times1}$,
where $m=40$. All entries of $A$ and all components of $x^0$ are
drawn independently and uniformly on the finite grid:
\begin{equation}
\label{eq:experiment-grid}
  \mathcal G:=\left\{\frac{q}{Q}:q=0,1,\ldots,Q\right\},
  \qquad Q=10\,000.
\end{equation}
\noindent We then define the right-hand side vector $c\in\mathcal G^{n\times1}$ by
\begin{equation}
\label{eq:experiment-generating-output}
  c_i:=\max_{1\leq j\leq m}\min(a_{ij},x_j^0),
  \qquad i=1,\ldots,n.
\end{equation}
\noindent Thus, we have $A\maxmin x^0=c$, so the system $A\maxmin x=c$ is
consistent and the vector $x^0$ is one of its solutions.

\noindent For each equation $i$, we first compute the $m$ minima
$\min(a_{ij},x_j^0)$, for $j=1,\ldots,m$. We then take their maximum
to obtain $c_i$. Thus, if at least one of these minima is close to $1$,
the maximum $c_i$ is also close to $1$. Increasing $m$ means generating
more independent minima before taking their maximum. This makes it
more likely that at least one minimum is close to $1$ and, therefore,
that the value $c_i$ obtained by max aggregation is also close to $1$.
We therefore keep the number of unknowns fixed at $m=40$ throughout
the experiments to avoid an excessive concentration of the components
of the right-hand side vector $c$ near $1$.

\subsubsection{Construction of the two inconsistent systems}

\noindent Starting from the consistent system $A\maxmin x=c$, we keep $A$ fixed
and construct two right-hand side vectors, denoted by $b^{(1)}$ and
$b^{(2)}$. We obtain the first vector $b^{(1)}$ by applying a random
perturbation $\varepsilon_i^{(1)}$ to each component $c_i$. These
perturbations are obtained from independent normal draws with mean $0$
and standard deviation $0.01$.

\noindent We obtain the second vector $b^{(2)}$ as follows. We randomly select
$5\%$ of the component indices of $c$. For each selected index $i$,
we generate a new perturbation $\varepsilon_i^{(2)}$ from an independent
normal draw with mean $0$ and standard deviation $0.10$. We then
compute the corresponding component $b_i^{(2)}$ by perturbing $c_i$
with $\varepsilon_i^{(2)}$. For the indices $i$ corresponding to the
remaining $95\%$ of the components, we set
$\varepsilon_i^{(2)}=\varepsilon_i^{(1)}$ and define
$b_i^{(2)}:=b_i^{(1)}$.

\noindent Throughout the following construction, $A$, $x^0$, and $c$ remain fixed.
All new random choices are made independently of the previously
generated quantities. For each $h\in\{1,2\}$, we retain the vector
$b^{(h)}$ if and only if the associated max--min system
$A\maxmin x=b^{(h)}$ is inconsistent. By Sanchez's criterion in \eqref{eq:consistency-test} and the definition
of $F$ in \eqref{eq:F}, the max--min system $A\maxmin x=b^{(h)}$
is inconsistent if and only if
\begin{equation}
\label{eq:experiment-consistency-test}
  F(b^{(h)})
  =A\maxmin\bigl(A^t\godel b^{(h)}\bigr)
  \neq b^{(h)}.
\end{equation}

\paragraph{Computation of the first vector $b^{(1)}$.}

We draw $n$ independent normal random variables
\[
  Z_i\sim\mathcal N(0,0.01^2),
  \qquad i=1,\ldots,n.
\]
For each $i=1,\ldots,n$, we compute the perturbation
$\varepsilon_i^{(1)}$ and the corresponding component $b_i^{(1)}$
as follows:
\begin{equation}
\label{eq:experiment-small-errors}
  \varepsilon_i^{(1)}:=
  \frac{\operatorname{round}(QZ_i)}{Q},
  \qquad
  b_i^{(1)}:=\min\{1,\max\{0,c_i+\varepsilon_i^{(1)}\}\},
\end{equation}
where $\operatorname{round}$ denotes rounding to the nearest integer.
This construction ensures that all components of $b^{(1)}$ belong
to the grid $\mathcal G$, i.e., $b^{(1)}\in\mathcal G^{n\times1}$.

\noindent We then compute $F(b^{(1)})$. If $F(b^{(1)})=b^{(1)}$, the associated
system is consistent. In that case, we redraw all $n$ variables $Z_i$
and recompute $\varepsilon^{(1)}$ and $b^{(1)}$ using
\eqref{eq:experiment-small-errors}. We repeat this procedure until we obtain a vector $b^{(1)}$ such that
$F(b^{(1)})\neq b^{(1)}$. We retain the resulting vector $b^{(1)}$
and its associated perturbation vector $\varepsilon^{(1)}$.

\paragraph{Computation of the second vector $b^{(2)}$.}

We first choose a set $\Omega$ uniformly at random from all subsets
of $\{1,\ldots,n\}$ having $n/20$ elements:
\begin{equation}
\label{eq:experiment-lower-precision-set}
  \Omega\subseteq\{1,\ldots,n\},
  \qquad |\Omega|=\frac{n}{20}.
\end{equation}
Thus, $\Omega$ contains the $5\%$ of component indices for which
we will generate new perturbations.
\noindent For the indices in $\Omega$, we draw independent normal random variables
\[
  \widetilde Z_i\sim\mathcal N(0,0.10^2),
  \qquad i\in\Omega.
\]
For each $i=1,\ldots,n$, we compute the perturbation
$\varepsilon_i^{(2)}$ and the corresponding component $b_i^{(2)}$
as follows:
\begin{equation}
\label{eq:experiment-mixed-errors}
  \varepsilon_i^{(2)}:=
  \begin{cases}
    \displaystyle\frac{\operatorname{round}(Q\widetilde Z_i)}{Q},
      &i\in\Omega,\\[2mm]
    \varepsilon_i^{(1)},&i\notin\Omega,
  \end{cases}
  \qquad
  b_i^{(2)}:=\min\{1,\max\{0,c_i+\varepsilon_i^{(2)}\}\}.
\end{equation}
\noindent Thus, $b^{(2)}\in\mathcal G^{n\times1}$. For each index $i$ not in $\Omega$, i.e.,
$i\in\{1,\ldots,n\}\setminus\Omega$, we have $\varepsilon_i^{(2)}=\varepsilon_i^{(1)}$
and hence $b_i^{(2)}=b_i^{(1)}$. The two right-hand side vectors $b^{(1)}$ and $b^{(2)}$ therefore
coincide on the remaining $95\%$ of their components, i.e., for each
$i\in\{1,\ldots,n\}\setminus\Omega$, we have $b_i^{(2)}=b_i^{(1)}$.

\noindent We then compute $F(b^{(2)})$. If $F(b^{(2)})=b^{(2)}$, the associated
system is consistent. In that case, we redraw both $\Omega$ and the
variables $\widetilde Z_i$ on its selected indices, then recompute
$\varepsilon^{(2)}$ and $b^{(2)}$. We repeat this procedure until we obtain a vector $b^{(2)}$ such that
$F(b^{(2)})\neq b^{(2)}$. The retained perturbation vector
$\varepsilon^{(1)}$ is kept fixed across all attempts to generate
$b^{(2)}$.

\noindent For each of the two inconsistent systems $A\maxmin x=b^{(1)}$
and $A\maxmin x=b^{(2)}$, we order the equations by nondecreasing
values of the right-hand side components, as required by our MIQP
formulation in Section~\ref{sec:ordered-conditions}. We apply the
corresponding permutation to both the rows of its matrix and the
components of its right-hand side vector.

\noindent For each value of $n$, repeating this construction for the $N=12$
initial consistent systems gives $24$ inconsistent systems. Over
the eight values of $n$, we therefore obtain $192$ inconsistent
systems in total: $96$ with right-hand side vectors $b^{(1)}$ and
$96$ with right-hand side vectors $b^{(2)}$. We generate the complete
collection before applying the three MIQP formulations described
in the next subsection.

\subsection{MIQP formulations used in the experiments}
\label{subsec:experiment-formulations}

Let $A\maxmin x=b$ be one of the inconsistent systems constructed in
Subsection~\ref{subsec:experiment-generation}, with
$A\in[0,1]^{n\times m}$ and $b\in[0,1]^{n\times1}$. We seek a vector
$x\in[0,1]^{m\times1}$ that minimizes the Euclidean distance between
$A\maxmin x$ and $b$. Equivalently, we solve
\begin{equation}
\label{eq:experiment-common-problem}
  \min_{x\in[0,1]^{m\times1}}
  \sum_{i=1}^{n}
  \left(\max_{1\leq j\leq m}\min(a_{ij},x_j)-b_i\right)^2.
\end{equation}
Squaring the Euclidean distance does not change the minimizing inputs.
Thus, a vector attaining the minimum
in \eqref{eq:experiment-common-problem} is an $L_2$ approximate
solution of $A\maxmin x=b$.

\noindent We compare three MIQP formulations of this problem. We first recall
our formulation $(M_2)$ and how an input is recovered from its
solution. We then describe the formulation obtained from Section~2
of Li's article \cite{li2025reformulation} and its modification given in
Remark~2.1 of that article.

\subsubsection{Our MIQP formulation}

We use $(M_2)$, defined by \eqref{eq:explicit-miqp}. It has $n$
continuous variables $\eta_i\in[0,1]$. For each equation $i$,
$\eta_i$ represents an upper bound on the absolute difference
between the output component $(A\maxmin x)_i$ and the corresponding
right-hand side component $b_i$. For a given vector $\eta$, we
require that there exists an input vector $x\in[0,1]^{m\times1}$
satisfying all these bounds simultaneously, that is,
\[
  \left|
    \max_{1\leq j\leq m}\min(a_{ij},x_j)-b_i
  \right|
  \leq\eta_i,
  \qquad i=1,\ldots,n.
\]

\noindent A feasible solution of $(M_2)$ consists of a vector $\eta$ and
binary variables $\mathbf u$ and $\mathbf w$ satisfying
$(\eta,\mathbf u,\mathbf w)\in\mathcal F_{\mathrm{ref}}$, where
$\mathcal F_{\mathrm{ref}}$ is the feasible set defined in
\eqref{eq:Fref-definition}. By
\eqref{eq:reference-code-projection}, for a given vector $\eta$,
such binary variables exist if and only if an input $x$ satisfying
all the residual bounds above exists.

\noindent From a feasible solution $(\eta,\mathbf u,\mathbf w)$ of $(M_2)$,
we recover an input using $\eta$. We first form the vector
$\overline b(\eta)$, whose components are
$\overline b_i(\eta_i)=\min\{b_i+\eta_i,1\}$, and then compute
\begin{equation}
\label{eq:experiment-proposed-recovery}
  x^\eta:=A^t\godel\overline b(\eta).
\end{equation}
\noindent This input belongs to $[0,1]^{m\times1}$ and satisfies
$\lvert A\maxmin x^\eta-b\rvert\leq\eta$ componentwise.

\noindent If $(\eta,\mathbf u,\mathbf w)$ is globally optimal for $(M_2)$,
Theorem~\ref{thm:model-exactness} ensures that $x^\eta$ is an $L_2$
approximate solution of $A\maxmin x=b$. Moreover, $\lvert A\maxmin x^\eta-b\rvert=\eta$, and therefore
$
  \sum_{i=1}^{n}\eta_i^2
  =
  \left\|A\maxmin x^\eta-b\right\|_2^2.
$

\subsubsection{MIQP formulations of Li}

We recall below two MIQP formulations obtained from
Section~2 of Li's article \cite{li2025reformulation} by applying
the $L_2$ extension described in Remark~2.2 of that article. We denote the first by Li MIQP.
The second incorporates the modification given in Remark~2.1
and is denoted by Li MIQP with Remark~2.1.

\paragraph{Li MIQP.}

We first compute
\begin{equation}
\label{eq:experiment-li-xhat}
  \widehat x:=A^t\godel b.
\end{equation}
The formulation minimizes $\sum_{i=1}^{n}t_i^2$ over
continuous variables $s_j,t_i$ and binary variables
$p_{ij},r_{ij}$,\footnote{In Section~2 of
\cite{li2025reformulation}, the binary variables
$y_{ij}$ and $z_{ij}$ correspond to our $p_{ij}$ and
$r_{ij}$, respectively.
Li uses $m$ equations and $n$ unknowns, whereas we use
$n$ equations and $m$ unknowns.
The notation $s_j$ and $t_i$ is unchanged.}
subject to the following constraints.

\begin{subequations}
\label{eq:experiment-li-section2}
\noindent For every $i=1,\ldots,n$ and $j=1,\ldots,m$,
we impose
\begin{align}
  -t_i+p_{ij}
  &\leq-a_{ij}+b_i+1,
  \label{eq:experiment-li-upper-a}\\
  -t_i+s_j-p_{ij}
  &\leq-\widehat x_j+b_i,
  \label{eq:experiment-li-upper-x}\\
  t_i-r_{ij}
  &\geq-a_{ij}+b_i-1,
  \label{eq:experiment-li-section2-a}\\
  t_i+s_j-r_{ij}
  &\geq-\widehat x_j+b_i-1.
  \label{eq:experiment-li-section2-x}
\end{align}
We also impose
\begin{align}
  \sum_{j=1}^{m}r_{ij}
  &=1,
  &&i=1,\ldots,n,
  \label{eq:experiment-li-exactly-one}\\
  0\leq s_j
  &\leq1-\widehat x_j,
  &&j=1,\ldots,m,
  \notag\\
  t_i
  &\geq0,
  &&i=1,\ldots,n.
  \notag
\end{align}
\end{subequations} Here, $t_i$ bounds the absolute error in equation $i$. The corresponding input is
\begin{equation}
\label{eq:experiment-li-input}
  x=\widehat x+s.
\end{equation}
We retain the bounds $0\leq s_j\leq1-\widehat x_j$
stated in the first optimization problem of Section~2
of \cite{li2025reformulation}, although the upper bounds
are not repeated in the final MILP display.
We impose these bounds so that the recovery formula
$x=\widehat x+s$ directly yields an input in the required
domain $[0,1]^{m\times1}$.
If the upper bounds are omitted, any component
$x_j=\widehat x_j+s_j$ exceeding $1$ can instead be
replaced by $1$ without changing the output $A\maxmin x$,
since $a_{ij}\leq1$ for every $i,j$.
At a global optimum of the formulation used here,
the recovered input $x=\widehat x+s$ is an $L_2$
approximate solution of $A\maxmin x=b$.

\paragraph{Li MIQP with Remark~2.1.}

This formulation uses the same objective and constraints
as Li MIQP, except that
\eqref{eq:experiment-li-section2-a}--\eqref{eq:experiment-li-section2-x}
are replaced by the following rearranged inequalities
from Remark~2.1 of \cite{li2025reformulation}:
\begin{subequations}
\label{eq:experiment-li-remark21}
\begin{align}
  t_i-b_i r_{ij}
  &\geq-a_{ij},
  \label{eq:experiment-li-remark-a}\\
  t_i+s_j-b_i r_{ij}
  &\geq-\widehat x_j,
  \label{eq:experiment-li-remark-x}
\end{align}
\end{subequations}
for every $i=1,\ldots,n$ and $j=1,\ldots,m$.

\noindent  Both MIQP formulations involve $n+m$ continuous variables,
$2nm$ binary variables, and $4nm+n$ linear constraints. This
count includes the $n$ selection equalities
\eqref{eq:experiment-li-exactly-one} and excludes the bounds
$0\leq s_j\leq1-\widehat x_j$ and $t_i\geq0$.

\subsection{Experimental protocol}
\label{subsec:experiment-protocol}

We recall that Subsection~\ref{subsec:experiment-generation} yields
$192$ inconsistent systems. For each system, we construct three
MIQP models, one for each formulation described in
Subsection~\ref{subsec:experiment-formulations}. All models are
optimized using Gurobi Optimizer~13.0.2 \cite{gurobi2026manual},
with the same solver settings and time limit. We call each such
optimization a run. The comparison therefore comprises
$192\times3=576$ runs, with $192$ runs for each MIQP formulation.

\subsubsection{Execution of the optimization runs}

The experiments are performed using Python under macOS on an Apple M2
Mac with $16$~GB of memory\footnote{The code is available at
\url{https://github.com/ibaaj/maxmin-miqp}.}. Each MIQP model is optimized using Gurobi
with one thread and a time limit of $180$ seconds. The relative and
absolute optimality-gap tolerances are set to zero, and the feasibility
and integrality tolerances to $10^{-9}$. 

\noindent For $(M_2)$, we use the following numerical procedures:
\begin{itemize}
  \item 
  We round the coefficients computed from $A$ and $b$,
  such as $\beta_{ij}$ and $d_{ki}$ defined in
  \eqref{eq:beta-definition} and \eqref{eq:d-definition},
  to $12$ decimal places.

  \item 
  Let $\eta$ be the error-bound vector returned by Gurobi.
  Input recovery consists in computing $x$ from $\overline b(\eta)$
  using \eqref{eq:experiment-proposed-recovery}.
  To reduce the effect of floating-point errors in this computation,
  we set $\delta:=10^{-9}$ and replace $\overline b(\eta)$ by
  $\overline b^{\,\delta}(\eta)$, defined by
  \begin{equation}\label{eq:experiment-enlarged-upper-endpoint}
    \overline b_i^{\,\delta}(\eta_i)
    :=\min(1, b_i+\eta_i+\delta),
    \qquad i\in I.
  \end{equation}
\noindent In the implementation, these endpoints are computed
using a copy of $\eta$ clipped componentwise to $[0,1]$.
Each endpoint below $1$ is then replaced by the next
larger representable double-precision floating-point number.
  We then recover the input
  $x^{\eta,\delta}:=A^t\godel\overline b^{\,\delta}(\eta)$.
  This small increase helps avoid an unintended change of branch
  in the G\"odel implication (\ref{eq:godelimp}) caused by rounding errors near
  $a_{ij}=\overline b_i(\eta_i)$.

  \item 
  Using the original matrix $A$ and right-hand side vector $b$,
  we check that $|A\maxmin x^{\eta,\delta}-b|\leq\eta$
  within a tolerance of $10^{-6}$.
  When Gurobi reports optimality, we also check agreement between
  the residual objective and the MIQP objective value, as described
  in Subsection~\ref{subsec:experiment-implementation}.
\end{itemize}

\noindent For each of the $192$ inconsistent systems, we optimize the three
MIQP models (our MIQP, Li MIQP, and Li MIQP with Remark~2.1)
one after another. To limit possible effects of execution order
on the computation times, we use the six possible orders equally
often. For each value of $n$, each order of the three models is used for four of
the $24$ systems.

\noindent We use fixed seeds for generating the systems and their
perturbations and for determining the order in which the systems
are processed. A separate solver seed is kept fixed across all runs.

\noindent We measure elapsed wall time around the Gurobi optimization call,
excluding preprocessing, model construction, input recovery, and
verification.

\subsubsection{Verification of the recovered inputs}
\label{subsec:experiment-implementation}

\noindent At the end of a run, Gurobi may return a globally optimal MIQP
solution, a feasible solution whose global optimality has not
been established, or no feasible solution. Whenever a feasible
MIQP solution is returned (globally optimal or not), we recover
the corresponding input vector $x$.

\noindent We first compute the output $y:=A\maxmin x$ and the absolute
differences $e_i:=|y_i-b_i|$, for $i=1,\ldots,n$. We check that
these differences satisfy the bounds represented by the MIQP
variables: for each equation $i$, we require $e_i\leq\eta_i$
for $(M_2)$ or $e_i\leq t_i$ for the Li formulations. We use
the values of $\eta_i$ or $t_i$ returned by Gurobi and perform
these checks with a tolerance of $10^{-6}$.

\noindent We then compare $\sum_{i=1}^{n}e_i^2$ with the MIQP
objective value returned by Gurobi (\texttt{ObjVal}), corresponding
to $\sum_{i=1}^{n}\eta_i^2$ for $(M_2)$ or
$\sum_{i=1}^{n}t_i^2$ for the Li formulations.
With exact recovery at a global optimum, the two values coincide.
We therefore count a run as successful only if Gurobi
reports global optimality (status \texttt{OPTIMAL}) and
the corresponding condition below is satisfied:
\[
\begin{aligned}
  \left|
    \sum_{i=1}^{n}e_i^2
    -\sum_{i=1}^{n}\eta_i^2
  \right|
  &\leq2\times10^{-6},
  &&\text{for }(M_2),\\
  \left|
    \sum_{i=1}^{n}e_i^2
    -\sum_{i=1}^{n}t_i^2
  \right|
  &\leq2\times10^{-6},
  &&\text{for the Li formulations.}
\end{aligned}
\]
When global optimality has not been established, the two
values may differ, and we do not require them to coincide.

\subsection{Comparison of computation times, number of variables, and optimization outcomes}

Each run optimizes one MIQP model, constructed from one
inconsistent system using one of the three MIQP formulations.
For each run, we record whether it is successful and its
optimization time.

\noindent A run is successful if Gurobi reports global optimality under
the stated numerical tolerances (status \texttt{OPTIMAL})
and the recovered input passes the verification checks above.
For a successful run, the optimization time measures how long
Gurobi needed to establish global optimality. A run ending
with \texttt{TIME\_LIMIT} is unsuccessful for this comparison,
even if it returns a feasible MIQP solution.

\noindent We also compare the numbers of continuous variables, binary
variables, and linear constraints in the three MIQP models
constructed for each inconsistent system. These counts refer
to the models submitted to Gurobi, before presolve.
Variable bounds are not counted as linear constraints. For $(M_2)$, the counts reflect the following implementation~choices:
\begin{itemize}
  \item
  For each $i\in I$, our MIQP formulation requires
  $B_i(\mathbf u_i)\leq\eta_i$,
  see \eqref{eq:reference-witness-row}.
  Since $B_i(\mathbf u_i)$ takes one of the values
$\beta_{is}$, $s\in J_i^{\mathrm{red}}$
(see \eqref{eq:reference-B-evaluation}),
every feasible solution satisfies
$\eta_i\geq\min_{s\in J_i^{\mathrm{red}}}\beta_{is}$.
We therefore assign the continuous variable $\eta_i$
the bounds
$
  \min_{s\in J_i^{\mathrm{red}}}\beta_{is}
  \leq\eta_i\leq1.
$
  When $\{\beta_{is}:s\in J_i^{\mathrm{red}}\}$ is a singleton,
  $B_i$ is constant and this variable bound already enforces
  \eqref{eq:reference-witness-row}.
  In this case, no linear constraint is added for this inequality.
  Otherwise, the inequality is added as a linear constraint.

  \item
  Our MIQP formulation requires
  $\sum_{t\in U_i}u_{it}\leq1$ and
  $\sum_{p=1}^{L_k}w_{kp}\leq1$,
  see \eqref{eq:index-choice-block-domain} and
  \eqref{eq:threshold-level-block-domain}, respectively.
  We add the first inequality as a linear constraint only when
  $|U_i|\geq2$, and the second only when $L_k\geq2$.
  If $U_i=\varnothing$, then $\sum_{t\in U_i}u_{it}=0$.
  Likewise, if $L_k=0$, then $\sum_{p=1}^{L_k}w_{kp}=0$.
  The corresponding inequality is therefore $0\leq1$.
  If $U_i=\{t\}$, the first inequality becomes $u_{it}\leq1$,
which is already imposed by $u_{it}\in\{0,1\}$.
Likewise, if $L_k=1$, the second inequality becomes $w_{k1}\leq1$,
which is already imposed by $w_{k1}\in\{0,1\}$.
  Thus, no linear constraint is added when $|U_i|\leq1$
  or $L_k\leq1$, respectively.

  \item
  For each $k<n$, our MIQP formulation requires
  $V_k(\mathbf w_k)\leq\eta_k$,
  see \eqref{eq:reference-threshold-row}.
  When $L_k=0$, we have $V_k(\mathbf w_k)=0$
by \eqref{eq:reference-V-definition}.
The inequality then becomes $\eta_k\geq0$,
which is already imposed by $\eta_k\in[0,1]$.
  We therefore add \eqref{eq:reference-threshold-row}
  as a linear constraint only when $L_k\geq1$.
\end{itemize}
For both Li MIQP formulations, all $4nm$ inequalities and
$n$ selection equalities are added to the model.
The bounds on $s_j$ and $t_i$ are implemented as
variable bounds and are therefore excluded from
the linear constraint counts.

All linear constraints actually added to a model are counted,
even if some of them are subsequently removed by Gurobi presolve.

\subsection{Results}
\label{subsec:experiment-results}
\providecommand{\MaxminResultsDir}{paper_results}

\paragraph{Optimization outcomes.}
The experiment contains $576$ runs, corresponding to the three MIQP formulations applied to the same $192$ inconsistent systems. In each run, Gurobi returned a feasible MIQP solution, from which we recovered an input vector that passed the verification checks described in Subsection~\ref{subsec:experiment-implementation}. Among these $576$ runs, Gurobi certified global optimality, under the stated numerical tolerances, in $325$ runs within the $180$-second time limit. The remaining $251$ runs reached this limit without establishing global optimality.

Table~\ref{tab:experiment-proof-completion} reports the number and proportion of successful runs for each MIQP formulation. Of the $192$ systems, our MIQP successfully solves $156$ ($81.25\%$), whereas Li MIQP and Li MIQP with Remark~2.1 successfully solve $82$ ($42.71\%$) and $87$ ($45.31\%$), respectively. Our formulation therefore solves $74$ more systems than Li MIQP and $69$ more than Li MIQP with Remark~2.1. 

\begin{table}[htbp]
\centering
\small
\setlength{\tabcolsep}{5pt}
\begin{tabular}{@{}lrrr@{}}
\toprule
Formulation & Successful & Time limit & Successful [\%] \\
\midrule
Our MIQP & 156 & 36 & 81.25 \\
Li MIQP & 82 & 110 & 42.71 \\
Li MIQP with Remark 2.1 & 87 & 105 & 45.31 \\
\bottomrule
\end{tabular}
\caption{Optimization outcomes for the $192$ systems, with a $180$-second limit per run. A run is successful if Gurobi reports status \texttt{OPTIMAL} and the recovered input passes the independent verification checks.}
\label{tab:experiment-proof-completion}
\end{table}
We also examine whether one MIQP formulation can solve the optimization problem within the time limit for an inconsistent system while the other two are unsuccessful. Table~\ref{tab:experiment-joint-outcomes} lists the $2^3=8$ possible patterns of successful and unsuccessful runs and gives the number of inconsistent systems corresponding to each pattern. Among the tested systems, whenever at least one of the two Li formulations solves the optimization problem, our MIQP also solves it. The converse does not hold: on $66$ systems, our MIQP is successful while both Li formulations reach the time limit. On $36$ systems, all three runs reach the time limit without establishing global optimality.
\begin{table}[htbp!]
\centering
\small
\setlength{\tabcolsep}{5pt}
\begin{tabular}{@{}cccr@{}}
\toprule
Our MIQP & Li MIQP & \shortstack{Li MIQP with\\Remark~2.1} & Systems \\
\midrule
Yes & Yes & Yes & 79 \\
Yes & Yes & No & 3 \\
Yes & No & Yes & 8 \\
No & Yes & Yes & 0 \\
Yes & No & No & 66 \\
No & Yes & No & 0 \\
No & No & Yes & 0 \\
No & No & No & 36 \\
\bottomrule
\end{tabular}
\caption{Patterns of outcomes for the three MIQP runs associated with each inconsistent system. ``Yes'' indicates a successful run, and ``No'' indicates a run that reaches the $180$-second time limit without establishing global optimality. The last column gives the number of systems corresponding to each pattern.}
\label{tab:experiment-joint-outcomes}
\end{table}

We next examine how the results vary with the number of equations $n$ and the type of right-hand side. Table~\ref{tab:experiment-completion-by-setting} gives, for each formulation, the number of successful runs out of the $12$ systems associated with each value of $n$ and each right-hand-side type. Over the $96$ systems with right-hand sides $b^{(1)}$, our MIQP, Li MIQP, and Li MIQP with Remark~2.1 have $88$, $51$, and $54$ successful runs, respectively. For the $96$ systems with right-hand sides $b^{(2)}$, these numbers decrease to $68$, $31$, and $33$. All three formulations therefore have fewer successful runs for $b^{(2)}$ than for $b^{(1)}$.

Our MIQP is successful on all $12$ systems with right-hand sides $b^{(1)}$ for each tested value $n\leq160$. At $n=240$, it is still successful on $7$ of the $12$ systems with right-hand sides $b^{(1)}$, but on none of the $12$ systems with right-hand~sides~$b^{(2)}$.

For the tested sizes $n=200$ and $240$, neither Li formulation has a successful run for either type of right-hand side.
\begin{table}[htbp!]
\centering
\small
\setlength{\tabcolsep}{5pt}
\begin{tabular}{@{}rrrrrrr@{}}
\toprule
 & \multicolumn{3}{c}{$b^{(1)}$} & \multicolumn{3}{c}{$b^{(2)}$} \\
\cmidrule(lr){2-4}\cmidrule(lr){5-7}
$n$ & Our MIQP & Li MIQP & \shortstack{Li MIQP with\\Remark~2.1} & Our MIQP & Li MIQP & \shortstack{Li MIQP with\\Remark~2.1} \\
\midrule
40 & 12 & 12 & 12 & 12 & 12 & 12 \\
80 & 12 & 12 & 12 & 12 & 10 & 11 \\
100 & 12 & 11 & 11 & 11 & 7 & 7 \\
120 & 12 & 9 & 9 & 11 & 2 & 1 \\
140 & 12 & 7 & 8 & 12 & 0 & 2 \\
160 & 12 & 0 & 2 & 8 & 0 & 0 \\
200 & 9 & 0 & 0 & 2 & 0 & 0 \\
240 & 7 & 0 & 0 & 0 & 0 & 0 \\
\bottomrule
\end{tabular}
\caption{Successful runs out of 12 systems for each value of $n$ and each type of right-hand side. }
\label{tab:experiment-completion-by-setting}
\end{table}

\paragraph{Numbers of variables and constraints.}
Table~\ref{tab:experiment-model-sizes} summarizes the sizes of the models constructed before optimization. These counts use all systems, including those whose optimization reaches the time limit. Our formulation has $n$ continuous variables, whereas each Li formulation has $n+40$. The number of binary variables in our formulation depends on the system. Its median is $199$ at $n=40$ and $2\,722$ at $n=240$. The corresponding counts for each Li formulation are $3\,200$ and $19\,200$. Across the individual systems, the ratio of the Li binary-variable count to our count ranges from $5.30$ to $24.06$.

Our formulation has fewer linear constraints on $188$ of the $192$ systems and more on $4$. The $4$ systems with more constraints all have $n=240$. At $n=240$, the number of constraints in our formulation ranges from $18\,283$ to $43\,957$, whereas each Li formulation has $38\,640$.

\begin{table}[H]
\centering
\small
\setlength{\tabcolsep}{5pt}
\begin{tabular}{@{}rrrrr@{}}
\toprule
 & \multicolumn{2}{c}{Binary variables} & \multicolumn{2}{c}{Linear constraints} \\
\cmidrule(lr){2-3}\cmidrule(lr){4-5}
$n$ & Our MIQP & Li MIQPs & Our MIQP & Li MIQPs \\
\midrule
40 & $199\, [133, 310]$ & $3\,200$ & $511\, [327, 834]$ & $6\,440$ \\
80 & $544\, [384, 871]$ & $6\,400$ & $2\,187.5\, [1\,443, 3\,852]$ & $12\,880$ \\
100 & $878\, [667, 1\,039]$ & $8\,000$ & $4\,333.5\, [3\,138, 5\,773]$ & $16\,100$ \\
120 & $1\,132.5\, [795, 1\,611]$ & $9\,600$ & $6\,563.5\, [4\,448, 10\,870]$ & $19\,320$ \\
140 & $1\,292\, [986, 1\,824]$ & $11\,200$ & $8\,514.5\, [6\,390, 12\,038]$ & $22\,540$ \\
160 & $1\,630\, [1\,218, 2\,207]$ & $12\,800$ & $11\,985.5\, [8\,231, 17\,432]$ & $25\,760$ \\
200 & $1\,935.5\, [1\,281, 2\,482]$ & $16\,000$ & $16\,457.5\, [9\,540, 22\,198]$ & $32\,200$ \\
240 & $2\,722\, [2\,037, 3\,622]$ & $19\,200$ & $28\,735.5\, [18\,283, 43\,957]$ & $38\,640$ \\
\bottomrule
\end{tabular}
\caption{Model sizes before Gurobi presolve. For our MIQP, each entry gives the median count over the $24$ systems with the indicated value of $n$, followed in brackets by the minimum and maximum. The two Li formulations have identical counts, which are constant for a given value of $n$. Our MIQP has $n$ continuous variables, and each Li formulation has $n+m$, with $m=40$. Variable bounds are not counted as linear constraints.}
\label{tab:experiment-model-sizes}
\end{table}

\paragraph{Optimization times.}
To compare optimization times on the same systems, Table~\ref{tab:experiment-common-times} considers only the $79$ systems on which all three formulations are successful. These comprise $49$ systems with right-hand sides $b^{(1)}$ and $30$ with right-hand sides $b^{(2)}$. In each row, the medians for the three formulations are computed using the same systems.

Over these $79$ systems, the median optimization time is $2.143$ seconds for our MIQP, $52.168$ seconds for Li MIQP, and $59.226$ seconds for Li MIQP with Remark~2.1. Our formulation has the shortest optimization time on each of these $79$~systems.

\begin{table}[htpb!]
\centering
\small
\setlength{\tabcolsep}{5pt}
\begin{tabular}{@{}rlrrrr@{}}
\toprule
$n$ & Right-hand side & $N$ & Our MIQP & Li MIQP & \shortstack{Li MIQP with\\Remark~2.1} \\
\midrule
40 & $b^{(1)}$ & 12 & 0.142 & 2.130 & 2.201 \\
40 & $b^{(2)}$ & 12 & 0.173 & 4.306 & 4.384 \\
80 & $b^{(1)}$ & 12 & 2.001 & 53.470 & 56.197 \\
80 & $b^{(2)}$ & 10 & 3.148 & 45.312 & 48.053 \\
100 & $b^{(1)}$ & 11 & 4.904 & 87.302 & 83.396 \\
100 & $b^{(2)}$ & 7 & 7.082 & 94.882 & 103.923 \\
120 & $b^{(1)}$ & 8 & 9.668 & 122.149 & 117.378 \\
120 & $b^{(2)}$ & 1 & 23.959 & 62.453 & 64.765 \\
140 & $b^{(1)}$ & 6 & 13.330 & 164.351 & 165.313 \\
\midrule
All $n$ & $b^{(1)}$ & 49 & 2.826 & 78.979 & 70.970 \\
All $n$ & $b^{(2)}$ & 30 & 1.686 & 40.992 & 45.301 \\
All $n$ & Both & 79 & 2.143 & 52.168 & 59.226 \\
\bottomrule
\end{tabular}
\caption{Median optimization times in seconds for systems successfully solved by all three MIQP formulations. The column $N$ gives the number of such systems in each row. The last three rows combine results across all values of $n$; their medians are computed directly from the individual optimization times.}
\label{tab:experiment-common-times}
\end{table}

\begin{figure}[H]
\centering
\vspace{-0.5cm}
\includegraphics[width=0.85\linewidth]{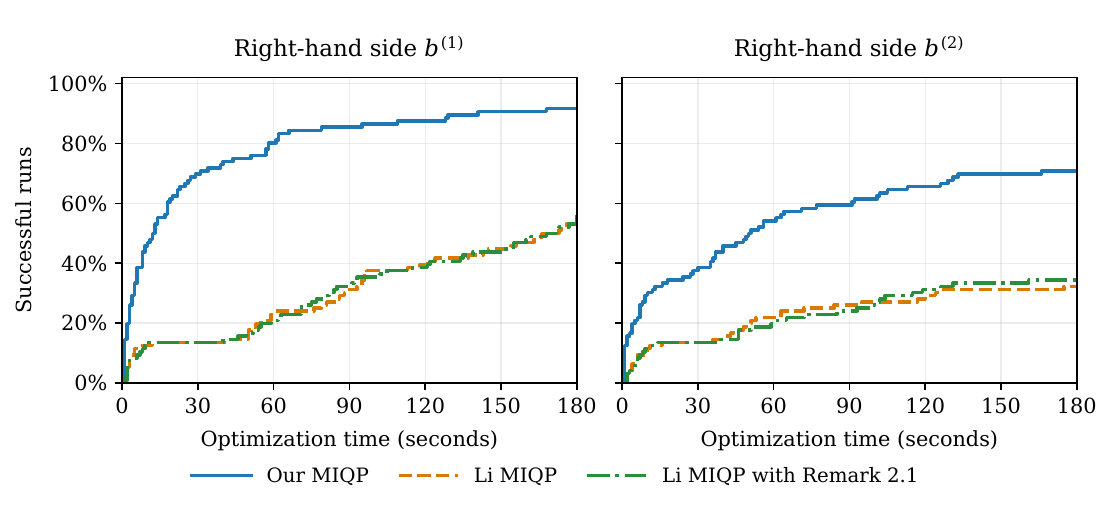}
\vspace{-0.5cm}
\caption{Percentage of systems with a successful run completed within the indicated optimization time $t$. The figure includes all $192$ inconsistent systems, divided by right-hand-side type: $b^{(1)}$ on the left and $b^{(2)}$ on the right. Percentages are computed separately in each panel using all systems of the corresponding type, including those whose runs reach the time limit. }
\label{fig:experiment-proof-completion-curve}
\end{figure}

Figure~\ref{fig:experiment-proof-completion-curve} compares the three MIQP formulations on all $192$ inconsistent systems: the $96$ systems with right-hand sides $b^{(1)}$ in the left panel and the $96$ systems with right-hand sides $b^{(2)}$ in the right panel. For each MIQP formulation, the percentage of systems in that panel
with a successful run completed within $t$ seconds of optimization
is evaluated at one-second intervals. The curve displays these
sampled percentages as a step function.

At the $180$-second limit, the percentages for $b^{(1)}$ are $91.67\%$, $53.12\%$, and $56.25\%$ for our MIQP, Li MIQP, and Li MIQP with Remark~2.1, respectively. For $b^{(2)}$, they are $70.83\%$, $32.29\%$, and $34.38\%$, in the same order.

The difference is also visible at shorter optimization times. By $30$ seconds, our MIQP has completed successful runs on $67$ systems with right-hand sides $b^{(1)}$ and $37$ with right-hand sides $b^{(2)}$. Each Li formulation has completed $13$ successful runs for each type of right-hand side.

\section{Conclusion and perspectives}
\label{sec:conclusion}

\noindent We introduced an exact MILP for computing $L_1$ approximate
solutions and an exact MIQP for computing $L_2$ approximate
solutions of inconsistent max--min systems.
The method consists in assigning one error bound to each
equation and collecting these bounds into a vector.
We call this error-bound vector admissible if there exists
a right-hand side vector that defines a consistent max--min
system with the original matrix and satisfies the prescribed
componentwise error bounds relative to the original
right-hand side vector.
We provided an explicit characterization of admissibility
and, for every admissible error-bound vector, explicitly
constructed such a right-hand side vector and a solution
of the resulting consistent system.
We also identified, for each equation, column indices that
can be discarded from the admissibility criterion.
This allowed us to reformulate the $L_1$ and $L_2$
approximation problems as equivalent optimization problems
over the set of admissible error-bound vectors.
These results complement our earlier study of approximate
solutions of inconsistent max--min systems with respect
to the $L_\infty$ norm \cite{baaj2024maxmin}, where we
expressed the approximation problem as the minimization
of a single scalar error bound shared by all equations.

\noindent We showed that the set of admissible
error-bound vectors is a finite union of non-empty compact
polytopes.
We then derived an exact mixed-integer linear representation
of this set, yielding an exact MILP for the $L_1$ problem
and an exact MIQP with a convex quadratic objective for
the $L_2$ problem.
The construction also applies to $L_p$ norms for
$1\leq p<\infty$ and extends to min--max systems.

\noindent One research direction is to extend
the proposed approach to other fuzzy relational compositions,
such as max--product, max--\L{}ukasiewicz, and
min--implication compositions.
We previously studied approximation problems for these
compositions with respect to the $L_\infty$ norm
in \cite{baaj2024maxProdMaxLuka,baaj2026handling}.

\appendix

\section{Proofs}
\label{sec:proofs}

\subsection{Proof for Section~\ref{sec:projection}}

\subsubsection{Proof of Theorem~\ref{thm:allowance-reformulation}}
\label{subsec:proof:allowancereformulation}
\theoremallowancereformulation*
\begin{proof}
We first prove the characterization in
\eqref{eq:allowance-membership}. Suppose that $\eta\in\mathcal E$. By
Definition~\ref{def:allowance-set}, there exists $c\in\mathcal C$ such that $\underline b(\eta)\leq c\leq\overline b(\eta).$\\
\noindent
Since $c\in\mathcal C$ and $c\leq\overline b(\eta)$,
\eqref{eq:greatest-output-property} gives $c\leq F(\overline b(\eta)).$
It follows that
\[
  \underline b(\eta)\leq F(\overline b(\eta)).
\]
\noindent
Conversely, suppose that
$\underline b(\eta)\leq F(\overline b(\eta))$. By the definition  (\ref{eq:F}) of $F$, we have   
\[
  F(\overline b(\eta))
  =\theta(e(\overline b(\eta)))\in\mathcal C.
\]
Moreover, by (\ref{eq:4}), $F(c)\leq c$ for every $c\in[0,1]^{n\times1}$. Therefore, $\underline b(\eta)
  \leq F(\overline b(\eta))
  \leq\overline b(\eta).$ Thus,
\[
  F(\overline b(\eta))
  \in[\underline b(\eta),\overline b(\eta)]\cap\mathcal C,
\]
and $\eta\in\mathcal E$. This proves
\eqref{eq:allowance-membership}.

\noindent
Now assume that $\eta\in\mathcal E$. The vectors in
\eqref{eq:recovery-map} satisfy
\[
  x^\eta=e(\overline b(\eta)),
  \qquad
  c^\eta=F(\overline b(\eta))=A\maxmin x^\eta.
\]
Hence, $c^\eta\in\mathcal C$ and $x^\eta$ is a solution of the consistent
system $A\maxmin x=c^\eta$. The characterization just proved gives
\[
  \underline b(\eta)
  \leq c^\eta
  \leq\overline b(\eta).
\]
By \eqref{eq:box-equivalence}, this is equivalent to
\[
  \lvert c^\eta-b\rvert\leq\eta,
\]
which proves \eqref{eq:recovery-error-bound}.

\noindent
We next establish attainment of the infima in
\eqref{eq:allowance-optima}. Consider
\[
  \mathcal K
  :=
  \{(c,\eta)\in \mathcal C \times [0,1]^{n\times1}\,\mid \,  \lvert b-c\rvert\leq\eta\}.
\]
The set $\mathcal K$ is compact because $\mathcal C$ and
$[0,1]^{n\times1}$ are compact and the componentwise inequality defines a
closed set. By (\ref{eq:allowance-set}),  its projection onto the $\eta$-coordinates is $\mathcal E$.
Therefore, $\mathcal E$ is compact, and the continuous functions $\Phi_1$
and $\Phi_2$ attain their infima on $\mathcal E$.

\noindent
We now compare these infima with the distances in
\eqref{eq:L1L2-over-C}. By (\ref{eq:allowance-set}),  for every $c\in\mathcal C$, the vector
\[
  \eta^c:=\lvert b-c\rvert
\]
belongs to $\mathcal E$. Consequently,
\[
  v_1^\star
  \leq\Phi_1(\eta^c)
  =\Vert b-c\Vert_1 \quad \text{and} \quad v_2^\star
  \leq\Phi_2(\eta^c)
  =\Vert b-c\Vert_2^2.
\]
Minimizing over $c\in\mathcal C$ gives
\[
  v_1^\star\leq\Delta_1,
  \qquad
  v_2^\star\leq\Delta_2^2.
\]
Conversely, for every $\eta\in\mathcal E$, we know by  (\ref{eq:recovery-error-bound}) that the vector
$c^\eta\in\mathcal C$ constructed in \eqref{eq:recovery-map} satisfies
$\lvert c^\eta-b\rvert\leq\eta$. Hence,
\[
  \Delta_1
  \leq\Vert b-c^\eta\Vert_1
  \leq\Phi_1(\eta) \quad \text{and} \quad \Delta_2^2
  \leq\Vert b-c^\eta\Vert_2^2
  \leq\Phi_2(\eta).
\]
Taking the infimum over $\eta\in\mathcal E$ gives the reverse inequalities.
Therefore,
\[
  \Delta_1=v_1^\star,
  \qquad
  \Delta_2^2=v_2^\star,
\]
which is equivalent to \eqref{eq:objective-scale-identities}.

\noindent
Finally, let $\eta_r^\star$ minimize $\Phi_r$ over $\mathcal E$, and set
\[
  \varepsilon
  :=\lvert c^{\eta_r^\star}-b\rvert.
\]
By \eqref{eq:recovery-error-bound}, we have $c^{\eta_r^\star}\in\mathcal C$ and 
$0\leq\varepsilon\leq\eta_r^\star$. From (\ref{eq:allowance-set}), we deduce  $\varepsilon\in\mathcal E$. If one
component of $\varepsilon$ were strictly smaller than the corresponding
component of $\eta_r^\star$, then
\[
  \Phi_r(\varepsilon)<\Phi_r(\eta_r^\star),
\]
for both $r=1$ and $r=2$, contradicting the optimality of
$\eta_r^\star$. Thus,
\[
  \varepsilon=\eta_r^\star,
\]
which proves \eqref{eq:tight-optimal-recovery}.

\noindent
The identities in \eqref{eq:objective-scale-identities} now give
\[
  \Vert b-c^{\eta_1^\star}\Vert_1=\Delta_1\quad \text{and} \quad
   \Vert b-c^{\eta_2^\star}\Vert_2=\Delta_2.
\]
Therefore, $c^{\eta_1^\star}$ and $c^{\eta_2^\star}$ are respectively
$L_1$ and $L_2$ approximations of $b$. Since
$A\maxmin x^{\eta_r^\star}=c^{\eta_r^\star}$, the vectors
$x^{\eta_1^\star}$ and $x^{\eta_2^\star}$ are respectively $L_1$ and
$L_2$ approximate solutions of $(S)$.
\end{proof}

\subsection{Proofs for Section~\ref{sec:ordered-conditions}}

\subsubsection{Proof of Proposition~\ref{prop:raw-row-condition}}
\label{subsec:proof:rawrowcondition}
\propositionrawrowcondition*
\begin{proof}
By Theorem~\ref{thm:allowance-reformulation}, $\eta\in\mathcal E$ if and
only if
\[
  \underline b_i(\eta_i)
  \leq F(\overline b(\eta))_i
  \qquad(i\in I).
\]
For a fixed equation $i$, the definition of $F$ gives $\,F(\overline b(\eta))_i
  =\max_{j\in J}
     \min\bigl(a_{ij},e_j(\overline b(\eta))\bigr).$
     
\noindent 
Consequently, the inequality for equation $i$ holds if and only if some
column $j\in J$ satisfies \eqref{eq:one-column-start}.

\noindent
The first inequality in \eqref{eq:one-column-start} is $\,(b_i-\eta_i)^+\leq a_{ij},\,$
which is equivalent to
$\eta_i\geq(b_i-a_{ij})^+=\beta_{ij}$.
The inequalities indexed by $k\geq i$ hold automatically by
\eqref{eq:later-tests-automatic} and the fact that
$u\rightarrow_G v\geq v$.

\noindent
It remains to consider $k<i$. By the definition of the G\"odel implication,
\[
  \underline b_i(\eta_i)
  \leq a_{kj}\rightarrow_G\overline b_k(\eta_k)
\]
is equivalent to
\[
  a_{kj}\leq\overline b_k(\eta_k)
  \quad\text{or}\quad
  \underline b_i(\eta_i)\leq\overline b_k(\eta_k).
\]
The first inequality is equivalent to
\[
  \eta_k\geq(a_{kj}-b_k)^+.
\]
Since $b_k\leq b_i$, the second inequality is equivalent to
\[
  \eta_k+\eta_i\geq b_i-b_k=d_{ki}.
\]
This equivalence remains valid when either endpoint is truncated at $0$ or
$1$. Combining these conditions for every equation $i$ proves
\eqref{eq:raw-rowwise-membership}.
\end{proof}

\subsubsection{Proof of Proposition~\ref{prop:shortened-alternative}}
\label{subsec:proof:shortenedalternative}
\propositionshortenedalternative*
\begin{proof}
For brevity, set
\[
  a:=(a_{kj}-b_k)^+,
  \qquad
  g:=(d_{ki}-\beta_{ij})^+,
  \qquad
  q:=\min\{a,g\}=q_{kij}.
\]
Since $q\leq a$, the original alternative immediately implies the reduced
alternative.

\noindent
Conversely, assume that $\eta_i\geq\beta_{ij}$ and that the reduced
alternative holds. If $\eta_k+\eta_i\geq d_{ki}$, the original alternative
also holds. Suppose instead that
$\eta_k+\eta_i<d_{ki}$. The reduced alternative then gives
$\eta_k\geq q$, which implies $q + \beta_{ij} \leq \eta_k + \eta_i < d_{ki}$. So
\[ q < d_{ki} - \beta_{ij} = g\]
and then $q = a \leq \eta_k$, which implies  the original alternative.

\noindent
The three cases in \eqref{eq:three-q-cases} now follow. If $q=0$, we have $\eta_k \geq 0 = q$. If $q=g>0$, the inequalities
$\eta_k\geq q$ and $\eta_i\geq\beta_{ij}$ imply $\eta_k + \eta_i \geq d_{ki}$. If
$0<q<g$, the alternative remains.
\end{proof}

\subsubsection{Proof of Theorem~\ref{thm:ordered-characterization}}
\label{subsec:proof:ordered-characterization}
\theoremorderedcharacterization*
\begin{proof}
By Propositions~\ref{prop:raw-row-condition} and
\ref{prop:shortened-alternative}, the condition for equation $i$ is
satisfied if and only if there exists $j\in J$ such that
\[
  \eta_i\geq\beta_{ij},
  \qquad
  \eta_k\geq q_{kij}
  \quad\text{or}\quad
  \eta_k+\eta_i\geq d_{ki}
  \quad(k<i).
\]
For $i\geq2$, \eqref{eq:psi-equivalence} transforms the conditions indexed
by $k<i$ into
\[
  \eta_i\geq\psi_{kij}(\eta_k)
  \qquad(k<i).
\]
Thus, for a fixed column $j$, all the conditions are equivalent to
\[
  \eta_i\geq
  \max\{\beta_{ij},
        \psi_{1ij}(\eta_1),\ldots,
        \psi_{i-1,i,j}(\eta_{i-1})\}
  =T_{ij}(\eta_1,\ldots,\eta_{i-1}).
\]
Such a column exists if and only if
\[
  \eta_i\geq
  \min_{j\in J}T_{ij}(\eta_1,\ldots,\eta_{i-1})
  =T_i(\eta_1,\ldots,\eta_{i-1}).
\]
For $i=1$, there is no preceding component, and the condition is
$\eta_1\geq\min_{j\in J}\beta_{1j}=T_1$. Combining the conditions for all
$i\in I$ proves \eqref{eq:ordered-characterization}.
\end{proof}

\subsubsection{Proof of Proposition~\ref{prop:column-dominance}}
\label{subsec:proof:columndominance}
\propositioncolumndominance*
\begin{proof}
For $i=1$, the equivalence follows directly from
$T_{1j}=\beta_{1j}$. Assume henceforth that $i\geq2$.

\noindent
Suppose first that $D_i(j',j)=1$. Then
$\beta_{ij'}\leq\beta_{ij}$. Fix $k<i$. If
$q_{kij'}\leq q_{kij}$, the definition of $\psi$ gives
\[
  \psi_{kij'}(t)\leq\psi_{kij}(t)
  \qquad(0\leq t\leq1).
\]
The other possibility in the definition of $D_i(j',j)$ is
$q_{kij}=(d_{ki}-\beta_{ij})^+$. In this case,
\begin{equation}\label{eq:proof-dominance-endpoint-bound}
  \psi_{kij'}(t)
  \leq\max\{\beta_{ij},\psi_{kij}(t)\}
  \qquad(0\leq t\leq1).
\end{equation}
To verify this inequality, first suppose that $q_{kij}=0$. Then
$\beta_{ij}\geq d_{ki}$, whereas
$\psi_{kij'}(t)\leq d_{ki}$, so the inequality holds. Suppose now that
$q_{kij}=d_{ki}-\beta_{ij}>0$. If $t<q_{kij}$, then
$\psi_{kij}(t)=d_{ki}-t$, which is at least
$\psi_{kij'}(t)$. If $t\geq q_{kij}$, then
\[
  \psi_{kij'}(t)
  \leq(d_{ki}-t)^+
  \leq d_{ki}-q_{kij}
  =\beta_{ij}.
\]
This proves \eqref{eq:proof-dominance-endpoint-bound}. Taking the maximum
with the column lower bounds and over all $k<i$ gives
$T_{ij'}\leq T_{ij}$ on $[0 , 1]^{i - 1}$.

\noindent
Conversely, suppose that $T_{ij'}\leq T_{ij}$ on $[0 , 1]^{i - 1}$. Setting every
argument equal to $1$ gives
$T_{ij'}(1,\ldots,1)=\beta_{ij'}$ and
$T_{ij}(1,\ldots,1)=\beta_{ij}$, so
$\beta_{ij'}\leq\beta_{ij}$.

\noindent
Assume, for a contradiction, that $D_i(j',j)=0$. Then there exists $k<i$
such that
\[
  q_{kij'}>q_{kij},
  \qquad
  q_{kij}<(d_{ki}-\beta_{ij})^+ = d_{ki}-\beta_{ij} .
\]
Choose
\[
  q_{kij}<t<
  \min\{q_{kij'},d_{ki}-\beta_{ij}\},
\]
set the $k$th argument equal to $t$, and set every other argument equal to
$1$. For column $j$, we have $t>q_{kij}$, so all the $\psi$ terms vanish
and $T_{ij}=\beta_{ij}$. For column $j'$, we have $t<q_{kij'}$, and hence
\[
  T_{ij'}\geq d_{ki}-t>\beta_{ij}.
\]
This contradicts $T_{ij'}\leq T_{ij}$. Therefore,
$D_i(j',j)=1$.
\end{proof}

\subsubsection{Proof of Corollary~\ref{cor:reduced-T}}
\label{subsec:proof:reducedT}
\corollaryreducedT*
\begin{proof}
Fix  $i$. By Proposition~\ref{prop:column-dominance}, the condition $D_i(j', j) = 1$ defines a reflexive and transitive relation on the finite set $J$. It follows that for every $j \in J$, there exists an index  $j'\in J_i^{\mathrm{red},0}$ such that $D_i(j', j) = 1$: otherwise, one could construct in the complement of the set $J_i^{\mathrm{red},0}$, an infinite sequence $(j^{(s)})_{0\leq s}$   such that 
\[ j^{(0)} = j, \quad  D_i(j^{(s+1)}, j^{(s)}) = 1\,\, \text{and} \,\,  D_i(j^{(s)}, j^{(s+1)}) = 0\quad 
\text{for all $s = 0 , 1 \dots $}\]
which contradicts the finiteness of the set $J$.\\
Let $j\in J$ and  $\bar j:=\min[j']_i$ for any $j'\in J_i^{\mathrm{red},0}$ satisfying $D_i(j' , j) = 1$. Then 
$\bar j\in J_i^{\mathrm{red}}$ and we deduce from Proposition~\ref{prop:column-dominance}
\[T_{i \bar j} = T_{i j'}   \leq T_{ij} \quad \text{on $[0 , 1]^{i - 1}\,\,$ (if $i = 1$, we obtain $\beta_{1 \bar j} = \beta_{1j'} \leq \beta_{1 j}$) }\]
Thus,  for all $(\eta_1 , \dots , \eta_{i -1})\in  [0 , 1]^{i - 1}$,   we have
\[ T_{i}(\eta_1 , \dots , \eta_{i -1})  = \min_{j\in J_i^{\mathrm{red}}} T_{ij}(\eta_1 , \dots , \eta_{i -1})
\quad \text{ (if $i= 1$ , we obtain 
$T_1 = \min_{j\in  J_1^{\mathrm{red}}}\beta_{1 j}$ )  }\]
\end{proof}

\subsubsection{Proof of Corollary~\ref{cor:reduced-rowwise-membership}}
\label{subsec:proof:reducedrowwise}
\corollaryreducedrowwise*
\begin{proof}
By Theorem~\ref{thm:ordered-characterization} and
Corollary~\ref{cor:reduced-T}, $\eta\in\mathcal E$ if and only if, for
every equation $i$, there exists $j\in J_i^{\mathrm{red}}$ such that
\[
  \eta_i\geq T_{ij}(\eta_1,\ldots,\eta_{i-1}), \text{ (for $i=1$, this condition is  $\eta_1\geq\beta_{1j}$)}
\]
For $i\geq2$,
the definition of $T_{ij}$ and \eqref{eq:psi-equivalence} give
\[
  \eta_i\geq\beta_{ij},
  \qquad
  \eta_k\geq q_{kij}
  \quad\text{or}\quad
  \eta_k+\eta_i\geq d_{ki}
  \quad(k<i).
\]
For each pair $(k,i)$, the partition in
\eqref{eq:column-case-partition} places $j$ in exactly one of the three
classes. Applying the corresponding case of
\eqref{eq:three-q-cases} gives conditions (a)--(c) in the statement of the
corollary.
\end{proof}

\subsection{Proof for Section~\ref{sec:finite}}

\subsubsection{Proof of Proposition~\ref{prop:finite-polyhedral-decomposition}}
\label{subsec:proof:finitepolyhedraldecomposition}
\propositionfinitepolyhedraldecomposition*
\begin{proof}
Fix $\mathbf j\in\mathfrak J$. We first prove that
$\mathcal E[\mathbf j]$ is contained in the union in
\eqref{eq:fixed-witness-polyhedral-union}. Let
$\eta\in\mathcal E[\mathbf j]$. For each $k<n$, choose the largest threshold
level reached by $\eta_k$:
\begin{equation}\label{eq:rk}
  r_k:=\max\bigl\{
    \ell\in\mathcal H_k \mid \tau_{k\ell}\leq\eta_k
  \bigr\}.
\end{equation}
\noindent  
Then $\eta_k\geq\tau_{kr_k}$ for all $k < n$. 
From (\ref{eq:E(j)}), we deduce that $\eta_k + \eta_i \geq d_{ki}$ for all $(k,i)\in
          \mathcal A^{\mathrm{end}}(\mathbf j)$.

\noindent Consider a pair $(k, i) \in \mathcal A^{\mathrm{str}}(\mathbf j,\mathbf r)$. Fix $\ell>r_k$ such that 
$j_i\in\mathcal J^{\mathrm{str}}_{ki\ell}$,  i.e., $\,0 < q_{kij_i} = \tau_{k\ell} < (d_{ki} - \beta_{ij_i})^+$. Then we have   $\tau_{kr_k} < \tau_{k\ell}$ and $\eta_k < \tau_{k\ell}$,  see 
 (\ref{eq:ordered-threshold-list}) and (\ref{eq:rk}). From (\ref{eq:E(j)}),  we deduce that $\eta_k + \eta_i \geq d_{ki}$.\\
 We proved that  $\eta \in \mathcal P(\mathbf j,\mathbf r)$  and therefore $\forall\eta\in\mathcal E[\mathbf j],
\exists\mathbf r\in\mathcal H \text{ such that }
\eta\in\mathcal P(\mathbf j,\mathbf r)$, which means that:\[
  \mathcal E[\mathbf j]
  \subseteq
  \bigcup_{\mathbf r\in\mathcal H}
  \mathcal P(\mathbf j,\mathbf r).
\]

\noindent
Conversely, let
$\eta\in\mathcal P(\mathbf j,\mathbf r)$ for some $\mathbf r\in\mathcal H$. Clearly, $\eta$ satisfies the first two  conditions of (\ref{eq:E(j)}).\\
\noindent
To prove the third condition of (\ref{eq:E(j)}),  consider $1 \leq k < i \leq n, \,\,\ell \in \mathcal H_k^+,\,\,\text{such that } \,\, j_i\in\mathcal J^{\mathrm{str}}_{ki\ell}$.\\
$\bullet\,$ if $\ell > r_k$, then $(k,  i)\in \mathcal A^{\mathrm{str}}(\mathbf j,\mathbf r)$ and we get 
$\eta_k + \eta_i \geq d_{ki}$.\\
$\bullet\,$ if $\ell \leq  r_k$, then we have $\tau_{k\ell} \leq \tau_{kr_k} \leq \eta_k$.\\
We proved that $\eta\in\mathcal E[\mathbf j]$.

\noindent
Each
$\mathcal P(\mathbf j,\mathbf r)$ is the intersection of the compact cube
$[0,1]^{n\times1}$ with finitely many closed half-spaces, and is therefore a
compact polytope. It is nonempty because clearly $\eta=  (1, 1,  \dots, 1)^t\in \mathcal P(\mathbf j,\mathbf r)$.
\end{proof}

\subsection{Proofs for Section~\ref{sec:binary}}

\subsubsection{Proof of Lemma~\ref{lem:reference-map-evaluation}}
\label{subsec:proof:referencemapevaluation}
\lemmareferencemapevaluation*
\begin{proof}
Fix $i\in I$ and $s\in J_i^{\mathrm{red}}$. Using (\ref{eq:index-choice-state-code}),
if $s=\rho_i$, the code
$\mathbf u_i^{(s)}$ is the all-zero code ;  
if $s\in U_i$, then
$u_{is}^{(s)}=1$ and every other component is zero. 

\noindent
Substitution into  (\ref{eq:reference-B-definition}) gives  
$B_i(\mathbf u_i^{(s)})
  =\begin{cases}
      \beta_{i\rho_i},&s=\rho_i,\\
      \beta_{i\rho_i}
      +(\beta_{is}-\beta_{i\rho_i}),&s\in U_i,
    \end{cases}
 \quad  =\beta_{is}.$ 

\noindent
This proves \eqref{eq:reference-B-evaluation}.

\noindent
Fix $k<n$ and $r\in\mathcal H_k$. Using  (\ref{eq:threshold-level-state-code}),  if $r=0$, the code
$\mathbf w_k^{(r)}$ is the all-zero code and $\tau_{k0}=0$ by convention; if $r\geq1$, then $w_{kr}^{(r)} = 1$
  and every other component is zero. 

\noindent
Substitution into
\eqref{eq:reference-V-definition} gives
\[
  V_k(\mathbf w_k^{(r)})
  =\begin{cases}
      0,&r=0,\\
      \tau_{kr},&r\geq1,
    \end{cases}
  \quad =\tau_{kr}.
\]
This proves
\eqref{eq:reference-V-evaluation}.

\noindent
For $1\leq k<i\leq n$ and $s\in J_i^{\mathrm{red}}$, substituting the code
$\mathbf u_i^{(s)}$ into \eqref{eq:reference-R-definition} gives
\[
  R_{ki}(\mathbf u_i^{(s)})
  =\zeta^{\mathrm{end}}_{kis}.
\]
\noindent From \eqref{eq:endpoint-reference-values}, we deduce  \eqref{eq:reference-R-evaluation}.

\noindent
Finally, fix $1\leq k<i\leq n$ such that  $\mathcal H_k^+\not=\emptyset$,  a level
$\ell\in\{1,\ldots,L_k\}$ for which
$\mathcal J^{\mathrm{str}}_{ki\ell}\neq\varnothing$, a column
$s\in J_i^{\mathrm{red}}$, and a level $r\in\mathcal H_k$. The
index-choice code selects
$\zeta^{\mathrm{str}}_{ki\ell s}$ in the first line of
\eqref{eq:reference-S-definition}. The threshold-level code gives
\[
  \sum_{p=\ell}^{L_k}
    \lambda_{ki\ell p}w_{kp}^{(r)}
  =\begin{cases}
      0,&r<\ell,\\
      \lambda_{ki\ell r},&r\geq\ell.
    \end{cases}
\]
Hence,
\[
  S_{ki\ell}(\mathbf u_i^{(s)},\mathbf w_k^{(r)})
  =\begin{cases}
      \zeta^{\mathrm{str}}_{ki\ell s},&r<\ell,\\
      \zeta^{\mathrm{str}}_{ki\ell s}
        -\lambda_{ki\ell r},&r\geq\ell.
    \end{cases}
\]
Substituting the definitions of
$\zeta^{\mathrm{str}}_{ki\ell s}$ and
$\lambda_{ki\ell r}$ in the four possible combinations gives exactly
\eqref{eq:reference-S-evaluation}.
\end{proof}

\subsubsection{Proof of Theorem~\ref{thm:reference-code-exactness}}
\label{subsec:proof:referencecodeexactness}
\theoremreferencecodeexactness*
\begin{proof}
Fix $\mathbf j\in\mathfrak J$ and $\mathbf r\in\mathcal H$, and set
\[
  \mathbf u=\mathbf u^{(\mathbf j)},
  \qquad
  \mathbf w=\mathbf w^{(\mathbf r)}.
\]
By Lemma~\ref{lem:reference-map-evaluation}, the first two families in
\eqref{eq:reference-row-system} become
\[
  \eta_i\geq\beta_{ij_i}
  \qquad(i\in I),
\]
and
\[
  \eta_k\geq\tau_{kr_k}
  \qquad(k<n).
\]
These are the first two families of inequalities defining
$\mathcal P(\mathbf j,\mathbf r)$.

\noindent
Consider an endpoint inequality indexed by $(k,i)$. If
$j_i\in\mathcal J^{\mathrm{end}}_{ki}$, then
\eqref{eq:reference-R-evaluation} gives
$R_{ki}(\mathbf u_i)=d_{ki}$, so the required pair-sum inequality is
imposed. Otherwise,
$R_{ki}(\mathbf u_i)=\beta_{ij_i}$, and the inequality follows from
$\eta_i\geq\beta_{ij_i}$ and $\eta_k\geq0$.

\noindent
It remains to consider an inequality from the disjunctive case indexed by
$(k,i,\ell)$. The four cases in
\eqref{eq:reference-S-evaluation} have the following consequences.
If $j_i\in\mathcal J^{\mathrm{str}}_{ki\ell}$ and $r_k<\ell$, the
right-hand side is $d_{ki}$, so the pair-sum inequality required in
$\mathcal P(\mathbf j,\mathbf r)$ is imposed. If the same column class is
selected and $r_k\geq\ell$, the right-hand side is
$\tau_{kr_k}+\mu_{ki\ell}$. This inequality follows from
\[
  \eta_k\geq\tau_{kr_k},
  \qquad
  \eta_i\geq\beta_{ij_i}\geq\mu_{ki\ell}.
\]
If $j_i\notin\mathcal J^{\mathrm{str}}_{ki\ell}$ and $r_k<\ell$, the
right-hand side is $\beta_{ij_i}$, so the inequality follows from the column
lower bound. Finally, if
$j_i\notin\mathcal J^{\mathrm{str}}_{ki\ell}$ and $r_k\geq\ell$, the
right-hand side is
\[
  \beta_{ij_i}+\tau_{kr_k}+\mu_{ki\ell}-d_{ki}
  \leq\beta_{ij_i}+\tau_{kr_k},
\]
because $\mu_{ki\ell}<d_{ki}$. The inequality therefore follows from the
column and threshold lower bounds.

\noindent
Thus, for fixed $\mathbf j\in\mathfrak J$ and $\mathbf r\in\mathcal H$ , the inequalities required for 
$\mathbf u=\mathbf u^{(\mathbf j)}$ and $\mathbf w=\mathbf w^{(\mathbf r)}$ in  
\eqref{eq:reference-row-system} are equivalent to those defining
$\mathcal P(\mathbf j,\mathbf r)$. This proves
\eqref{eq:reference-fiber-polytope-equality}. From (\ref{eq:biject}), we deduce 

\[
  \operatorname{proj}_\eta(\mathcal F_{\mathrm{ref}})
  =\bigcup_{\mathbf j\in\mathfrak J}
     \ \bigcup_{\mathbf r\in\mathcal H}
       \mathcal P(\mathbf j,\mathbf r).
\]
Proposition~\ref{prop:finite-polyhedral-decomposition} identifies this union
with $\mathcal E$, proving \eqref{eq:reference-code-projection} and
\eqref{eq:reference-code-membership}.
\end{proof}

\subsubsection{Proof of Corollary \ref{cor:variable-count}}
\label{subsec:proof:corollaryvariablecounts}
\corollaryvarcounts*

\begin{proof}
The continuous variables are the $n$ components of $\eta$.
The binary blocks in
\eqref{eq:index-choice-block-domain} and
\eqref{eq:threshold-level-block-domain} contain
$|U_i|=|J_i^{\mathrm{red}}|-1$ and $L_k$ variables,
respectively, which gives \eqref{eq:binary-variable-count}.

\noindent For $i = 1$, from (\ref{eq:Jred-definition}), we deduce $\mid J_i^{\mathrm red} \mid = 1$ , hence, $|U_1|=0$.\\ 
For $i\geq2$, we have $\mid U_i \mid = \mid  J_i^{\mathrm red} \mid - 1\le m - 1$, where $m = \mid J \mid$ is the number of columns of the matrix $A$.

\noindent
For each $k<n$, every threshold $q_{kis}\in\mathcal T_k$
satisfies
$0<q_{kis}<(d_{ki}-\beta_{is})^+$.
By \eqref{eq:q-definition}, this implies
$q_{kis}=(a_{ks}-b_k)^+$.
Consequently,
\[
\mathcal T_k
\subseteq\{(a_{ks}-b_k)^+\,\mid \, s\in J\},
\]
so $L_k\leq m$.
Therefore,
\[
d\leq(n-1)(m-1)+(n-1)m=(n-1)(2m-1)<2nm,
\]
where the strict inequality holds for $n,m\geq1$.
\end{proof}

\subsection{Proofs for Section~\ref{sec:models}}

\subsubsection{Proof of Theorem~\ref{thm:model-exactness}}
\label{subsec:proof:modelexactness}
\theoremmodelexactness*
\begin{proof}
By Theorem~\ref{thm:reference-code-exactness},
\[
  \operatorname{proj}_\eta(\mathcal F_{\mathrm{ref}})=\mathcal E.
\]
Since both objective functions depend only on $\eta$, Corollary
\ref{cor:objective-transfer} gives
\[
  \min_{(\eta,\mathbf u,\mathbf w)\in\mathcal F_{\mathrm{ref}}}
      \Phi_r(\eta)
  =\min_{\eta\in\mathcal E}\Phi_r(\eta)
  =v_r^\star.
\]
The identities in \eqref{eq:l1-model-value} and
\eqref{eq:l2-model-value} now follow from
\eqref{eq:objective-scale-identities}.

\noindent
Let $(\eta_r^\star,\mathbf u_r^\star,\mathbf w_r^\star)$ be optimal for
$(M_r)$. Its error-bound component $\eta_r^\star$ minimizes $\Phi_r$ over
$\mathcal E$. The recovery statements in
Theorem~\ref{thm:allowance-reformulation} therefore show that
$x_r^\star=A^t\godel\overline b(\eta_r^\star)$ is an approximate solution
for the corresponding norm and that
\[
  \lvert\theta(x_r^\star)-b\rvert=\eta_r^\star.
\]
\end{proof}

\subsection{Proof for Section~\ref{sec:minmax}}

\subsubsection{Proof of Proposition~\ref{prop:minmax}}
\label{subsec:proof:minmaxtransfer}
\propositionminmaxtransfer*
\begin{proof}
Let $x=z^\circ$. By  \eqref{eq:demorgan} and the
scalar equality
$\lvert u^\circ-v^\circ\rvert=\lvert u-v\rvert$, we have
\[
  \lvert\Gamma\minmax z-y\rvert
  =\lvert A\maxmin x-b\rvert.
\]
The transformation $z\mapsto z^\circ$ is a bijection from
$[0,1]^{m\times1}$ onto itself. Consequently, an error-bound vector is admissible
for the min--max system if and only if it is admissible
for the transformed max--min system. This proves
\eqref{eq:minmax-error-set-equality}. Minimizing the common error vectors in
the $L_p$ norm gives \eqref{eq:minmax-distance-equality} for
$p\in\{1,2\}$.

\noindent
It remains to derive the min--max recovery formula. Since $b=y^\circ$, the
upper endpoint for the transformed problem satisfies
\[
  \overline b(\eta)=\mathbf{1}-\underline y(\eta).
\]
The scalar identity
\[
  (u\rightarrow_G v)^\circ
  =u^\circ\,\epsilon\,v^\circ
\]
then gives, componentwise,
\[
  (A^t\godel\overline b(\eta))^\circ
  =\Gamma^t\epsprod\underline y(\eta).
\]
Thus, applying $t\mapsto1-t$ to the recovered max--min input gives exactly
the vector $z^\eta$ in \eqref{eq:minmax-recovery}.

\noindent
By Theorem~\ref{thm:allowance-reformulation}, the recovered max--min input
satisfies
\[
  \lvert A\maxmin x^\eta-b\rvert\leq\eta.
\]
The first error identity in this proof therefore gives
\[
  \lvert\Gamma\minmax z^\eta-y\rvert\leq\eta,
\]
which proves \eqref{eq:minmax-recovery-bound}. Finally, if
$\eta_p^\star$ minimizes $\Phi_p$, then
$x^{\eta_p^\star}$ is an $L_p$ approximate solution of the transformed
max--min system. Since the change $t\mapsto1-t$ preserves the error and is
bijective, $z^{\eta_p^\star}$ is an $L_p$ approximate solution of
$(\Sigma)$.
\end{proof}

\section{Mixed-integer representation of \texorpdfstring{$\mathcal E$}{E}}
\label{sec:mirOfE}

\noindent
We equip the set $\mathcal E$ with  an explicit pure mixed-integer linear representation in the sense of Lubin, Vielma, and
Zadik~\cite[Definitions~1.1 and~1.3--1.5]{lubin2022mixed}.
In their notation, a polyhedron 
$M\subseteq\mathbb R^{n+d}$ induces a pure mixed-integer linear 
representation  of a set $S\subseteq\mathbb R^n$ if for every $x\in\mathbb R^n$,  we have   
\[ x\in S \Longleftrightarrow \exists z \in \mathbb Z^d \quad \text{such that} \quad (x,  z) \in M\]
The vector $x$ contains the variables of the set
being represented, whereas   $z$ contains the auxiliary
 integer variables.\\ 
To define an explicit pure mixed-integer representation $M\subseteq\mathbb R^{n+d}$  of \texorpdfstring{$\mathcal E$}{E} in the above sense, we first set
\begin{equation}\label{eq:d}
d = d^{(u)} + d^{(w)} \quad\text{where} \quad d^{(u)} =\sum_{i\in I} \mid U_i \mid, \,\, \quad d^{(w)} = \sum_{k=1}^{n-1} L_k.    
\end{equation}
If $d=0$, Corollary~\ref{cor:reduced-rowwise-membership}
shows that $\mathcal E$ is a polyhedron. Thus,
$M:=\mathcal E\subseteq\mathbb R^n$ gives the required
representation without auxiliary integer variables.\\
 Let us assume that $d \geq 1$. The main steps in defining a pure mixed-integer representation  $M \subseteq  \mathbb R^{n +d}$  of the set $\mathcal E$ are: \\
\noindent Step 1. We generalize the affine expressions (\ref{eq:reference-B-definition}), 
(\ref{eq:reference-V-definition}), 
(\ref{eq:reference-R-definition}) and  
(\ref{eq:reference-S-definition}) 
of binary code pairs $(\mathbf u,  \mathbf w)$ into affine   transformations on the $d$-dimensional  vector space $\prod_{i\in I} \mathbb R^{U_i} \times \prod_{1 \le k \le n -1} \mathbb R^{\mathcal H_k^+}$.\\
\noindent Step 2. To define an explicit linear isomorphism $\prod_{i\in I} \mathbb R^{U_i} \times \prod_{1 \le k \le n -1} \mathbb R^{\mathcal H_k^+}  \rightarrow \mathbb R^d$, we remove the factors $\mathbb R^{U_i}$ or $\mathbb R^{\mathcal H_k^+}$ that are equal to the zero-dimensional vector space, that is, those for which $U_i = \emptyset$ or $\mathcal H_k^+ = \emptyset$. By setting 
\[I' = \{i\in I \,\mid \, U_i \not=\emptyset\},  \quad I'' =\{k \in \{1,  \dots,  n -1\}\,\mid \,\mathcal H_k^+ \not=\emptyset\} \] 
we clearly obtain the two linear isomorphisms 
\[\prod_{i\in I} \mathbb R^{U_i} \rightarrow \prod_{i\in I'} \mathbb R^{U_i} :  (\mathbf \mu_i)_{i\in I}
\mapsto  (\mathbf \mu_i)_{i\in I'}, \quad
\prod_{k=1}^{n -1} \mathbb R^{\mathcal H_k^+} \rightarrow \prod_{k\in I''}  \mathbb R^{\mathcal H_k^+}: 
 (\mathbf \omega_k)_{1 \le k \le n - 1}
\mapsto  (\mathbf \omega_k)_{k\in I''}\]
\noindent Step 3. Relying on $d^{(u)}:= \sum_{i\in I'} \mid U_i \mid$,  the usual ordering of the elements of the set 
$I' \subseteq \{1, \dots,  n\}$  and the associativity of the Cartesian product of sets yield  a canonical linear isomorphism   \[ \iota_{\text{can}}^{(u)} : \prod_{i\in I'} \mathbb R^{\mid U_i \mid}\rightarrow \mathbb R^{d^{(u)}}
: (\delta_i)_{i\in I'} \mapsto z^{(u)} :=     \text{ reordering of $(\delta_i)_{i\in I'}$}.\]
For each $i \in I'$,  the system $\mathcal U_i':= \mathcal U_i \backslash \{\text{all-zero code}\}$  is the canonical basis of the vector space $\mathbb R^{U_i}$,   see (\ref{eq:index-choice-block-domain}).
By ordering the elements of $\mathcal U_i'$ according to the usual order of the elements of the subset $U_i \subseteq \{1,  \dots,  m\}$,   we obtain for each $i \in I'$  a linear isomorphism  
\[\iota_i^{(u)} : \mathbb R^{U_i} \rightarrow   \mathbb R^{\mid U_i\mid } \]
The combination of these linear isomorphisms  $(\iota_i^{(u)})_{i\in I'}$ composed with $\iota_{\text{can}}^{(u)}$   yields the linear isomorphism
\begin{equation}\label{eq:isoU}
\iota^{(u)}  : \prod_{i\in I'}\mathbb R^{U_i}  \rightarrow    \mathbb R^{d^{(u)}}: \mathbf \xi =(\xi_i)_{i\in I'} \mapsto 
\iota_{\text{can}}^{(u)}\bigl((\iota_i^{(u)}(\xi_i))_{i\in I'}\bigr)   
\end{equation}
Step 4. For each $k\in I''$, we have $\mathcal H_k^+ = \{1,  \dots,  L_k\}$,   therefore $\mathbb R^{\mathcal H_k^+} = \mathbb R^{L_k}$ and $\mathcal W_k' := \mathcal W_k \backslash \{\text{all-zero code}\}$ is the canonical basis of the vector space $\mathbb R^{\mathcal H_k^+} = \mathbb R^{L_k}$, see \eqref{eq:threshold-level-block-domain}.\\  
Relying on  $d^{(w)}:= \sum_{k\in I''} L_k$,  the usual ordering of the elements of the set 
 $I'' \subseteq \{1, \dots,  n - 1\}$ and the associativity of the Cartesian product of sets yield  a canonical linear isomorphism
\begin{equation}\label{eq:isoW}
\iota^{(w)} : \prod_{k\in I''} \mathbb R^{\mathcal H_k^+} = \prod_{k\in I''} \mathbb R^{L_k}\rightarrow \mathbb R^{d^{(w)}} : (\nu_k)_{k\in I''} \mapsto z^{(w)}:=     \text{ reordering of $(\nu_k)_{k\in I''}$}    
\end{equation}
Step 5. By combining the isomorphisms $\iota^{(u)}$ and $\iota^{(w)}$, we can express the affine
transformations obtained in step 1 as affine transformations of the vector space $\mathbb R^d = \mathbb
R^{d^{(u)}}\times \mathbb R^{d^{(w)}} $, that is, in terms of the variable $z = (z^{(u)}, z^{(w)})\in
\mathbb R^d$.\\
By subtracting the right-hand side from the left-hand side in each inequality
(\ref{eq:reference-witness-row}), (\ref{eq:reference-threshold-row}),  (\ref{eq:reference-endpoint-row})
and \eqref{eq:reference-strict-row}, we deduce a system of affine transformations defined on the vector
space $\mathbb R^{n + d} = \mathbb R^{n} \times \mathbb R^{d}$ of the variables $(\eta, z)$. Let
$N\subseteq\mathbb R^{n+d}$ denote the intersection of the closed
half-spaces on which these affine transformations are nonnegative.
Index the coordinates of $z^{(u)}$ and $z^{(w)}$ as
$z^{(u)}=(z^{(u)}_{it})_{i\in I',\,t\in U_i}$ and
$z^{(w)}=(z^{(w)}_{kp})_{k\in I'',\,p\in\mathcal H_k^+}$,
in the increasing orders used above, and set
\begin{equation}\label{eq:B}
\begin{aligned}
B:=\bigl\{z=(z^{(u)},z^{(w)})\in[0,1]^d\mid{}&
\sum_{t\in U_i}z^{(u)}_{it}\leq1
&&(i\in I'),\\
& \sum_{p\in\mathcal H_k^+}z^{(w)}_{kp}\leq1
&&(k\in I'')\bigr\}.
\end{aligned}
\end{equation}
The polyhedron $M \subseteq \mathbb R^{n + d}$ of our representation is
\begin{equation}\label{eq:M}
M := N \cap ([0,  1]^n \times B)
\end{equation}
By Theorem~\ref{thm:reference-code-exactness}, for every
$\eta\in\mathbb R^n$, we have
\[
\begin{aligned}
\eta\in\mathcal E
&\quad\Longleftrightarrow\quad
\exists(\mathbf u,\mathbf w)\in\mathcal U\times\mathcal W:\
(\eta,\mathbf u,\mathbf w)\in\mathcal F_{\mathrm{ref}}\\
&\quad\Longleftrightarrow\quad
\exists z\in\mathbb Z^d:\ (\eta,z)\in M.
\end{aligned}
\]
The second equivalence follows from the coordinate identifications above,
which map $\mathcal U\times\mathcal W$ bijectively onto
$B\cap\mathbb Z^d$ after omitting the empty blocks.
Thus, $M$ induces a pure mixed-integer representation of
$\mathcal E$.

\bibliographystyle{abbrvnat}
\bibliography{ref}

\end{document}